\documentclass[12pt,a4paper]{article}
\usepackage[top=1.1in, bottom=1.2in, left=0.8in, right=0.8in]{geometry}
\usepackage{amsmath,amsfonts,amssymb,amsthm}
\usepackage{mathrsfs,dsfont}
\usepackage{graphicx}
\usepackage{placeins}
\usepackage{float}
\usepackage{colortbl,dcolumn}
\usepackage{psfrag}
\usepackage{booktabs}
\usepackage{multirow}
\usepackage{cite}
\usepackage{url}
\usepackage{comment}
\usepackage{xcolor}
\usepackage{hyperref}
\usepackage{subfigure}
\allowdisplaybreaks[4]
\numberwithin{equation}{section}

\newcommand{\R}{\mathbb{R}}
\newcommand{\N}{\mathbb{N}}
\newcommand{\E}{\mathbb{E}}
\renewcommand{\P}{\mathbb{P}}

\newcommand{\F}{\mathcal{F}}

\newtheorem{theorem}{Theorem}[section]
\newtheorem{definition}[theorem]{Definition}
\newtheorem{lemma}[theorem]{Lemma}
\newtheorem{proposition}[theorem]{Proposition}

\newtheorem{example}{Example}[section]

\newtheorem{assumption}[theorem]{Assumption}

\newcounter{algorithm}

\title{Weak convergence of constraint-preserving methods for stochastic differential algebraic equations with moving subspaces and non-globally Lipschitz coefficients\footnotemark[1]}

\author{Caiyuan Zhu\footnotemark[2],\quad
Ziheng Chen\footnotemark[3]}
\date{}

\begin{document}

\maketitle

\footnotetext[1]{This work is supported by the Yunnan Fundamental Research Project (No. 202601AT070161) and the National Natural Science Foundation of China (Nos.  12671472 and 12361085).}
\footnotetext[2]{School of Mathematics and Statistics, Yunnan University, Kunming, Yunnan, 650500, China. Emails: zhucaiyuan0125@gmail.com; 12024113103@stu.ynu.edu.cn. }
\footnotetext[3]{School of Mathematics and Statistics, Yunnan University, Kunming, Yunnan, 650500, China. Email: czh@ynu.edu.cn. Corresponding author.}

\begin{abstract}
      {\rmfamily\small  We investigate the weak convergence rate of constraint-preserving numerical methods for nonautonomous index-$1$ stochastic differential algebraic equations with moving differential and algebraic subspaces and non-globally Lipschitz coefficients. The motion of these subspaces induces an additional geometric drift in the reduced dynamics and creates a mismatch between the differential-algebraic structures at consecutive time levels. To accommodate this evolving structure, we propose a backward Euler method that preserves the algebraic constraints exactly by appropriately transporting the stochastic increments. Exploiting the index-$1$ structure, we reduce the weak error analysis to the differential component and establish an abstract weak convergence theorem for constraint-preserving one-step methods. To handle the structural degeneracy and non-globally Lipschitz coefficients of the reduced stochastic differential equation, we develop a higher-order variational-process approach, yielding polynomial growth bounds for the spatial derivatives of the backward Kolmogorov function and time-Lipschitz estimates for its lower-order derivatives. Combining these estimates with a frozen-coefficient Euler approximation and uniform numerical moment bounds, we establish weak convergence of order one for the considered method. Numerical experiments for a nonlinear stochastic circuit and a rotating constrained Langevin system illustrate the theoretical results.}

      \vspace{\baselineskip}

      \vspace{\baselineskip}
\end{abstract}

\section{Introduction}

Stochastic differential algebraic equations (SDAEs) provide a natural mathematical framework for modeling stochastic dynamical systems subject to algebraic constraints arising from physical laws, geometric restrictions, or network relations. The differential-algebraic structure induced by these constraints has motivated extensive theoretical investigations of SDAEs, including well-posedness, index theory, structural analysis, and stochastic stability; see, e.g., \cite{MR2266721, winkler2003stochastic, nguyen2010stochastic, MR4915812, cong2012lyapunov}. In this paper, we focus on the following nonautonomous index-$1$ SDAEs
\begin{equation}\label{eq:sdae}
      A_t \mathrm{d}X_t
      =
      F(t,X_t) \mathrm{d}t
      +
      G(t,X_t) \mathrm{d}W_t, \quad t \in (0,T]
\end{equation}
with a deterministic consistent initial value $X_0 \in \R^d$.  If $A_t$ is nonsingular for every $t \in [0,T]$, then multiplying both sides of \eqref{eq:sdae} by $A_t^{-1}$ yields an unconstrained stochastic differential equation (SDE). In contrast, the matrix family $\{A_t\}_{t\in[0,T]}$ considered here consists of singular matrices of constant rank. This degeneracy gives rise to the algebraic constraints in \eqref{eq:sdae}, while the matrices $A_t$ determine the associated differential and algebraic subspaces of the state space. Compared with standard unconstrained SDEs, SDAEs pose additional challenges for numerical analysis, since numerical methods must accurately approximate the stochastic dynamics while also preserving the algebraic constraints.

Early numerical studies of SDAEs focused on systems with constant singular matrices, for which the associated differential and algebraic subspaces remain fixed, and yielded a substantial body of numerical methods and convergence results; see, e.g., \cite{MR2931358,MR4328394,MR4313959,qin2019general,MR2578866,MR1658742, winkler2003stochastic}. More recently, various numerical schemes have been developed and analyzed for SDAEs with time-dependent singular matrices, including semi-implicit and local linearization schemes \cite{TsafackTambuePathwise2025,TsafackTambueLinearization2026}, semi-tamed methods \cite{TsafackTambueSemiTamed2025}, stochastic theta methods \cite{ChenChenZhao2025}, and stochastic theta-Milstein methods \cite{zhu2026strongconvergenceratesstochastic}, with particular attention to their pathwise or strong convergence properties.
Regarding weak convergence, \cite{ZHU2026110939} established first-order weak convergence for a constraint-preserving stochastic theta method applied to SDAEs with time-dependent singular matrices, assuming a fixed differential-algebraic splitting and globally Lipschitz coefficients satisfying linear-growth and suitable smoothness conditions. 
% However, Langevin systems subject to rotating holonomic constraints and nonlinear confining potentials (see, e.g., \cite{lelievre2012langevin, lee2026geometry, brosse12019tamed}) provide concrete examples in which both features arise simultaneously: the rotating constraints induce genuinely time-dependent differential and algebraic subspaces, while quartic potentials lead to cubic restoring forces and hence non-globally Lipschitz drift coefficients. 
However, time-dependent holonomic constraints arise naturally in Langevin dynamics (see, e.g., \cite{lelievre2012langevin, lee2026geometry}), while nonlinear confining potentials may give rise to non-globally Lipschitz drift coefficients (see, e.g., \cite{brosse12019tamed}). Both features arise simultaneously in the rotating constrained Langevin system considered in Example~\ref{ex:rotating}: the rotating constraints induce genuinely time-dependent differential and algebraic subspaces, while the quartic potential leads to a cubic restoring force. Motivated by these model features, we aim to establish weak convergence of a constraint-preserving numerical method for \eqref{eq:sdae} with moving differential and algebraic subspaces under non-globally Lipschitz conditions.

To this end, we propose the following drift-implicit Euler scheme, referred to as the backward Euler method (BEM):
\begin{equation}\label{eq:BE_full_state}
    A_{t_{n+1}}(Y_{n+1}-Y_n)
    =
    hF(t_{n+1},Y_{n+1})
    +
    A_{t_{n+1}}A_{t_n}^{-}
    G(t_n,Y_n)\Delta W_n,
\end{equation}
where $Y_{0} = X_{0}, h = \frac{T}{N}$, $t_n=nh$, and $\Delta W_n:=W_{t_{n+1}}-W_{t_n}, n = 0,1,\cdots,N-1$. Here, $A_{t}^{-}$ denotes the Moore--Penrose inverse of $A_{t}$, and the factor $A_{t_{n+1}}A_{t_n}^{-}$ accounts for the evolution of the differential subspace between consecutive time levels. Combined with the implicit treatment of the drift, this design ensures the exact preservation of the algebraic constraints at every time step. This constraint-preserving property allows us to carry out the weak error analysis in terms of the differential components of the exact and numerical solutions. Specifically, let $P_t:=A_t^{-}A_t$ denote the orthogonal projector onto the differential subspace $\operatorname{Im}(A_t^\top)$, and set $U_t:=P_tX_t$ and $u_n:=P_{t_n}Y_n$. Under the index-$1$ condition, the continuous differential component $U_t$ satisfies a reduced SDE, whose backward Kolmogorov equation we use to analyze the weak error of the BEM. The same condition ensures that the full state
can be uniquely reconstructed from its differential component through a time-dependent reconstruction map $\Psi$, so that
$X_t = \Psi(t,U_t)$ and $Y_n = \Psi(t_n,u_n)$. In particular, for a sufficiently smooth test function
$\varphi \colon \mathbb{R}^d \to \mathbb{R}$, setting $\psi(u) := \varphi(\Psi(T,u))$, we obtain
\begin{equation*}
    \mathbb E[\varphi(X_T)]-\mathbb E[\varphi(Y_N)]
    =
    \mathbb E[\psi(U_T)]-\mathbb E[\psi(u_N)].
\end{equation*}

To estimate this weak error, we follow the classical backward Kolmogorov approach to weak error analysis (see, e.g., \cite{milstein2004stochastic}) and need to establish sufficiently high spatial regularity of the backward Kolmogorov function associated with the reduced SDE, defined by
\begin{equation*}
    w(t, u):=\mathbb{E}[\psi(U(t,u;T))],
    \quad t\in[0,T],\ u\in\mathbb{R}^d,
\end{equation*}
where $U(t,u;T)$ denotes the value at time $T$ of the solution to the reduced SDE starting from $u$ at time $t$. However, the range of the reduced diffusion coefficient is confined to a time-dependent differential subspace. The associated backward Kolmogorov equation is thus degenerate, and standard regularity results based on uniform ellipticity cannot be applied directly. Instead, we establish the required spatial regularity through a variational-process analysis of the stochastic flow with respect to its initial condition. 
% This analysis is further complicated by the non-globally Lipschitz reduced coefficients. 
%Because these coefficients depend on the time-dependent reconstruction map $\Psi$, their higher-order spatial derivatives generally exhibit polynomial growth. 
This analysis is further complicated by the non-globally Lipschitz reduced coefficients, whose higher-order spatial derivatives exhibit polynomial growth inherited from the original coefficients and the reconstruction map $\Psi$. Consequently, the associated higher-order variational equations involve products of lower-order variational processes multiplied by polynomially growing coefficients. We exploit the variational structure and coercivity estimates of the reduced SDE to establish moment bounds with polynomial growth in the initial value for higher-order variational processes, together with uniform moment estimates for their associated difference quotients. For a prescribed target weak convergence order $p \in \mathbb{N}$, the resulting flow derivatives, together with these estimates, justify successive differentiation under the expectation defining $w$ and yield polynomial growth bounds for its spatial derivatives up to order $2p+2$. Finally, once the backward Kolmogorov equation has been established, differentiating its integral form with respect to the spatial variable and using these bounds yields time-Lipschitz estimates for the spatial derivatives of $w$ up to order $2p$ (see Theorem~\ref{thm:app-kolmogorov} in Appendix~\ref{app:flow-estimates}).

We establish an abstract weak convergence theorem for constraint-preserving one-step methods for \eqref{eq:sdae} with time-dependent differential and algebraic subspaces, which reduces the global weak error analysis to suitable one-step weak error and moment estimates; see Theorem~\ref{thm:weak_convergence_sdae}.
To apply this abstract framework to the BEM introduced above, we prove unique solvability of the implicit update for sufficiently small stepsizes by exploiting the one-sided monotonicity of the reduced drift (see Proposition~\ref{prop:wellposed_manifold_BE}), and establish uniform moment bounds of every prescribed order for the numerical solution under a stepsize restriction that may depend on the prescribed moment order (see Lemma~\ref{lem:moment_Y_nonglobal}). For the one-step weak error analysis, we introduce a frozen-coefficient Euler step as an intermediate approximation between the exact reduced SDE evolution and the reduced BEM update. Combining this intermediate approximation with the established Kolmogorov regularity estimates, we show that the two resulting one-step comparisons admit polynomially weighted weak error bounds of order $h^2$ (see Propositions~\ref{prop:exact-vs-frozen-BE} and \ref{prop:frozen-vs-BE-implicit}). Consequently, the abstract weak convergence theorem yields global weak convergence of order one for test functions in $C_{\mathrm{pol}}^4(\mathbb{R}^d;\mathbb{R})$; see Theorem~\ref{thm:BE-weak-order-one}.

The remainder of the paper is organized as follows. Section~\ref{sec:index1-setting} introduces the index-$1$ structure, the algebraic reconstruction, and the reduced SDE. Section~\ref{sec:BE-weak-analysis} establishes the abstract weak convergence theorem and applies it to the BEM. Section~\ref{sec:experiments} presents the numerical experiments, and Section~\ref{sec:conclusion} concludes the paper. The Kolmogorov regularity result and its variational-process analysis are presented in Appendix~\ref{app:flow-estimates}.

\section{Index-1 SDAEs and the reduced formulation}\label{sec:index1-setting}

In this section, we introduce the structural assumptions on the index-$1$ SDAEs \eqref{eq:sdae} and derive the reduced SDE for the differential component. Let $T>0$, $d,m\in\N$, and $W$ be an $m$-dimensional standard Brownian motion on a filtered probability space $(\Omega,\mathcal{F},\{\mathcal{F}_t\}_{t\in[0,T]},\mathbb{P})$ satisfying the usual conditions, with respect to the filtration $\{\mathcal{F}_t\}_{t \in [0,T]}$. The matrix function $A \colon [0,T] \to \R^{d\times d}$ and the coefficients $F \colon [0,T] \times \R^d\to\R^d$ and $G \colon [0,T]\times\R^d\to\R^{d\times m}$ are deterministic, with $A_t:=A(t)$.

We use the following notation. Let $\langle\cdot,\cdot\rangle$ and $|\cdot|$ denote the Euclidean inner product and norm, respectively. For any matrix $H$, let $H^\top$, $|H|$, $\operatorname{Im}(H)$, and $\operatorname{Ker}(H)$ denote its transpose, Frobenius norm, image, and kernel, respectively. For multilinear maps, $|\cdot|$ denotes the induced operator norm, using the Euclidean norm for vector outputs and the Frobenius norm for matrix outputs. For $1\leq q<\infty$, $L^q$ denotes the space of random
vectors with finite $q$th moments. We use $D_x$ and $D_u$ for spatial differentiation, and $\dot{H}_t$ and $\ddot{H}_t$ for the first and second time derivatives of $H_t$, respectively. Let $\N=\{1,2,\cdots\}$ and $\N_0=\N\cup\{0\}$. For $k \in \N_0$, $C^k(\R^d;\R)$ denotes the space of $k$ times continuously differentiable functions, and $C_{\mathrm{pol}}^k(\R^d;\R)$ its subclass of functions whose derivatives through order $k$, including the functions themselves, have polynomial growth. For $j \geq 1$, let $I_j:=\{1,\cdots,j\}$, $\Pi_j$ be the set of partitions of $I_j$ into nonempty blocks, and $\Pi_j^*$ its subset consisting of partitions with at least two blocks. Throughout, $C$ denotes a generic positive constant independent of the stepsize, which may depend on fixed parameters and vary from line to line.

\subsection{Matrix structure and well-posedness}\label{sec:index1-conditions}

\begin{assumption}\label{ass:At-structure}
    The matrix $A_t$ is twice continuously differentiable in $t$ on $[0,T]$. There exists $r\in\{1,\cdots,d-1\}$ such that $\operatorname{rank}(A_t)=r$ for all $t\in[0,T]$.
\end{assumption}

Under Assumption \ref{ass:At-structure}, the Moore--Penrose pseudo-inverse $A_t^{-}$ satisfies $\operatorname{rank}(A_t^{-})=\operatorname{rank}(A_t)=r$ for all $t\in[0,T]$, and the constant-rank differentiation formula in~\cite[Theorem~4.3]{GolubPereyra1973} shows that $A_t^{-}$ is also twice continuously differentiable in $t$ on $[0,T]$. Define $P_t:=A_t^{-}A_t$, $Q_t:=I-P_t$, and $R_t:=I-A_tA_t^{-}$. By the Moore--Penrose identities, these are the orthogonal projectors onto the differential subspace $\operatorname{Im}(A_t^\top)$, the algebraic subspace $\operatorname{Ker}(A_t)$, and $\operatorname{Ker}(A_t^\top)$, respectively. Hence $|P_tx|\leq|x|$ for all $x\in\R^d$. Left multiplication by $R_t$ extracts the algebraic equations, and $A_tQ_t=R_tA_t=0$. By Assumption \ref{ass:At-structure}, compactness of $[0,T]$ and the product rule give a constant $C>0$ such that
\begin{equation}\label{eq:matrix-uniform-bounds}
    |A_t|+|A_t^{-}|+|\dot{A}_t|+|\dot{A_t^{-}}|+|\dot{P}_t|+|\ddot{P}_t|+|\dot{Q}_t|+|\dot{R}_t|\leq C,\quad t \in [0,T].
\end{equation}
The fundamental theorem of calculus then gives
\begin{equation}\label{eq:matrix-time-lipschitz}
    |A_t^{-}-A_s^{-}|+|P_t-P_s|+|Q_t-Q_s|+|R_t-R_s|+|\dot{P}_t-\dot{P}_s|\leq C|t-s|,\quad s, t \in [0,T].
\end{equation}

We adopt the following definition of index-$1$ SDAEs \cite{MR4915812, winkler2003stochastic}.

\begin{definition}\label{def:index-one-SDAE}
    The SDAE \eqref{eq:sdae} is said to have index $1$ if the noise sources do not appear in the algebraic constraints and the algebraic equations are globally uniquely solvable.
\end{definition}

Throughout, we assume that \eqref{eq:sdae} has index $1$. Thus
\begin{equation}\label{eq:algebraic-noise}
    R_tG(t,x)=0,\quad t \in [0,T], x \in \R^{d}.
\end{equation}
For every $t\in[0,T]$ and $u\in\operatorname{Im}(P_t)$, the algebraic equation
\begin{equation}\label{eq:v(t,x)}
    A_tv+R_tF(t,u+v)=0,\quad v \in \R^d,
\end{equation}
has a unique solution, denoted by $\widehat V(t,u)$. Indeed, $A_tv\in\operatorname{Im}(A_t)$ and $R_tF(t,u+v)\in\operatorname{Ker}(A_t^\top)$ are orthogonal. Thus \eqref{eq:v(t,x)} is equivalent to $v\in\operatorname{Ker}(A_t)=\operatorname{Im}(Q_t)$ and $R_tF(t,u+v)=0$. We extend $\widehat V$ to all $x\in\R^d$ by setting
\begin{equation*}
    \widehat V(t,x):=\widehat V(t,P_tx),\quad t \in [0,T], x \in \R^{d}.
\end{equation*}
For each $t\in[0,T]$, let $\mathcal M_t:=\{x\in\R^d:R_tF(t,x)=0\}$ denote the algebraic constraint set at time $t$. If $x\in\mathcal M_t$, then $Q_tx$ solves \eqref{eq:v(t,x)} with $u=P_tx$. By uniqueness,
\begin{equation*}
    Q_tx=\widehat V(t,P_tx),\quad x=P_tx+\widehat V(t,P_tx),\quad x \in \mathcal M_t.
\end{equation*}
To simplify the differentiation of the reconstruction map and the calculation of the reduced coefficients, we write
\begin{equation*}
    \Psi(t,u):=P_tu+\widehat V(t,u),\quad t \in [0,T], u \in \R^{d}.
\end{equation*}
The algebraic reconstruction map $\widehat V(t,\cdot)$ gives the algebraic component associated with $P_tu$. The reconstruction map $\Psi(t,\cdot)$ gives the unique point on $\mathcal M_t$ with differential component $P_tu$. The projector identities and \eqref{eq:v(t,x)} give, for $t\in[0,T]$, $u\in\R^d$, and $x\in\mathcal M_t$,
\begin{equation}\label{eq:reconstruction-identities}
    P_t\Psi(t,u)=P_tu,\quad Q_t\Psi(t,u)=\widehat V(t,u),\quad \Psi(t,u)=\Psi(t,P_tu)\in\mathcal M_t,\quad \Psi(t,P_tx)=x.
\end{equation}

Fix an integer $p\geq1$ as the target weak order and set $D_x^0F=F$ and $D_x^0G=G$. We impose the following assumption on \eqref{eq:sdae}.

\begin{assumption}\label{ass:global-weak}
    Suppose that the following conditions are satisfied.
    \begin{itemize}
        \item[(A1)] The coefficients $F$ and $G$, together with their derivatives appearing below, are jointly continuous in $(t,x)$. There exist constants $C>0$ and $l\geq1$ such that
        \begin{gather}
            |D_x^jF(t,x)|+|D_x^jG(t,x)|\leq C(1+|x|^l),\quad 0 \leq j \leq 2p+2, t \in [0,T], x \in \R^d,\label{eq:FG-spatial-growth}
            \\|\partial_tF(t,x)|+|\partial_tG(t,x)|\leq C(1+|x|^l),\quad t \in [0,T], x \in \R^d.\label{eq:FG-time-growth}
        \end{gather}
        \item[(A2)] For every $\lambda>0$, there exists a constant $K_\lambda>0$ such that
        \begin{equation}\label{eq:FG-coercivity}
            \langle P_tx,A_t^{-}F(t,x)\rangle
            +\lambda|A_t^{-}G(t,x)|^2
            \leq K_\lambda(1+|P_tx|^2),
            \quad t \in [0,T], x \in \mathcal{M}_t.
        \end{equation}
        Moreover, there exist constants $p_0>4p+4$ and $L_{p_0}>0$ such that, for every tangent vector $y\in\R^d$ satisfying $R_tD_xF(t,x)y=0$,
        \begin{equation}\label{eq:FG-tangent-monotonicity}
            \langle A_t^{-}D_xF(t,x)y,P_ty\rangle
            +\frac{p_0-1}{2}|A_t^{-}D_xG(t,x)y|^2
            \leq L_{p_0}|P_ty|^2,\quad t \in [0,T], x \in \mathcal{M}_t.
        \end{equation}

        \item[(A3)] The matrix function $J(t,x):=A_t+R_tD_xF(t,x)$ is continuous and nonsingular on $[0,T]\times\R^d$. Moreover, there exists $L_J>0$ such that $|J(t,x)^{-1}| \leq L_J$ for all $t \in [0,T]$ and $x \in \R^d$.

        \item[(A4)] The initial value $X_0$ is deterministic and belongs to $\mathcal{M}_0$.
    \end{itemize}
\end{assumption}

To establish the well-posedness of \eqref{eq:sdae} and estimate the reduced coefficients in Section \ref{sec:reduced-coefficients}, we first derive regularity and growth bounds for the reconstruction map $\Psi$.

\begin{lemma}\label{lem:reconstruction-regularity}
    Suppose that Assumptions \ref{ass:At-structure} and \ref{ass:global-weak} hold. Then $\partial_t\Psi$ and $D_u^k\Psi$, $1\leq k\leq2p+2$, exist and are jointly continuous in $(t,u)$. Moreover, there exists $C>0$ such that
    \begin{gather}
        |\Psi(t,u)|\leq C(1+|u|),\quad |\partial_t\Psi(t,u)|\leq C(1+|u|^l),\quad t \in [0,T], u \in \R^{d},\label{eq:reconstruction-linear-growth}
        \\|D_u^k\Psi(t,u)|\leq C(1+|u|^{(k-1)l}),\quad 1 \leq k \leq 2p+2, t \in [0,T], u \in \R^{d}.\label{eq:reconstruction-derivative-estimates}
    \end{gather}
\end{lemma}

\begin{proof}
    Since $\operatorname{Ker}(A_t)=\operatorname{Ker}(P_t)$, the conditions $P_tx=P_tu$ and $x\in\mathcal{M}_t$ are equivalent to
    \begin{equation*}
        A_t(x-u)+R_tF(t,x)=0.
    \end{equation*}
    At the unique solution $x=\Psi(t,u)$, the Jacobian with respect to $x$ is $J(t,\Psi(t,u))$, which is nonsingular by Assumption \ref{ass:global-weak}. The implicit function theorem gives the stated regularity, and implicit differentiation yields
    \begin{gather*}
        D_u\Psi(t,u)=J(t,\Psi(t,u))^{-1}A_t,
        \\J(t,\Psi(t,u))\partial_t\Psi(t,u)=\dot{A}_t\bigl(u-\Psi(t,u)\bigr)-\dot{R}_tF(t,\Psi(t,u))-R_t\partial_tF(t,\Psi(t,u)).
    \end{gather*}
    The first identity, \eqref{eq:matrix-uniform-bounds}, and Assumption \ref{ass:global-weak} give the uniform bound
    \begin{equation*}
        |D_u\Psi(t,u)|\leq |J(t,\Psi(t,u))^{-1}|\,|A_t|\leq C.
    \end{equation*}
    Continuity of $\Psi(t,0)$ in $t$ on $[0,T]$ gives $\sup\limits_{t\in[0,T]}|\Psi(t,0)|<\infty$. Integrating the spatial derivative along the segment from $0$ to $u$ therefore yields
    \begin{equation*}
        \Psi(t,u)=\Psi(t,0)+\int_0^1D_u\Psi(t,ru)u\,\mathrm{d}r.
    \end{equation*}
    Hence
    \begin{equation*}
        |\Psi(t,u)|\leq|\Psi(t,0)|+\int_0^1|D_u\Psi(t,ru)u|\,\mathrm{d}r\leq C(1+|u|).
    \end{equation*}
    Using \eqref{eq:FG-spatial-growth} and \eqref{eq:FG-time-growth} at $x=\Psi(t,u)$ together with the linear growth of $\Psi$, we obtain
    \begin{align*}
        |\partial_t\Psi(t,u)|
        \leq&~C\bigl(|u|+|\Psi(t,u)|+|F(t,\Psi(t,u))|+|\partial_tF(t,\Psi(t,u))|\bigr)
        \\\leq&~C\bigl(1+|u|+|u|^l\bigr)
        \leq C(1+|u|^{l}),
    \end{align*}
    where the last inequality uses $l\geq 1$. This proves \eqref{eq:reconstruction-linear-growth}. The uniform bound on $D_u\Psi$ gives \eqref{eq:reconstruction-derivative-estimates} for $k=1$.

    We prove the remaining cases of \eqref{eq:reconstruction-derivative-estimates} by induction on $k$. Fix $2\leq k\leq 2p+2$ and suppose that \eqref{eq:reconstruction-derivative-estimates} holds for each order $1\leq j<k$. For $\zeta_1,\cdots,\zeta_k\in\R^d$, the chain rule~\cite[Theorem 2.1]{CLARK2013109} for the implicit equation gives
    \begin{align*}
        &~J(t,\Psi(t,u))D_u^k\Psi(t,u)(\zeta_1,\cdots,\zeta_k)
        \\*=&~-R_t\sum\limits_{\pi\in\Pi_k^*}D_x^{|\pi|}F(t,\Psi(t,u))
        \bigl(D_u^{|B|}\Psi(t,u)(\zeta_i:i\in B):B\in\pi\bigr).
    \end{align*}
    Since each $\pi\in\Pi_k^*$ has at least two blocks, $1\leq |B|\leq k-1$ for every $B\in\pi$. The induction hypothesis thus applies to each factor $D_u^{|B|}\Psi(t,u)$. Using these estimates, the bounds on $J^{-1}$ and $R_t$, and \eqref{eq:FG-spatial-growth} at $\Psi(t,u)$, we obtain
    \begin{equation*}
        |D_u^k\Psi(t,u)|
        \leq C\sum\limits_{\pi\in\Pi_k^*}(1+|u|^l)
        \prod_{B\in\pi}(1+|u|^{(|B|-1)l})
        \leq C(1+|u|^{(k-1)l}).
    \end{equation*}
    Indeed, $|\pi|\geq2$ and $\sum\limits_{B\in\pi}|B|=k$ give $l+\sum\limits_{B\in\pi}(|B|-1)l=(k-|\pi|+1)l\leq(k-1)l$.
\end{proof}

We now use Lemma \ref{lem:reconstruction-regularity} to establish the well-posedness of \eqref{eq:sdae}.

\begin{proposition}\label{prop:sdae-wellposedness}
    Suppose that Assumptions \ref{ass:At-structure} and \ref{ass:global-weak} hold. Then \eqref{eq:sdae} admits a unique strong solution $\{X_t\}_{t\in[0,T]}$. This solution is an $\R^d$-valued continuous adapted semimartingale that starts from the prescribed initial value $X_0$ and, with probability one, satisfies the algebraic constraint $X_t\in\mathcal{M}_t$ and 
    \begin{equation}\label{eq:sdae_integral}
        \int_0^t A_s\,\mathrm{d}X_s
        =\int_0^t F(s,X_s)\,\mathrm{d}s
        +\int_0^t G(s,X_s)\,\mathrm{d}W_s,\quad t \in [0,T].
    \end{equation}
\end{proposition}

\begin{proof}
    To extend the coercivity bound \eqref{eq:FG-coercivity} from $\mathcal M_t$ to all of $\R^d$ as required by \cite[Theorem~1]{MR4915812}, we use $\Psi$ to extend the coefficients while retaining the algebraic part $R_tF(t,x)$. Set
    \begin{equation*}
        \bar F(t,x):=(I-R_t)F(t,\Psi(t,x))+R_tF(t,x),\quad
        \bar G(t,x):=G(t,\Psi(t,x)).
    \end{equation*}
    We have $R_t\bar F(t,x)=R_tF(t,x)$, and \eqref{eq:algebraic-noise} gives $R_t\bar G(t,x)=0$. Thus the extended SDAE has the same algebraic constraints as \eqref{eq:sdae}. Moreover,
    \begin{equation*}
        A_t+R_tD_x\bar F(t,x)=A_t+R_tD_xF(t,x)=J(t,x),
    \end{equation*}
    so the index-$1$ condition and the uniform bound on the inverse Jacobian are preserved. By \eqref{eq:FG-spatial-growth} and Lemma \ref{lem:reconstruction-regularity}, the extended coefficients are locally Lipschitz continuous in $x$, uniformly in $t$. Using $A_t^{-}R_t=0$, $P_t\Psi(t,x)=P_tx$, and \eqref{eq:FG-coercivity} at $\Psi(t,x)\in\mathcal M_t$ with $\lambda=\frac{1}{2}$, we obtain
    \begin{align*}
        \langle P_tx,A_t^{-}\bar F(t,x)\rangle
        +\frac{1}{2}|A_t^{-}\bar G(t,x)|^2
        =&~\langle P_t\Psi(t,x),A_t^{-}F(t,\Psi(t,x))\rangle
        +\frac{1}{2}|A_t^{-}G(t,\Psi(t,x))|^2
        \\\leq&~K_{\frac{1}{2}}(1+|P_t\Psi(t,x)|^2)
        =K_{\frac{1}{2}}(1+|P_tx|^2)
        \leq K_{\frac{1}{2}}(1+|x|^2),
    \end{align*}
    where the last inequality uses $|P_tx|\leq|x|$. Thus the hypotheses of \cite[Theorem 1]{MR4915812} are satisfied, and the extended SDAE admits a unique solution $X$ with the prescribed initial value.

    The proof of the cited theorem reconstructs the solution as $X_t=\Psi(t,U_t)\in\mathcal M_t$, where $U_t=P_tX_t$ solves the associated reduced SDE. By Lemma \ref{lem:reconstruction-regularity}, It\^o's formula applies to $\Psi(t,U_t)$ and shows that $X$ is a continuous adapted semimartingale. By \eqref{eq:reconstruction-identities}, $\Psi(t,x)=x$ for every $x\in\mathcal M_t$. The definitions of the extended coefficients therefore give
    \begin{equation*}
        \bar F(t,x)=F(t,x),\quad
        \bar G(t,x)=G(t,x),\quad x \in \mathcal M_t.
    \end{equation*}
    Since $X_t\in\mathcal M_t$, $X$ satisfies \eqref{eq:sdae_integral} and is a strong solution of \eqref{eq:sdae}. For uniqueness, let $Y$ be any strong solution. Integrating $R_s$ against both sides of \eqref{eq:sdae_integral} for $Y$ and using $R_sA_s=0$ and \eqref{eq:algebraic-noise}, we obtain an event of probability one on which $\int_0^t R_sF(s,Y_s)\,\mathrm{d}s=0$ for all $t\in[0,T]$. On this event, continuity of the integrand gives $Y_t\in\mathcal M_t$ for all $t\in[0,T]$. 
    %Hence $Y$ also solves the extended SDAE, whose uniqueness gives $Y=X$.
    By the reconstruction identities, $Z_t=\Psi(t,P_tZ_t)$ for $Z=X,Y$. Setting $U_t^Z:=P_tZ_t$ and applying the product rule, we obtain
    \begin{align*}
    \mathrm{d}U_t^Z
    =
    \big(
        A_t^{-}F(t,\Psi(t,U_t^Z))
        +\dot{P}_t\Psi(t,U_t^Z)
    \big)\mathrm{d}t
    +A_t^{-}G(t,\Psi(t,U_t^Z))\mathrm{d}W_t,
    \quad U_0^Z=P_0X_0.
    \end{align*}
     Since $F$, $G$, and $\Psi$ are locally Lipschitz continuous in the spatial variable, pathwise uniqueness for this SDE gives $P_tX_t=P_tY_t$ for all $t\in[0,T]$ almost surely. The reconstruction identities then imply $X=Y$.
\end{proof}

\subsection{The reduced SDE and coefficient estimates}\label{sec:reduced-coefficients}

Set $U_t:=P_tX_t$, so that $U_0=P_0X_0$. By Proposition \ref{prop:sdae-wellposedness} and \eqref{eq:reconstruction-identities}, we have
\begin{equation}\label{eq:physical-reconstruction}
    X_t=\Psi(t,U_t),\quad U_t=P_tX_t\in\operatorname{Im}(P_t).
\end{equation}
Multiplying \eqref{eq:sdae} on the left by $A_t^{-}$ and using $A_t^{-}A_t=P_t$, we obtain
\begin{equation*}
    P_t\,\mathrm{d}X_t=A_t^{-}F(t,X_t)\,\mathrm{d}t+A_t^{-}G(t,X_t)\,\mathrm{d}W_t.
\end{equation*}
Since $P_t$ depends on time, the product rule gives
\begin{equation*}
    \mathrm{d}U_t=\dot{P}_tX_t\,\mathrm{d}t+P_t\,\mathrm{d}X_t
    =\bigl(A_t^{-}F(t,X_t)+\dot{P}_tX_t\bigr)\,\mathrm{d}t+A_t^{-}G(t,X_t)\,\mathrm{d}W_t.
\end{equation*}
To allow differentiation in any spatial direction, we define the reduced coefficients on $\R^d$ by
\begin{equation}\label{eq:unconstrained_objects_BE}
    \widehat{f}(t,u):=A_t^{-}F\bigl(t,\Psi(t,u)\bigr),\quad
    g(t,u):=A_t^{-}G\bigl(t,\Psi(t,u)\bigr),\quad f(t,u):=\widehat{f}(t,u)+\dot{P}_t\Psi(t,u).
\end{equation}
Using \eqref{eq:physical-reconstruction}, we obtain the reduced SDE~\cite[(16)]{MR4915812}
\begin{equation}\label{eq:sde1}
    U_t-U_0=\int_0^t f(s,U_s)\,\mathrm{d}s+\int_0^t g(s,U_s)\,\mathrm{d}W_s,\quad t \in [0,T].
\end{equation}
By \eqref{eq:reconstruction-identities} and \eqref{eq:unconstrained_objects_BE}, the reduced coefficients satisfy
\begin{equation*}
    \widehat{f}(t,u)=\widehat{f}(t,P_tu),\quad
    f(t,u)=f(t,P_tu),\quad g(t,u)=g(t,P_tu),\quad t \in [0,T], u \in \R^d.
\end{equation*}
Moreover, $P_tA_t^{-}=A_t^{-}$ implies
\begin{equation}\label{eq:reduced-range-identities}
    P_t\widehat{f}(t,u)=\widehat{f}(t,u),\quad P_tg(t,u)=g(t,u),\quad t \in [0,T], u \in \R^{d}.
\end{equation}

The following lemmas transfer the coefficient assumptions to the reduced SDE.

\begin{lemma}\label{lem:fg-regularity}
    Suppose that Assumptions \ref{ass:At-structure} and \ref{ass:global-weak} hold. For each $c\in\{f,\widehat f,g\}$, the derivatives $\partial_t c$ and $D_u^k c$, $1\leq k\leq2p+2$, exist and are jointly continuous in $(t,u)$. Moreover, there exists $C>0$ such that, for $0\leq s\leq t\leq T$ and $u\in\R^d$,
    \begin{gather}
        |f(t,u)|+|\widehat{f}(t,u)|+|g(t,u)|\leq C(1+|u|^l),\label{eq:fg-growth}
        \\|f(t,u)-f(s,u)|+|g(t,u)-g(s,u)|\leq C(1+|u|^{2l})(t-s),\label{eq:fg-time-reg}
        \\|D_u^kf(t,u)|+|D_u^kg(t,u)|\leq C(1+|u|^{kl}), \quad 1 \leq k \leq 2p+2,\label{eq:fg-derivative-growth}
        \\|\partial_t\widehat{f}(t,u)|+|D_u\widehat{f}(t,u)|+|D_u^2\widehat{f}(t,u)|\leq C(1+|u|^{2l}).\label{eq:hatf-derivative-growth}
    \end{gather}
\end{lemma}

\begin{proof}
    By \eqref{eq:unconstrained_objects_BE}, \eqref{eq:matrix-uniform-bounds}, \eqref{eq:FG-spatial-growth}, and \eqref{eq:reconstruction-linear-growth},
    \begin{align*}
        |f(t,u)|+|\widehat{f}(t,u)|
        \leq&~2|A_t^{-}|\,|F(t,\Psi(t,u))|+|\dot{P}_t|\,|\Psi(t,u)|
        \\\leq&~C\bigl(1+|\Psi(t,u)|^l+|\Psi(t,u)|\bigr)
        \leq C(1+|u|^l).
    \end{align*}
    Here $l\geq1$ allows us to absorb the linear term in the drift. Similarly, the growth bound for $G$ at $\Psi(t,u)$ gives
    \begin{equation*}
        |g(t,u)|\leq |A_t^{-}|\,|G(t,\Psi(t,u))|
        \leq C(1+|\Psi(t,u)|^l)\leq C(1+|u|^l).
    \end{equation*}
    Together these estimates prove \eqref{eq:fg-growth}. The chain rule gives
    \begin{equation}\label{eq:reduced-chain-rule}
        D_u\widehat{f}(t,u)=A_t^{-}D_xF(t,\Psi(t,u))D_u\Psi(t,u),\quad D_ug(t,u)=A_t^{-}D_xG(t,\Psi(t,u))D_u\Psi(t,u).
    \end{equation}
    For $1\leq k\leq2p+2$, the chain rule, \eqref{eq:FG-spatial-growth}, and \eqref{eq:reconstruction-derivative-estimates} give
    \begin{align*}
        &~|D_u^kf(t,u)|+|D_u^kg(t,u)|
        \\*\leq&~ C|D_u^k\Psi(t,u)|
        +C\sum\limits_{\pi\in\Pi_k}\bigl(|D_x^{|\pi|}F(t,\Psi(t,u))|+|D_x^{|\pi|}G(t,\Psi(t,u))|\bigr)
        \prod_{B\in\pi}|D_u^{|B|}\Psi(t,u)|
        \\\leq&~ C(1+|u|^{(k-1)l})
        +C\sum\limits_{\pi\in\Pi_k}(1+|u|^l)\prod_{B\in\pi}(1+|u|^{(|B|-1)l})
        \\\leq&~ C(1+|u|^{kl}),
    \end{align*}
    since $l+\sum\limits_{B\in\pi}(|B|-1)l=(k-|\pi|+1)l\leq kl$. This proves \eqref{eq:fg-derivative-growth}. For $D_u^k\widehat{f}$, the same estimate holds with the first term omitted. The product and chain rules give the time derivatives
    \begin{align*}
        \partial_t\widehat{f}(t,u)
        =&~\dot{A_t^{-}}F(t,\Psi(t,u))+A_t^{-}\partial_tF(t,\Psi(t,u)) +A_t^{-}D_xF(t,\Psi(t,u))\partial_t\Psi(t,u),
        \\\partial_tg(t,u)
        =&~\dot{A_t^{-}}G(t,\Psi(t,u))+A_t^{-}\partial_tG(t,\Psi(t,u)) +A_t^{-}D_xG(t,\Psi(t,u))\partial_t\Psi(t,u).
    \end{align*}
    By \eqref{eq:FG-spatial-growth}, \eqref{eq:FG-time-growth}, and \eqref{eq:reconstruction-linear-growth},
    \begin{equation*}
        |\partial_t\widehat{f}(t,u)|+|\partial_tg(t,u)|\leq C\bigl(1+|u|^l+(1+|u|^l)|\partial_t\Psi(t,u)|\bigr)\leq C(1+|u|^{2l}).
    \end{equation*}
    Since $\partial_tf=\partial_t\widehat{f}+\ddot{P}_t\Psi+\dot{P}_t\partial_t\Psi$, \eqref{eq:matrix-uniform-bounds} and \eqref{eq:reconstruction-linear-growth} give
    \begin{equation*}
        |\partial_tf(t,u)|\leq |\partial_t\widehat{f}(t,u)|+|\ddot{P}_t|\,|\Psi(t,u)|+|\dot{P}_t|\,|\partial_t\Psi(t,u)|\leq C(1+|u|^{2l}).
    \end{equation*}
    Integrating in time yields
    \begin{align*}
        |f(t,u)-f(s,u)|+|g(t,u)-g(s,u)|
        \leq&~\int_s^t\bigl(|\partial_rf(r,u)|+|\partial_rg(r,u)|\bigr)\,\mathrm{d}r
        \\\leq&~\int_s^t C(1+|u|^{2l})\,\mathrm{d}r=C(1+|u|^{2l})(t-s),
    \end{align*}
    proving \eqref{eq:fg-time-reg}. Taking $k=1,2$ in the bound for $D_u^k\widehat{f}$ and using the estimate for $\partial_t\widehat{f}$ gives \eqref{eq:hatf-derivative-growth}. The chain rule also gives joint continuity.
\end{proof}

\begin{lemma}\label{lem:variational-coercivity}
    Suppose that Assumptions \ref{ass:At-structure} and \ref{ass:global-weak} hold. Then there exists a constant $C>0$ such that
    \begin{gather}
        \langle D_uf(t,u)y,y\rangle+\frac{p_0-1}{2}|D_ug(t,u)y|^2
        \leq C|y|^2,\quad t \in [0,T], u, y \in \R^{d},\label{eq:full-variational}
        \\\langle\widehat{f}(t,u)-\widehat{f}(t,v),u-v\rangle
        \leq L_{p_0}|u-v|^2,\quad t \in [0,T], u, v \in \operatorname{Im}(P_t).\label{eq:fhat-one-sided}
    \end{gather}
    Moreover, for every $\lambda>0$ there exists $C>0$ such that
    \begin{equation}\label{eq:reduced-individual-coercivity}
        \langle u,c(t,u)\rangle+\lambda|g(t,u)|^2
        \leq C(1+|u|^2),\quad t \in [0,T], u \in \R^{d}, c \in \{f,\widehat f\}.
    \end{equation}
\end{lemma}

\begin{proof}
    By \eqref{eq:reconstruction-identities}, $P_t\Psi(t,u)=P_tu$ and $R_tF(t,\Psi(t,u))=0$. Differentiating these identities with respect to $u$ in the direction $y$ gives $P_tD_u\Psi(t,u)y=P_ty$ and $R_tD_xF(t,\Psi(t,u))D_u\Psi(t,u)y=0$. By \eqref{eq:unconstrained_objects_BE}, $D_uf=D_u\widehat f+\dot P_tD_u\Psi$. Since $P_tA_t^{-}=A_t^{-}$, \eqref{eq:reduced-chain-rule} and \eqref{eq:FG-tangent-monotonicity} yield
    \begin{align*}
        &~\langle D_uf(t,u)y,y\rangle
          +\frac{p_0-1}{2}|D_ug(t,u)y|^2
        \\*=&~\langle D_u\widehat{f}(t,u)y,y\rangle
          +\frac{p_0-1}{2}|D_ug(t,u)y|^2
          +\langle\dot P_tD_u\Psi(t,u)y,y\rangle
        \\=&~\langle A_t^{-}D_xF(t,\Psi(t,u))D_u\Psi(t,u)y,P_ty\rangle
          +\frac{p_0-1}{2}|A_t^{-}D_xG(t,\Psi(t,u))D_u\Psi(t,u)y|^2
        \\*&~+\langle\dot P_tD_u\Psi(t,u)y,y\rangle
        \\\leq&~L_{p_0}|P_ty|^2
          +|\dot P_t|\,|D_u\Psi(t,u)|\,|y|^2
          \leq C|y|^2.
    \end{align*}
    The last inequality uses $|P_ty|\leq|y|$, \eqref{eq:matrix-uniform-bounds}, and \eqref{eq:reconstruction-derivative-estimates} with $k=1$. This proves \eqref{eq:full-variational}. Dropping the nonnegative diffusion term in \eqref{eq:FG-tangent-monotonicity} with tangent direction $D_u\Psi(t,u)y$ gives $\langle D_u\widehat{f}(t,u)y,y\rangle\leq L_{p_0}|P_ty|^2$. Integrating along the line segment from $v$ to $u$ yields
    \begin{align*}
        \langle\widehat{f}(t,u)-\widehat{f}(t,v),u-v\rangle
        =&~\int_0^1\langle D_u\widehat{f}(t,v+r(u-v))(u-v),u-v\rangle\,\mathrm{d}r
        \\\leq&~\int_0^1L_{p_0}|P_t(u-v)|^2\,\mathrm{d}r
        \\=&~L_{p_0}|P_t(u-v)|^2=L_{p_0}|u-v|^2,\quad u, v \in \operatorname{Im}(P_t).
    \end{align*}
    This proves \eqref{eq:fhat-one-sided}. Using \eqref{eq:reconstruction-identities}, \eqref{eq:reduced-range-identities}, and \eqref{eq:FG-coercivity} for the first estimate, and the boundedness of $\dot P_t$ and the linear growth of $\Psi$ for the second, we obtain
    \begin{align*}
        \langle u,\widehat{f}(t,u)\rangle+\lambda|g(t,u)|^2
        =&~\langle P_t\Psi(t,u),A_t^{-}F(t,\Psi(t,u))\rangle+\lambda|A_t^{-}G(t,\Psi(t,u))|^2
        \\\leq&~K_\lambda(1+|P_t\Psi(t,u)|^2)\leq C(1+|u|^2),
        \\|\langle u,f(t,u)-\widehat{f}(t,u)\rangle|
        =&~|\langle u,\dot{P}_t\Psi(t,u)\rangle|
        \leq C|u|(1+|u|)\leq C(1+|u|^2).
    \end{align*}
    Together these bounds prove \eqref{eq:reduced-individual-coercivity} for both choices of $c$.
\end{proof}

Combining the estimates in Lemmas \ref{lem:fg-regularity} and \ref{lem:variational-coercivity} yields existence, uniqueness, and moment bounds for the reduced SDE.

\begin{lemma}\label{lem:unconstrained_flow_moment}
    Suppose that Assumptions \ref{ass:At-structure} and \ref{ass:global-weak} hold. Then for each $s\in[0,T]$ and $u\in\R^d$, the reduced SDE \eqref{eq:sde1} has a unique strong solution $U(s,u;\cdot)$ on $[s,T]$ with $U(s,u;s)=u$. Moreover, for every $q\geq2$, there exists $C>0$ such that
    \begin{equation}\label{eq:unconstrained-flow-moment}
        \sup_{0\leq s\leq t\leq T}\E[|U(s,u;t)|^q]\leq C(1+|u|^q),\quad u \in \R^{d}.
    \end{equation}
\end{lemma}

\begin{proof}
    Lemma \ref{lem:fg-regularity} gives local Lipschitz continuity; \eqref{eq:fg-growth} and \eqref{eq:fg-derivative-growth} verify condition \eqref{eq:app-sde-growth} for $b=f$ and $\sigma=g$ with $K=1$. Estimate \eqref{eq:full-variational} gives \eqref{eq:app-sde-variational} with $p_0>4p+4>2K$. Condition \eqref{eq:app-sde-coercivity} follows from \eqref{eq:reduced-individual-coercivity} with $c=f$. Lemma \ref{lem:app-state} therefore gives existence and uniqueness, together with \eqref{eq:unconstrained-flow-moment}.
\end{proof}

\section{Weak convergence analysis}\label{sec:BE-weak-analysis}

Following the backward Kolmogorov approach in~\cite{MR844521,milstein2004stochastic} and the weak convergence argument for constraint-preserving SDAE schemes in~\cite{ZHU2026110939}, we use the reduced SDE to derive a global weak error bound. We then apply this bound to prove weak order one for the BEM.

\subsection{Main theorem and Kolmogorov regularity}\label{sec:weak-framework}
For a constraint-preserving scheme, the differential component $u_n=P_{t_n}Y_n$ determines the numerical solution through $Y_n=\Psi(t_n,u_n)$. Starting from $u_n$, we compare the expected values of the backward Kolmogorov function after an exact step of the reduced SDE and after a projected numerical step. These differences telescope in expectation along the numerical solution to give the terminal weak error.

Let $N\in\N$, $h=\frac{T}{N}$, and $t_n=nh$ for $0\leq n\leq N$. For $0\leq n<N$, consider the one-step scheme
\begin{equation}\label{eq:abstract-one-step-recursion}
    Y_0:=X_0,
    \quad Y_{n+1}:=Y_n+\Phi(t_n,Y_n,h;\xi_n).
\end{equation}
Here $\Phi$ is measurable and the $\xi_n$ are i.i.d. copies of $\xi$. Each $\xi_n$ is $\F_{t_{n+1}}$-measurable and independent of $\F_{t_n}$. Since $Y_0$ is deterministic, it follows by induction that $Y_n$ is $\F_{t_n}$-measurable. To track the differential component of a single step, we define
\begin{equation*}
    \widetilde{u}(t,u;t+h):=P_{t+h}\bigl(\Psi(t,u)+\Phi(t,\Psi(t,u),h;\xi)\bigr)
\end{equation*}
with $\xi$ replaced by $\xi_n$ at step $n$. For a terminal test function $\varphi\in C_{\mathrm{pol}}^{2p+2}(\R^d;\R)$, set $\psi(u):=\varphi(\Psi(T,u))$ as in \cite{ZHU2026110939}. Following the backward Kolmogorov approach of \cite{MR844521,milstein2004stochastic}, we propagate $\psi$ back from $T$ along the reduced SDE by setting
\begin{equation*}
    w(t,u):=\E[\psi(U(t,u;T))],\quad t \in [0,T], u \in \R^{d}.
\end{equation*}
Choose $\rho\geq0$ such that $|D_x^j\varphi(x)|\leq C(1+|x|^\rho)$ for $0\leq j\leq2p+2$ and $x\in\R^d$. For $1\leq k\leq2p+2$, the chain rule and \eqref{eq:reconstruction-linear-growth}--\eqref{eq:reconstruction-derivative-estimates} give
\begin{align*}
    |D_u^k\psi(u)|
    \leq&~\sum_{\pi\in\Pi_k}|D_x^{|\pi|}\varphi(\Psi(T,u))|\prod_{B\in\pi}|D_u^{|B|}\Psi(T,u)|
    \\\leq&~C\sum_{\pi\in\Pi_k}(1+|u|^\rho)\prod_{B\in\pi}(1+|u|^{(|B|-1)l})
    \\\leq&~C\sum_{\pi\in\Pi_k}(1+|u|^{\rho+(k-|\pi|)l})
    \leq C(1+|u|^{\rho+(k-1)l}).
\end{align*}
Here $\sum_{B\in\pi}|B|=k$ and $|\pi|\geq1$. For $k=0$, the linear growth of $\Psi$ gives
\begin{equation*}
    |\psi(u)|=|\varphi(\Psi(T,u))|\leq C(1+|\Psi(T,u)|^\rho)\leq C(1+|u|^\rho).
\end{equation*}
Thus $\psi\in C_{\mathrm{pol}}^{2p+2}(\R^d;\R)$.

\begin{theorem}\label{thm:weak_convergence_sdae}
    Fix an integer $p \geq 1$ and suppose that Assumptions \ref{ass:At-structure} and \ref{ass:global-weak} hold. Let $\varphi \in C_{\mathrm{pol}}^{2p+2}(\R^d;\R)$. Suppose that there exist $q\geq2$, $\beta\geq1$, and $h_*\in(0,T]$ such that $|\psi(u)|\leq C(1+|u|^q)$ for all $u\in\R^d$ and the following three conditions hold. In \textup{(i)} and \textup{(ii)}, we consider every deterministic consistent initial value $Y_0=X_0\in\mathcal{M}_0$ and every point $t_n$ of every uniform grid of $[0,T]$ with stepsize $h\leq h_*$.
    \begin{enumerate}
        \item[\textup{(i)}] The scheme \eqref{eq:abstract-one-step-recursion} is well defined and $Y_n\in\mathcal{M}_{t_n}$ almost surely.
        \item[\textup{(ii)}] For a constant $C>0$ independent of $h,N,n$, and $Y_0$, the numerical solution satisfies
        \begin{equation*}
            \E[|Y_n|^q]\leq C\bigl(1+|Y_0|^{\beta q}\bigr).
        \end{equation*}
        \item[\textup{(iii)}] There exists $C>0$ such that, for $0 < h \leq h_*$, $0 \leq t \leq T-h$, and $u \in \operatorname{Im}(P_t)$, the one-step weak error satisfies
        \begin{equation}\label{eq:abstract-local-weak}
            \Bigl|\E\bigl[w(t+h,U(t,u;t+h))\bigr]-\E\bigl[w(t+h,\widetilde{u}(t,u;t+h))\bigr]\Bigr|\leq C(1+|u|^q)h^{p+1}.
        \end{equation}
    \end{enumerate}
    Then, for every $N \in \N$ with $h = \frac{T}{N} \leq h_*$,
    \begin{equation*}
        \bigl|\E[\varphi(X_T)]-\E[\varphi(Y_N)]\bigr|\leq C\bigl(1+|Y_0|^{\beta q}\bigr)h^p,
    \end{equation*}
    where $C$ is independent of $h,N$, and $Y_0$.
\end{theorem}

\begin{proof}
    Set $u_n=P_{t_n}Y_n$. Condition \textup{(i)} and uniqueness of reconstruction give $Y_n=\Psi(t_n,u_n)$ and $u_{n+1}=\widetilde{u}(t_n,u_n;t_{n+1})$. By the polynomial growth bound for $\psi$ and \eqref{eq:unconstrained-flow-moment},
    \begin{equation*}
        |w(t,u)|\leq C\bigl(1+\E[|U(t,u;T)|^q]\bigr)\leq C(1+|u|^q).
    \end{equation*}
    Condition \textup{(ii)} and $|u_n|\leq|Y_n|$ therefore ensure integrability of all terms below. Since $u_n$ is $\F_{t_n}$-measurable and $\xi_n$ is independent of $\F_{t_n}$,
    \begin{equation*}
        \E\bigl[w(t_{n+1},u_{n+1})\mid\F_{t_n}\bigr]=\left.\E\bigl[w(t_{n+1},\widetilde{u}(t_n,u;t_{n+1}))\bigr]\right|_{u=u_n}.
    \end{equation*}
    The Markov property and \eqref{eq:abstract-local-weak}, evaluated at $u_n\in\operatorname{Im}(P_{t_n})$, yield
    \begin{align*}
        &~\bigl|w(t_n,u_n)-\E\bigl[w(t_{n+1},u_{n+1})\mid\F_{t_n}\bigr]\bigr|
        \\=&~\left.\Bigl|\E\bigl[w(t_{n+1},U(t_n,u;t_{n+1}))\bigr]-\E\bigl[w(t_{n+1},\widetilde{u}(t_n,u;t_{n+1}))\bigr]\Bigr|\right|_{u=u_n}
        \\\leq&~C(1+|u_n|^q)h^{p+1},\quad \text{a.s.}
    \end{align*}
    Since $u_0=P_0X_0$, uniqueness in Lemma \ref{lem:unconstrained_flow_moment} gives $U(0,u_0;t)=U_t$. By \eqref{eq:physical-reconstruction}, $w(0,u_0)=\E[\psi(U_T)]=\E[\varphi(X_T)]$. At the numerical endpoint, $w(T,u_N)=\psi(u_N)=\varphi(Y_N)$. Telescoping along $u_n=P_{t_n}Y_n$ as in the proof of \cite[Theorem~3.1]{ZHU2026110939} and using the moment bound in Condition \textup{(ii)}, we obtain
    \begin{align*}
        \bigl|\E[\varphi(X_T)]-\E[\varphi(Y_N)]\bigr|
        =&~\Bigl|\sum_{n=0}^{N-1}\E\bigl[w(t_n,u_n)-w(t_{n+1},u_{n+1})\bigr]\Bigr|
        \\\leq&~Ch^{p+1}\sum_{n=0}^{N-1}\E[1+|u_n|^q]
        \\\leq&~C\bigl(1+|Y_0|^{\beta q}\bigr)h^p
    \end{align*}
    and complete the proof.
\end{proof}
To verify the one-step weak error bound \eqref{eq:abstract-local-weak} in applications of Theorem \ref{thm:weak_convergence_sdae}, we establish polynomial growth bounds for the spatial derivatives of $w$ through order $2p+2$ and Lipschitz estimates in time for those through order $2p$. For $t,s\in[0,T]$, the generator of \eqref{eq:sde1} at time $t$ acts on $w(s,\cdot)$ by
\begin{equation*}
    \mathcal{L}_t w(s,u):=D_u w(s,u)f(t,u)
    +\frac{1}{2}\operatorname{Tr}\!\bigl(g(t,u)g(t,u)^\top D_u^2 w(s,u)\bigr).
\end{equation*}
The associated backward Kolmogorov equation is
\begin{equation}\label{eq:kolmogorov-classical}
    \begin{cases}
        \partial_t w(t,u)+\mathcal{L}_t w(t,u)=0, & t \in [0,T), u \in \R^d, \\
        w(T,u)=\psi(u)=\varphi(\Psi(T,u)), & u \in \R^d,
    \end{cases}
\end{equation}
where the time derivative at $t=0$ is taken from the right.

\begin{lemma}\label{lem:w_regularity}
    Suppose that Assumptions \ref{ass:At-structure} and \ref{ass:global-weak} hold. Then $w$ is a classical solution of \eqref{eq:kolmogorov-classical}. Moreover, with $D_u^0w:=w$, there exist $C>0$ and $\gamma\geq2$ such that, for all $u\in\R^d$,
    \begin{gather}
        |D_u^jw(t,u)|\leq C(1+|u|^\gamma),\quad 0 \leq j \leq 2p+2, t \in [0,T],\label{eq:w_spatial_growth}
        \\|\partial_tD_u^jw(t,u)|\leq C(1+|u|^\gamma),\quad 0 \leq j \leq 2p, t \in [0,T),\label{eq:w_mixed_growth}
        \\|D_u^jw(t,u)-D_u^jw(s,u)|\leq C(1+|u|^\gamma)|t-s|,\quad 0 \leq j \leq 2p, s, t \in [0,T].\label{eq:w_time_lipschitz}
    \end{gather}
    The derivatives in \eqref{eq:w_spatial_growth} and \eqref{eq:w_mixed_growth} are jointly continuous on their respective domains.
\end{lemma}

\begin{proof}
    Set $K=2p+2$. For $b=f$ and $\sigma=g$, Lemma \ref{lem:fg-regularity} gives the continuity and polynomial growth in Assumption \ref{ass:app-coefficients}, with growth exponent $(2p+2)l$ in \eqref{eq:app-sde-growth}. The two remaining bounds follow from \eqref{eq:full-variational} and \eqref{eq:reduced-individual-coercivity}, taking $c=f$ in the latter. Since $p_0>2K$ and $\psi\in C_{\mathrm{pol}}^{K}(\R^d;\R)$, Theorem \ref{thm:app-kolmogorov} shows that $w$ is a classical solution of \eqref{eq:kolmogorov-classical} and gives the stated bounds. Enlarging $C$ if necessary, we may take $\gamma\geq2$.
\end{proof}

\subsection{BEM and weak order one}\label{sec:BE-method-analysis}
We apply Theorem \ref{thm:weak_convergence_sdae} to establish weak order one for the BEM \eqref{eq:BE_full_state}. Accordingly, we take $p=1$ throughout this subsection, so Assumption \ref{ass:global-weak} requires $p_0>8$. To derive the reduced BEM update, suppose that $Y_n\in\mathcal{M}_{t_n}$ and that $Y_{n+1}$ satisfies \eqref{eq:BE_full_state}. Since $R_{t_{n+1}}A_{t_{n+1}}=0$, left multiplication by $R_{t_{n+1}}$ gives $0=hR_{t_{n+1}}F(t_{n+1},Y_{n+1})$, so $Y_{n+1}\in\mathcal{M}_{t_{n+1}}$. Set $u_j:=P_{t_j}Y_j$, $j=n,n+1$. Then \eqref{eq:reconstruction-identities} yields $Y_j=\Psi(t_j,u_j)$. Left multiplication of \eqref{eq:BE_full_state} by $A_{t_{n+1}}^{-}$ gives
\begin{equation*}
    u_{n+1}=P_{t_{n+1}}Y_n+hA_{t_{n+1}}^{-}F(t_{n+1},Y_{n+1})+P_{t_{n+1}}A_{t_n}^{-}G(t_n,Y_n)\Delta W_n.
\end{equation*}
Substituting $Y_j=\Psi(t_j,u_j)$ and the definitions of $\widehat{f}$ and $g$ in \eqref{eq:unconstrained_objects_BE}, we obtain
\begin{equation}\label{eq:BE_step}
    \left\{
    \begin{aligned}
        u_{n+1}
        =&~P_{t_{n+1}}\Psi(t_n,u_n)
        +h\widehat{f}(t_{n+1},u_{n+1})
        +P_{t_{n+1}}g(t_n,u_n)\Delta W_n,
        \\Y_{n+1}
        =&~\Psi(t_{n+1},u_{n+1}),
    \end{aligned}
    \right.
\end{equation}
where $u_0=P_0X_0$. Conversely, for any solution $u_{n+1}$ of the first equation in \eqref{eq:BE_step}, \eqref{eq:reduced-range-identities} and \eqref{eq:reconstruction-identities} imply $u_{n+1}\in\operatorname{Im}(P_{t_{n+1}})$ and $Y_{n+1}:=\Psi(t_{n+1},u_{n+1})\in\mathcal{M}_{t_{n+1}}$. Proposition \ref{prop:wellposed_manifold_BE} establishes unique solvability and the equivalence of the full and reduced updates. The main convergence result is the following.

\begin{theorem}\label{thm:BE-weak-order-one}
    Suppose that Assumption \ref{ass:At-structure} holds and that Assumption \ref{ass:global-weak} holds with $p=1$, so that $p_0>8$. Then for every $\varphi\in C_{\mathrm{pol}}^{4}(\R^d;\R)$, there exist $h_0\in(0,T]$, $C>0$, and $q_\varphi\geq2$, independent of $h,N$, and the deterministic consistent initial value $Y_0=X_0\in\mathcal{M}_0$, such that the BEM \eqref{eq:BE_full_state}, equivalently written as \eqref{eq:BE_step}, satisfies
    \begin{equation}\label{eq:BE-weak-order-one}
        \left| \E\bigl[\varphi(X_T)\bigr] - \E\bigl[\varphi(Y_N)\bigr] \right| \leq C(1+|Y_0|^{q_\varphi})h,
        \quad 0 < h = \frac{T}{N} \leq h_0.
    \end{equation}
\end{theorem}

To prove Theorem \ref{thm:BE-weak-order-one}, we verify the three conditions of Theorem \ref{thm:weak_convergence_sdae} with $p=1$. We establish well-posedness and constraint preservation in Section \ref{sec:BE-solvability}, prove uniform moment bounds in Section \ref{sec:BE-moments}, and derive the one-step weak error bound of order two in Section \ref{sec:local-weak-error}.

\subsubsection{Well-posedness and constraint preservation}\label{sec:BE-solvability}

We first prove that the BEM \eqref{eq:BE_full_state} is well posed and preserves the algebraic constraints.

\begin{proposition} \label{prop:wellposed_manifold_BE}
    Suppose that Assumptions \ref{ass:At-structure} and \ref{ass:global-weak} hold and that $0<h<L_{p_0}^{-1}$. Then the BEM \eqref{eq:BE_full_state} has a unique solution at each step. The resulting sequence $\{Y_n\}_{n=0}^N$ is adapted and satisfies
    \begin{equation}\label{eq:BE-constraint-preservation}
        Y_n\in\mathcal{M}_{t_n}, \quad n = 0,1,\cdots,N.
    \end{equation}
\end{proposition}

\begin{proof}
    Suppose inductively that $Y_n$ is $\F_{t_n}$-measurable and belongs to $\mathcal{M}_{t_n}$. Set $u_n:=P_{t_n}Y_n$, so that $Y_n=\Psi(t_n,u_n)$. Then
    \begin{equation*}
        P_{t_{n+1}}\Psi(t_n,u_n) + P_{t_{n+1}}g(t_n,u_n)\Delta W_n \in\operatorname{Im}(P_{t_{n+1}}).
    \end{equation*}
    By \eqref{eq:reduced-range-identities}, the continuous map $\mathcal{T}_{n+1}(u):=u-h\widehat{f}(t_{n+1},u)$ maps $\operatorname{Im}(P_{t_{n+1}})$ into itself. For $u,v\in\operatorname{Im}(P_{t_{n+1}})$, \eqref{eq:fhat-one-sided} gives
    \begin{equation*}
        \bigl\langle\mathcal{T}_{n+1}(u)-\mathcal{T}_{n+1}(v),u-v\bigr\rangle
        =|u-v|^2-h\bigl\langle
        \widehat{f}(t_{n+1},u)-\widehat{f}(t_{n+1},v),u-v
        \bigr\rangle
        \geq(1-hL_{p_0})|u-v|^2.
    \end{equation*}
    In particular,
    \begin{equation*}
        \langle\mathcal{T}_{n+1}(u),u\rangle
        \geq(1-hL_{p_0})|u|^2-|\mathcal{T}_{n+1}(0)|\,|u|.
    \end{equation*}
    Thus $\mathcal{T}_{n+1}$ is continuous, coercive, and strongly monotone. By \cite[Theorem 26.A]{MR1033498}, $\mathcal{T}_{n+1}$ is bijective. For $z_1,z_2\in\operatorname{Im}(P_{t_{n+1}})$, the Cauchy--Schwarz inequality yields
    \begin{equation*}
        (1-hL_{p_0})|\mathcal{T}_{n+1}^{-1}(z_1)-\mathcal{T}_{n+1}^{-1}(z_2)|^2
        \leq\langle z_1-z_2,\mathcal{T}_{n+1}^{-1}(z_1)-\mathcal{T}_{n+1}^{-1}(z_2)\rangle
        \leq|z_1-z_2|\,|\mathcal{T}_{n+1}^{-1}(z_1)-\mathcal{T}_{n+1}^{-1}(z_2)|.
    \end{equation*}
    Hence $\mathcal{T}_{n+1}^{-1}$ is Lipschitz with constant $(1-hL_{p_0})^{-1}$. Using this inverse, we can write the reduced update as
    \begin{equation*}
        u_{n+1}=\mathcal{T}_{n+1}^{-1}\bigl(P_{t_{n+1}}\Psi(t_n,u_n)+P_{t_{n+1}}g(t_n,u_n)\Delta W_n\bigr).
    \end{equation*}
    Since $u_n$ and $\Delta W_n$ are $\F_{t_{n+1}}$-measurable and the maps $\Psi(t_n,\cdot)$, $g(t_n,\cdot)$, and $\mathcal{T}_{n+1}^{-1}$ are continuous, $u_{n+1}$ is $\F_{t_{n+1}}$-measurable. The continuity of $\Psi(t_{n+1},\cdot)$ then implies the same for $Y_{n+1}$. The inverse takes values in $\operatorname{Im}(P_{t_{n+1}})$, and \eqref{eq:reconstruction-identities} gives $Y_{n+1}\in\mathcal{M}_{t_{n+1}}$. Thus, $R_{t_{n+1}}F(t_{n+1},Y_{n+1})=0$, so
    \begin{equation*}
        A_{t_{n+1}}\widehat f(t_{n+1},u_{n+1})
        =(I-R_{t_{n+1}})F(t_{n+1},Y_{n+1})
        =F(t_{n+1},Y_{n+1}).
    \end{equation*}
    Multiplying the first equation in \eqref{eq:BE_step} by $A_{t_{n+1}}$ and using this identity, $A_{t_{n+1}}P_{t_{n+1}}=A_{t_{n+1}}$, and $g(t_n,u_n)=A_{t_n}^{-}G(t_n,Y_n)$ gives \eqref{eq:BE_full_state}. Conversely, the derivation of \eqref{eq:BE_step} shows that every solution of \eqref{eq:BE_full_state} is reconstructed from a solution of the reduced update. Uniqueness of the reduced update therefore gives uniqueness of the full update. Since $Y_0=X_0$ is deterministic and belongs to $\mathcal{M}_0$, the induction proves adaptedness and \eqref{eq:BE-constraint-preservation}.
\end{proof}

\subsubsection{Moment bounds for the numerical solution}\label{sec:BE-moments}

Following the moment argument for the drift-implicit Euler method in \cite[Lemmas~2.25--2.26 and Corollary~2.27]{MR3364862}, we estimate the moments of $u_n-h\widehat f(t_n,u_n)$. For $t\in[0,T]$ and $0\leq s\leq T-t$, write $\Delta W_{t,s}:=W_{t+s}-W_t$, so that $\Delta W_{t_n,h}=\Delta W_n$. Moving the implicit drift in \eqref{eq:BE_step} to the left gives
\begin{equation*}
    u_{n+1}-h\widehat f(t_{n+1},u_{n+1})
    =P_{t_{n+1}}\Psi(t_n,u_n)+P_{t_{n+1}}g(t_n,u_n)\Delta W_{t_n,h}.
\end{equation*}
The following lemma bounds the moment of the projected update on the right in terms of $u-h\widehat f(t,u)$ and relates this quantity to $u$.

\begin{lemma} \label{lem:perturbed_transformed_onestep_BE}
    Suppose that Assumptions \ref{ass:At-structure} and \ref{ass:global-weak} hold. Fix a constant $K>0$ in \eqref{eq:reduced-individual-coercivity} for $c=\widehat f$ and $\lambda=1$. For every $q\geq2$, there exist $C_q>0$ and $0<h_q\leq\min\{T,(4K)^{-1}\}$ such that, for all $0<h\leq h_q$, $0\leq t\leq T-h$, and $u\in\operatorname{Im}(P_t)$,
    \begin{equation}\label{eq:transported-transformed-estimate}
        \E\Bigl[
        \bigl(
        1+|P_{t+h}\Psi(t,u)+P_{t+h}g(t,u)\Delta W_{t,h}|^2
        \bigr)^{\frac{q}{2}}
        \Bigr]
        \leq
        e^{C_qh}
        \bigl(1+|u-h\widehat{f}(t,u)|^2\bigr)^{\frac{q}{2}}.
    \end{equation}
    Moreover, for $0<h\leq T$ with $4Kh\leq1$, $t\in[0,T]$, and $u\in\operatorname{Im}(P_t)$,
    \begin{equation}\label{eq:hatf-bridge}
        1+|u|^2\leq\frac{1+|u-h\widehat{f}(t,u)|^2}{1-2Kh}
        \leq e^{4Kh}\bigl(1+|u-h\widehat{f}(t,u)|^2\bigr).
    \end{equation}
\end{lemma}

\begin{proof}
    By the choice of $K$, $\langle u,\widehat{f}(t,u)\rangle\leq K(1+|u|^2)$. Hence
    \begin{equation*}
        (1-2Kh)(1+|u|^2)
        \leq 1+|u|^2-2h\langle u,\widehat{f}(t,u)\rangle+h^2|\widehat{f}(t,u)|^2
        =1+|u-h\widehat{f}(t,u)|^2.
    \end{equation*}
    For $0<h\leq\min\{T,(4K)^{-1}\}$, we have $2Kh\leq\frac{1}{2}$, so $(1-z)^{-1}\leq e^{2z}$ at $z=2Kh$ gives \eqref{eq:hatf-bridge}. Fix $q\geq2$ and choose $h_q$ in this range. For $0<h\leq h_q$ and $0\leq t\leq T-h$, It\^o's formula for $(1+|x|^2)^{\frac{q}{2}}$ along $P_{t+h}\Psi(t,u)+P_{t+h}g(t,u)\Delta W_{t,s}$, for $0\leq s\leq h$, gives the first inequality below. The second is H\"older's inequality with exponents $\frac{q}{q-2}$ and $\frac{q}{2}$ for $q>2$ and is an equality for $q=2$.
    \begin{align*}
        &~\frac{\mathrm{d}}{\mathrm{d}s}\E\Bigl[\bigl(1+|P_{t+h}\Psi(t,u)+P_{t+h}g(t,u)\Delta W_{t,s}|^2\bigr)^{\frac{q}{2}}\Bigr]
        \\\leq&~\frac{q(q-1)}{2}|P_{t+h}g(t,u)|^2
        \E\Bigl[\bigl(1+|P_{t+h}\Psi(t,u)+P_{t+h}g(t,u)\Delta W_{t,s}|^2\bigr)^{\frac{q-2}{2}}\Bigr]
        \\\leq&~\frac{q(q-1)}{2}|P_{t+h}g(t,u)|^2
        \Bigl(\E\bigl[\bigl(1+|P_{t+h}\Psi(t,u)+P_{t+h}g(t,u)\Delta W_{t,s}|^2\bigr)^{\frac{q}{2}}\bigr]\Bigr)^{1-\frac{2}{q}}.
    \end{align*}
    Raising this expectation to the power $\frac{2}{q}$ and differentiating with respect to $s$ gives a derivative bounded above by $(q-1)|P_{t+h}g(t,u)|^2$. Since $u\in\operatorname{Im}(P_t)$, we have $P_{t+h}\Psi(t,u)=u+(P_{t+h}-P_t)\Psi(t,u)$. By \eqref{eq:matrix-time-lipschitz} and \eqref{eq:reconstruction-linear-growth}, expanding the square gives
    \begin{align*}
        |P_{t+h}\Psi(t,u)|^2
        =&~|u|^2+2\langle u,(P_{t+h}-P_t)\Psi(t,u)\rangle+|(P_{t+h}-P_t)\Psi(t,u)|^2
        \\\leq&~|u|^2+Ch(1+|u|^2).
    \end{align*}
    Moreover, $|P_{t+h}g(t,u)|\leq|g(t,u)|$ because $P_{t+h}$ is an orthogonal projector. After integrating over $s\in[0,h]$, we use \eqref{eq:reduced-individual-coercivity} with $c=\widehat{f}$ and $\lambda=\frac{q-1}{2}$. Adding the nonnegative term $h^2|\widehat{f}(t,u)|^2$ and using \eqref{eq:hatf-bridge}, we obtain
    \begin{align*}
        &~\bigl(\E\bigl[\bigl(1+|P_{t+h}\Psi(t,u)+P_{t+h}g(t,u)\Delta W_{t,h}|^2\bigr)^{\frac{q}{2}}\bigr]\bigr)^{\frac{2}{q}}
        \\\leq&~1+|P_{t+h}\Psi(t,u)|^2+(q-1)h|P_{t+h}g(t,u)|^2
        \\\leq&~1+|u|^2+(q-1)h|g(t,u)|^2+Ch(1+|u|^2)
        \\\leq&~1+|u|^2-2h\langle u,\widehat{f}(t,u)\rangle+Ch(1+|u|^2)
        \\\leq&~1+|u-h\widehat{f}(t,u)|^2+Ch(1+|u|^2)
        \\\leq&~e^{Ch}\bigl(1+|u-h\widehat{f}(t,u)|^2\bigr).
    \end{align*}
    Raising both sides to the power $\frac{q}{2}$ gives \eqref{eq:transported-transformed-estimate} with $C_q=\frac{qC}{2}$.
\end{proof}

The preceding one-step estimate gives the following uniform moment bound.

\begin{lemma} \label{lem:moment_Y_nonglobal}
    Suppose that Assumptions \ref{ass:At-structure} and \ref{ass:global-weak} hold. Let $\{(u_n,Y_n)\}_{n=0}^N$ be generated by the BEM \eqref{eq:BE_step}. Then for every $q\geq2$, there exist constants $h_q\in(0,T]$ and $C>0$, independent of $h,N$, and $Y_0$, such that
    \begin{equation}\label{eq:u_mom}
        \sup_{0\leq n\leq N}\E\bigl[|u_n|^q+|Y_n|^q\bigr]
        \leq C\bigl(1+|u_0|^{ql}\bigr),\quad 0 < h = \frac{T}{N} \leq h_q.
    \end{equation}
\end{lemma}

\begin{proof}
    Fix $q\geq2$. Choose $0<h_q\leq\min\{1,T\}$ with $h_q<L_{p_0}^{-1}$ so that \eqref{eq:hatf-bridge} and Lemma \ref{lem:perturbed_transformed_onestep_BE} at order $q$ hold for all $0<h\leq h_q$. Proposition \ref{prop:wellposed_manifold_BE} then gives unique solvability throughout this range. Conditioning on $\F_{t_n}$ in \eqref{eq:BE_step} and using Lemma \ref{lem:perturbed_transformed_onestep_BE} with $t=t_n$ and $u=u_n$, we obtain
    \begin{equation}
        \E\bigl[\bigl(1+|u_{n+1}-h\widehat{f}(t_{n+1},u_{n+1})|^2\bigr)^{\frac{q}{2}}\mid\F_{t_n}\bigr]
        \leq e^{Ch}\bigl(1+|u_n-h\widehat{f}(t_n,u_n)|^2\bigr)^{\frac{q}{2}}.
        \label{eq:transformed-one-step-chain}
    \end{equation}
    Iterating \eqref{eq:transformed-one-step-chain} and using \eqref{eq:hatf-bridge}, \eqref{eq:reconstruction-linear-growth}, and \eqref{eq:fg-growth}, we obtain
    \begin{align*}
        \sup_{0\leq n\leq N}\E\bigl[|u_n|^q+|Y_n|^q\bigr]
        \leq&~C\sup_{0\leq n\leq N}\E\bigl[(1+|u_n|^2)^{\frac{q}{2}}\bigr]
        \leq
        Ce^{Ch}\sup_{0\leq n\leq N}\E\bigl[\bigl(1+|u_n-h\widehat{f}(t_n,u_n)|^2\bigr)^{\frac{q}{2}}\bigr]
        \\\leq&~Ce^{C(T+h)}\bigl(1+|u_0-h\widehat{f}(t_0,u_0)|^2\bigr)^{\frac{q}{2}}
        \leq C\bigl(1+|u_0-h\widehat{f}(t_0,u_0)|^q\bigr)
        \\\leq&~C\bigl(1+|u_0|^{ql}\bigr)
    \end{align*}
    and complete the proof.
\end{proof}

\subsubsection{One-step weak error}\label{sec:local-weak-error}

Fix $\varphi\in C_{\mathrm{pol}}^{4}(\R^d;\R)$ and choose $\gamma\geq2$ such that \eqref{eq:w_spatial_growth}--\eqref{eq:w_time_lipschitz} hold for $p=1$. Following the comparison used in \cite{ChenLiuCai2026,ZHU2026110939}, we freeze the reduced coefficients at $(t,u)$ and define
\begin{equation}\label{eq:frozen-BE-compatible}
    \bar{u}(t,u;t+h) :=u+hf(t,u)+g(t,u)\Delta W_{t,h}.
\end{equation}
For $u\in\operatorname{Im}(P_t)$ and sufficiently small $h$, write $\bar u=\bar u(t,u;t+h)$ and $\widetilde u=\widetilde u(t,u;t+h)$. The Markov property gives $w(t,u)=\E[w(t+h,U(t,u;t+h))]$. Inserting the frozen step splits the difference in \eqref{eq:abstract-local-weak} into two terms,
\begin{equation*}
    w(t,u)-\E[w(t+h,\widetilde u)]=\bigl(w(t,u)-\E[w(t+h,\bar u)]\bigr)+\E\bigl[w(t+h,\bar u)-w(t+h,\widetilde u)\bigr].
\end{equation*}
Propositions \ref{prop:exact-vs-frozen-BE} and \ref{prop:frozen-vs-BE-implicit} estimate the first and second terms, respectively.

\begin{proposition}\label{prop:exact-vs-frozen-BE}
    Suppose that Assumptions \ref{ass:At-structure} and \ref{ass:global-weak} hold. Then there exists $C>0$ such that, for $0<h\leq1$, $0\leq t\leq T-h$, and $u\in\R^d$,
    \begin{equation}\label{eq:frozen-BE-compatible-expansion}
        \left|\E\bigl[w(t+h,\bar{u}(t,u;t+h))\bigr]-w(t+h,u)-h\mathcal{L}_tw(t+h,u)\right|
        \leq C(1+|u|^{l(\gamma+4)})h^2.
    \end{equation}
    Moreover, the one-step weak error between the exact and frozen steps satisfies
    \begin{equation}\label{eq:exact-vs-frozen-BE}
        \left|\E\bigl[w(t+h,U(t,u;t+h))\bigr]-\E\bigl[w(t+h,\bar{u}(t,u;t+h))\bigr]\right|
        \leq C(1+|u|^{l(\gamma+4)})h^2.
    \end{equation}
\end{proposition}

\begin{proof}
    Using the Gaussian increment moments and \eqref{eq:fg-growth}, we obtain, for every $q\geq2$,
    \begin{equation}\label{eq:frozen-BE-increment-moment}
        \E[|\bar{u}(t,u;t+h)-u|^q]
        \leq C\bigl(h^q|f(t,u)|^q+h^{\frac{q}{2}}|g(t,u)|^q\bigr)
        \leq C\bigl(1+|u|^{lq}\bigr)h^{\frac{q}{2}}.
    \end{equation}
    Denote the columns of $g(t,u)$ by $g_k(t,u)$. Taylor's formula through degree three with integral remainder, $\E[\Delta W_{t,h}]=0$, $\E[\Delta W_{t,h}\Delta W_{t,h}^{\top}]=hI_{m}$, and vanishing centered third Gaussian moments yield
    \begin{align*}
        &~\E[w(t+h,\bar{u}(t,u;t+h))]
        \\*=&~w(t+h,u)+hD_uw(t+h,u)\bigl(f(t,u)\bigr) +\frac{h}{2}\sum\limits_{k=1}^{m}D_u^2w(t+h,u)\bigl(g_k(t,u),g_k(t,u)\bigr)
        \\*&~+\frac{h^2}{2}D_u^2w(t+h,u)\bigl(f(t,u),f(t,u)\bigr)
        +\frac{h^2}{2}\sum\limits_{k=1}^{m}D_u^3w(t+h,u)\bigl(f(t,u),g_k(t,u),g_k(t,u)\bigr)
        \\*&~+\frac{h^3}{6}D_u^3w(t+h,u)\bigl(f(t,u),f(t,u),f(t,u)\bigr)+\E[R_4],
    \end{align*}
    where $R_4$ denotes the integral remainder of order four. Since $l\geq1$, we have $\gamma+4l\leq l(\gamma+4)$. Combining the derivative bound \eqref{eq:w_spatial_growth} with the increment estimate \eqref{eq:frozen-BE-increment-moment} yields
    \begin{align*}
        \E[|R_4|]
        \leq&~\frac{1}{3!}\int_0^1(1-r)^3\E\Bigl[\bigl|D_u^4w\bigl(t+h,u+r(\bar{u}(t,u;t+h)-u)\bigr)\bigr|
        |\bar{u}(t,u;t+h)-u|^4\Bigr]\,\mathrm{d}r
        \\\leq&~C(1+|u|^{\gamma})\E[|\bar{u}(t,u;t+h)-u|^4]
        +C\E[|\bar{u}(t,u;t+h)-u|^{\gamma+4}]
        \\\leq&~C(1+|u|^{l(\gamma+4)})\bigl(h^2+h^{\frac{\gamma+4}{2}}\bigr)
        \leq C(1+|u|^{l(\gamma+4)})h^2.
    \end{align*}
    Since $h\leq1$ and $\gamma+3l\leq l(\gamma+4)$, the Taylor expansion and \eqref{eq:fg-growth} give
    \begin{align*}
        &~\bigl|\E[w(t+h,\bar{u}(t,u;t+h))]-w(t+h,u)-h\mathcal{L}_tw(t+h,u)\bigr|
        \\\leq&~\frac{h^2}{2}|D_u^2w(t+h,u)|\,|f(t,u)|^2
        +\frac{h^2}{2}|D_u^3w(t+h,u)|\,|f(t,u)|\,|g(t,u)|^2
        \\&~+\frac{h^3}{6}|D_u^3w(t+h,u)|\,|f(t,u)|^3+\E[|R_4|]
        \\\leq&~C(1+|u|^{l(\gamma+4)})h^2.
    \end{align*}
    This proves \eqref{eq:frozen-BE-compatible-expansion}. The Markov property gives $\E[w(t+h,U(t,u;t+h))]=w(t,u)$. For $s\in[t,t+h]$, \eqref{eq:fg-growth}, \eqref{eq:fg-time-reg}, \eqref{eq:w_spatial_growth}, and \eqref{eq:w_time_lipschitz} give
    \begin{align*}
        |\mathcal{L}_tw(t+h,u)-\mathcal{L}_sw(t+h,u)|
        \leq&~C(1+|u|^{\gamma+3l})(s-t),
        \\|\mathcal{L}_sw(t+h,u)-\mathcal{L}_sw(s,u)|
        \leq&~C(1+|u|^{\gamma+2l})(t+h-s).
    \end{align*}
    Both growth exponents are bounded by $l(\gamma+4)$. Thus \eqref{eq:kolmogorov-classical} gives, as in \cite[Proposition 3.3]{ZHU2026110939},
    \begin{align*}
        |w(t+h,u)+h\mathcal{L}_tw(t+h,u)-w(t,u)|
        =&~\Bigl|\int_t^{t+h}\bigl(\mathcal{L}_tw(t+h,u)-\mathcal{L}_sw(s,u)\bigr)\,\mathrm{d}s\Bigr|
        \\*\leq&~C(1+|u|^{l(\gamma+4)})\int_t^{t+h}\bigl((s-t)+(t+h-s)\bigr)\,\mathrm{d}s
        \\*=&~C(1+|u|^{l(\gamma+4)})h^2.
    \end{align*}
    Together with \eqref{eq:frozen-BE-compatible-expansion}, this proves \eqref{eq:exact-vs-frozen-BE}.
\end{proof}

We next compare the frozen Euler step $\bar{u}(t,u;t+h)$ defined in \eqref{eq:frozen-BE-compatible} with the reduced BEM step $\widetilde{u}(t,u;t+h)$. For $u\in\operatorname{Im}(P_t)$ and sufficiently small $h$ satisfying the condition of Proposition \ref{prop:wellposed_manifold_BE}, the reduced BEM step is the unique solution of
\begin{equation}\label{eq:BE-reduced-local}
    \widetilde{u}(t,u;t+h)
    =P_{t+h}\Psi(t,u)
    +h\widehat{f}\bigl(t+h,\widetilde{u}(t,u;t+h)\bigr)
    +P_{t+h}g(t,u)\Delta W_{t,h}.
\end{equation}

\begin{proposition}\label{prop:frozen-vs-BE-implicit}
    Suppose that Assumptions \ref{ass:At-structure} and \ref{ass:global-weak} hold. Then there exist $h_{\mathrm{BE}}\in(0,1]$ and a constant $C>0$, independent of $h,t,u$, such that, for all $0<h\leq h_{\mathrm{BE}}$, $0\leq t\leq T-h$, and $u\in\operatorname{Im}(P_t)$,
    \begin{equation*}
        \left|
        \E\bigl[w(t+h,\widetilde{u}(t,u;t+h))\bigr]
        -\E\bigl[w(t+h,\bar{u}(t,u;t+h))\bigr]
        \right|
        \leq C(1+|u|^{3l^2(\gamma+2)})h^2.
    \end{equation*}
\end{proposition}

\begin{proof}
    Fix $u\in\operatorname{Im}(P_t)$ and write $\widetilde u=\widetilde u(t,u;t+h)$ and $\bar u=\bar u(t,u;t+h)$. Set $\delta_1=\widetilde u-u$ and $\delta_2=\widetilde u-\bar u$. Choose $h_{\mathrm{BE}}\in(0,\min\{1,T\}]$ small enough for Proposition \ref{prop:wellposed_manifold_BE} and \eqref{eq:hatf-bridge}, and take $0<h\leq h_{\mathrm{BE}}$. In \eqref{eq:hatf-bridge} at $(t+h,\widetilde u)$, we use the implicit step \eqref{eq:BE-reduced-local} to rewrite $\widetilde u-h\widehat f(t+h,\widetilde u)$. By the growth bounds \eqref{eq:reconstruction-linear-growth} and \eqref{eq:fg-growth} and the Gaussian increment moments, we obtain, for each $q\geq2$,
    \begin{align*}
        \E[|\widetilde u|^q]\leq&~C\E\bigl[1+|P_{t+h}\Psi(t,u)+P_{t+h}g(t,u)\Delta W_{t,h}|^q\bigr]
        \\*\leq&~C\bigl(1+|\Psi(t,u)|^q+|g(t,u)|^qh^{\frac{q}{2}}\bigr)
        \leq C(1+|u|^{lq}).
    \end{align*}
    Subtracting $P_t\Psi(t,u)=u$ from the implicit step and using \eqref{eq:matrix-time-lipschitz}, the preceding bound, and the Gaussian increment moments, we obtain
    \begin{align}
        \E[|\delta_1|^q]=&~\E\bigl[|(P_{t+h}-P_t)\Psi(t,u)+h\widehat f(t+h,\widetilde u)+P_{t+h}g(t,u)\Delta W_{t,h}|^q\bigr]\notag
        \\\leq&~Ch^q\bigl(1+|u|^q+\E[|\widetilde u|^{lq}]\bigr)+Ch^{\frac{q}{2}}(1+|u|^{lq})
        \leq C(1+|u|^{l^2q})h^{\frac{q}{2}}.\label{eq:BE-local-update-bounds}
    \end{align}
    Taking expectations in the same increment identity removes the stochastic term, since $u$ is deterministic and $\E[\Delta W_{t,h}]=0$. The remaining terms give
    \begin{align}
        |\E[\delta_1]|=&~\bigl|(P_{t+h}-P_t)\Psi(t,u)+h\E[\widehat f(t+h,\widetilde u)]\bigr|\notag
        \\\leq&~Ch\bigl(1+|u|+(\E[|\widetilde u|^{2l}])^{\frac{1}{2}}\bigr)
        \leq C(1+|u|^{l^2})h.\label{eq:BE-local-update-mean}
    \end{align}

    To estimate $\delta_2$, subtract \eqref{eq:frozen-BE-compatible} from \eqref{eq:BE-reduced-local} and use $P_t\Psi(t,u)=u$, $P_tg(t,u)=g(t,u)$, and \eqref{eq:unconstrained_objects_BE}. Expanding the implicit drift in space and time and the projector in time gives the decomposition of $\delta_2$ used in the first equality below. The bounds \eqref{eq:hatf-derivative-growth}, \eqref{eq:matrix-uniform-bounds}, and \eqref{eq:matrix-time-lipschitz}, the Gaussian increment moments, and the Cauchy--Schwarz inequality with \eqref{eq:BE-local-update-bounds} at order $2q$ yield
    \begin{align}
        \E[|\delta_2|^q]=&~\E\Bigl[\Bigl|h\int_0^1D_u\widehat f(t+h,u+r\delta_1)\delta_1\,\mathrm{d}r+h\int_t^{t+h}\partial_s\widehat f(s,u)\,\mathrm{d}s\notag
        \\&~+\Bigl(\int_t^{t+h}(t+h-s)\ddot P_s\,\mathrm{d}s\Bigr)\Psi(t,u)+(P_{t+h}-P_t)g(t,u)\Delta W_{t,h}\Bigr|^q\Bigr]\notag
        \\\leq&~Ch^q\E\bigl[(1+|u|^{2l}+|\widetilde u|^{2l})^q|\delta_1|^q\bigr]+C(1+|u|^{2lq})h^{2q}\notag
        \\&~+C(1+|u|^q)h^{2q}+C(1+|u|^{lq})h^{\frac{3q}{2}}\notag
        \\\leq&~Ch^q\bigl(\E[(1+|u|^{2l}+|\widetilde u|^{2l})^{2q}]\bigr)^{\frac{1}{2}}\bigl(\E[|\delta_1|^{2q}]\bigr)^{\frac{1}{2}}
        +C(1+|u|^{2lq})h^{\frac{3q}{2}}\notag
        \\\leq&~Ch^q(1+|u|^{2l^2q})(1+|u|^{l^2q})h^{\frac{q}{2}}+C(1+|u|^{2lq})h^{\frac{3q}{2}}\notag
        \\*\leq&~C(1+|u|^{3l^2q})h^{\frac{3q}{2}}.\label{eq:BE-correction-bounds}
    \end{align}

    For the mean of $\delta_2$, the stochastic projection term vanishes since $(P_{t+h}-P_t)g(t,u)$ is deterministic and $\E[\Delta W_{t,h}]=0$. Expanding $\widehat f(t+h,\cdot)$ at $u$ and retaining the time and projection integrals, we apply \eqref{eq:hatf-derivative-growth}, \eqref{eq:matrix-uniform-bounds}, \eqref{eq:BE-local-update-bounds} at order four, and \eqref{eq:BE-local-update-mean} to obtain
    \begin{align}
        |\E[\delta_2]|=&~\bigl|hD_u\widehat f(t+h,u)\E[\delta_1]+h\int_t^{t+h}\partial_s\widehat f(s,u)\,\mathrm{d}s+\bigl(\int_t^{t+h}(t+h-s)\ddot P_s\,\mathrm{d}s\bigr)\Psi(t,u)\notag
        \\*&~+h\E\bigl[\int_0^1(1-r)D_u^2\widehat f(t+h,u+r\delta_1)(\delta_1,\delta_1)\,\mathrm{d}r\bigr]\bigr|\notag
        \\\leq&~Ch(1+|u|^{2l})|\E[\delta_1]|+C(1+|u|^{2l})h^2\notag
        +Ch\bigl(\E[(1+|u|^{2l}+|\widetilde u|^{2l})^2]\bigr)^{\frac{1}{2}}\bigl(\E[|\delta_1|^4]\bigr)^{\frac{1}{2}}\notag
        \\*\leq&~C(1+|u|^{4l^2})h^2.\label{eq:BE-correction-mean}
    \end{align}

    We expand $w(t+h,\widetilde u)$ at $\bar u$ and add and subtract $D_uw(t+h,u)\delta_2$ in the linear term. Taking expectations gives
    \begin{align}\label{eq:BE-weak-correction-split}
        \E[w(t+h,\widetilde u)-w(t+h,\bar u)]
        =&~D_uw(t+h,u)\E[\delta_2]+\E\bigl[(D_uw(t+h,\bar u)-D_uw(t+h,u))\delta_2\bigr]\notag
        \\&~+\E\bigg[\int_0^1(1-r)D_u^2w(t+h,\bar u+r\delta_2)(\delta_2,\delta_2)\,\mathrm{d}r\bigg].
    \end{align}
    By \eqref{eq:w_spatial_growth} and \eqref{eq:BE-correction-mean}, the first term satisfies
    \begin{equation}\label{eq:BE-weak-correction-linear}
        |D_uw(t+h,u)\E[\delta_2]|\leq C(1+|u|^\gamma)|\E[\delta_2]|\leq C(1+|u|^{\gamma+4l^2})h^2.
    \end{equation}
    For the second term, we use the mean value formula for $D_uw(t+h,\cdot)$ along the segment $u+r(\bar u-u)$. By \eqref{eq:w_spatial_growth}, the Cauchy--Schwarz inequality, \eqref{eq:frozen-BE-increment-moment}, and \eqref{eq:BE-correction-bounds}, we obtain
    \begin{align}
        &~\bigl|\E\bigl[(D_uw(t+h,\bar u)-D_uw(t+h,u))\delta_2\bigr]\bigr|\notag
        \\\leq&~\E\Bigl[|\bar u-u|\,|\delta_2|\int_0^1|D_u^2w(t+h,u+r(\bar u-u))|\,\mathrm{d}r\Bigr]
        \leq C\E\bigl[(1+|u|^\gamma+|\bar u-u|^\gamma)|\bar u-u|\,|\delta_2|\bigr]\notag
        \\\leq&~C\Bigl((1+|u|^\gamma)\bigl(\E[|\bar u-u|^2]\bigr)^{\frac{1}{2}}+\bigl(\E[|\bar u-u|^{2(\gamma+1)}]\bigr)^{\frac{1}{2}}\Bigr)
        \bigl(\E[|\delta_2|^2]\bigr)^{\frac{1}{2}}\notag
        \\\leq&~C(1+|u|^{l(\gamma+1)+3l^2})\bigl(h^{\frac{1}{2}}+h^{\frac{\gamma+1}{2}}\bigr)h^{\frac{3}{2}}\notag
        \\*\leq&~C(1+|u|^{l(\gamma+1)+3l^2})h^2.\label{eq:BE-weak-correction-mixed}
    \end{align}

    For the Taylor remainder, \eqref{eq:w_spatial_growth} bounds the Hessian along the segment $\bar u+r\delta_2$. The Cauchy--Schwarz inequality, \eqref{eq:frozen-BE-increment-moment}, and \eqref{eq:BE-correction-bounds} at orders $2$, $4$, and $\gamma+2$ yield
    \begin{align}
        &~\Bigl|\E\Bigl[\int_0^1(1-r)D_u^2w(t+h,\bar u+r\delta_2)(\delta_2,\delta_2)\,\mathrm{d}r\Bigr]\Bigr|\notag
        \\\leq&~C\E\Bigl[\int_0^1(1-r)(1+|\bar u+r\delta_2|^\gamma)|\delta_2|^2\,\mathrm{d}r\Bigr]\notag
        \\\leq&~C\E\bigl[(1+|u|^\gamma+|\bar u-u|^\gamma+|\delta_2|^\gamma)|\delta_2|^2\bigr]\notag
        \\\leq&~C(1+|u|^\gamma)\E[|\delta_2|^2]+C\bigl(\E[|\bar u-u|^{2\gamma}]\bigr)^{\frac{1}{2}}\bigl(\E[|\delta_2|^4]\bigr)^{\frac{1}{2}}
        +C\E[|\delta_2|^{\gamma+2}]\notag
        \\\leq&~C(1+|u|^{3l^2(\gamma+2)})\bigl(h^3+h^{\frac{\gamma}{2}}h^3+h^{\frac{3(\gamma+2)}{2}}\bigr)\notag
        \\*\leq&~C(1+|u|^{3l^2(\gamma+2)})h^3.\label{eq:BE-weak-correction-remainder}
    \end{align}
    Since $l\geq1$ and $\gamma\geq2$, both $\gamma+4l^2$ and $l(\gamma+1)+3l^2$ are at most $3l^2(\gamma+2)$. Inserting \eqref{eq:BE-weak-correction-linear}, \eqref{eq:BE-weak-correction-mixed}, and \eqref{eq:BE-weak-correction-remainder} into \eqref{eq:BE-weak-correction-split} and using $h\leq1$ proves the assertion.
\end{proof}

\begin{proof}[Proof of Theorem \ref{thm:BE-weak-order-one}]
    Choose $q\geq\max\{2,\gamma,l(\gamma+4),3l^2(\gamma+2)\}$. Since $\psi(u)=w(T,u)$, \eqref{eq:w_spatial_growth} with $j=0$ gives $|\psi(u)|\leq C(1+|u|^q)$. Combining Propositions \ref{prop:exact-vs-frozen-BE} and \ref{prop:frozen-vs-BE-implicit} with the triangle inequality, we obtain, for $0<h\leq h_{\mathrm{BE}}$, $0\leq t\leq T-h$, and $u\in\operatorname{Im}(P_t)$,
    \begin{equation}\label{eq:BE-one-step-local-weak}
        \left|
        \E\bigl[w(t+h,U(t,u;t+h))\bigr]
        -\E\bigl[w(t+h,\widetilde{u}(t,u;t+h))\bigr]
        \right|\leq C(1+|u|^q)h^2.
    \end{equation}
    Choose $0<h_0<\min\{h_{\mathrm{BE}},h_q\}$, where $h_q$ is as in Lemma \ref{lem:moment_Y_nonglobal}. Proposition \ref{prop:wellposed_manifold_BE} gives Condition \textup{(i)} of Theorem \ref{thm:weak_convergence_sdae}, and \eqref{eq:BE-reduced-local} identifies the induced differential step. Since $u_0=P_0Y_0$, \eqref{eq:u_mom} at order $q$ gives
    \begin{equation*}
        \sup_{0\leq n\leq N}\E[|Y_n|^q]\leq C\bigl(1+|Y_0|^{ql}\bigr),
    \end{equation*}
    verifying Condition \textup{(ii)} with $\beta=l$. Estimate \eqref{eq:BE-one-step-local-weak} gives Condition \textup{(iii)} with the same $q$. With $h_*=h_0$, Theorem \ref{thm:weak_convergence_sdae} now gives \eqref{eq:BE-weak-order-one} with $q_\varphi=lq$.
\end{proof}

\section{Numerical experiments}\label{sec:experiments}

This section presents numerical experiments to illustrate constraint preservation and weak convergence of the BEM \eqref{eq:BE_full_state}. All simulations are performed in MATLAB R2024a using the Mersenne Twister random number generator with seed 100. Newton's method is used to solve the nonlinear equations at each BEM time step, with the $l_2$-norm of the difference between two successive iterates smaller than $10^{-5}$. For the constraint test, we take $T=100$ and $h=2^{-9}$. Weak errors are evaluated at $T=1$ with $h=2^{-k}$, $k=9,\cdots,13$, against a BEM reference solution with $h_{\mathrm{ref}}=2^{-16}$. Coarse and reference solutions share the same Brownian paths: each coarse increment is the sum of the corresponding reference increments.

For $T=Nh$, let $Y_{t_n}^{(h,j)}$ denote the numerical state on trajectory $j$ with stepsize $h$. We measure constraint preservation by the root mean square residual
\begin{equation*}
    \operatorname{Res}(t_n)=\left(\frac{1}{M}\sum_{j=1}^{M}\left|R_{t_n}F\bigl(t_n,Y_{t_n}^{(h,j)}\bigr)\right|^2\right)^{\frac{1}{2}},\quad n = 0,1,\cdots,N.
\end{equation*}
The weak error at time $T$ is estimated against the numerical reference by
\begin{equation*}
    \operatorname{Err}_h(T)=\left|\frac{1}{M}\sum_{j=1}^{M}\left(\varphi\bigl(Y_T^{(h_{\mathrm{ref}},j)}\bigr)-\varphi\bigl(Y_T^{(h,j)}\bigr)\right)\right|.
\end{equation*}
In our experiments, we consider the following four test functions in $C_{\mathrm{pol}}^4(\R^d;\R)$:
\begin{equation*}
    \varphi_1(x)=\sum_{i=1}^{d}\tanh x_i,\enspace \varphi_2(x)=\arctan\!\left(\sum_{i=1}^{d}x_i^2\right),\enspace \varphi_3(x)=\frac{1}{1+\sum_{i=1}^{d}x_i^2},\enspace \varphi_4(x)=\mathrm{e}^{-\sum_{i=1}^{d}x_i^2}.
\end{equation*}
We choose $M$ sufficiently large so that the $95\%$ confidence half-widths of the paired Monte Carlo estimates are less than one tenth of the corresponding reported weak errors for all test functions and coarse stepsizes. The weak convergence rates are estimated by least-squares fitting on a log-log scale over the five coarse grids.

\begin{example}\label{ex:circuit}
    Consider a stochastic extension of the nonlinear circuit in \cite[Section~4.2]{Filipkovska2026}, whose parameters vary with time. Following the approach to modeling stochastic resistance in \cite[Section~IV]{BrancikKolarova2013}, we represent resistance fluctuations by multiplicative Brownian noise. $X_t=(X_{1,t},X_{2,t},X_{3,t})^\top$ satisfies
    \begingroup
    \def\minalignsep{0pt}\def\mintagsep{5pt}
    \thinmuskip=2mu\medmuskip=2mu\thickmuskip=3mu
    \begin{flalign}\label{eq:circuit}
        &\begin{pmatrix}
            L(t)&0&0\\
            0&0&0\\
            0&0&0
        \end{pmatrix}\,\mathrm{d}X_t
        =\begin{pmatrix}
            E(t)-(R_1(t)+L'(t))X_{1,t}-X_{1,t}^5-\frac{1}{3}\cos X_{2,t}\\ X_{1,t}-X_{2,t}-X_{3,t}-I(t)-\frac{G_3(t)}{3}\cos X_{2,t}\\ R_2(t)X_{3,t}-\frac{1}{3}\cos X_{2,t}+\frac{1}{3}\cos X_{3,t}
        \end{pmatrix}\,\mathrm{d}t
        -\sigma\begin{pmatrix}X_{1,t}\\0\\0\end{pmatrix}\,\mathrm{d}W_t. &&
    \end{flalign}
    \endgroup
    We set $L(t)=(t+10)^{-\frac{1}{2}}+0.01$, $R_1(t)=1+\frac{1}{2}\sin t$, $R_2(t)=3+\frac{1}{2}\sin t$, $G_3(t)=(1+t)^{-1}$, $I(t)=(1+\log(1+t))^{-1}$, and $E(t)=100(1+t)^{-2}$. We choose the consistent initial currents $X_{1,0}=\frac{4}{3}$ and $X_{2,0}=X_{3,0}=0$, and set the noise intensity to $\sigma=0.25$. Here $A_t=\operatorname{diag}(L(t),0,0)$, and the constraint set is
    \begin{equation*}
        \mathcal M_t=\left\{x\in\R^3:
        \begin{aligned}
            x_1-x_2-x_3-I(t)-\frac{G_3(t)}{3}\cos x_2=&~0,
            \\R_2(t)x_3-\frac{1}{3}\cos x_2+\frac{1}{3}\cos x_3=&~0
        \end{aligned}
        \right\}.
    \end{equation*}
    Equation \eqref{eq:circuit} satisfies Assumptions \ref{ass:At-structure} and \ref{ass:global-weak} with $p=1$, $p_0=9$, and $l=5$.

    We use $M=5\times10^4$ independent trajectories. The results are consistent with weak order one, with estimated weak convergence rates from $0.9984$ to $1.0107$. The RMS algebraic residual varies over time, with a maximum of $1.0282\times10^{-12}$. Newton's method required at most $4$ iterations per time step, with averages of $2.4850$ for $T=100$ and $2.1841$ for $T=1$.

    \begin{table}[!htbp]
        \centering
        \small
        \setlength{\tabcolsep}{5pt}
        \caption{Weak errors and convergence orders for \eqref{eq:circuit}}
        \label{tab:circuit-weak-errors}
        \begin{tabular}{ccccc}
            \toprule
            $h$ & $\varphi_1$ & $\varphi_2$ & $\varphi_3$ & $\varphi_4$\\
            \midrule
            $2^{-9}$ & $7.5957\times10^{-4}$ & $4.8793\times10^{-4}$ & $3.2409\times10^{-4}$ & $1.6667\times10^{-4}$\\
            $2^{-10}$ & $4.0752\times10^{-4}$ & $2.6111\times10^{-4}$ & $1.7327\times10^{-4}$ & $8.9613\times10^{-5}$\\
            $2^{-11}$ & $2.0833\times10^{-4}$ & $1.3298\times10^{-4}$ & $8.8106\times10^{-5}$ & $4.6020\times10^{-5}$\\
            $2^{-12}$ & $1.0234\times10^{-4}$ & $6.5328\times10^{-5}$ & $4.3286\times10^{-5}$ & $2.2598\times10^{-5}$\\
            $2^{-13}$ & $4.6758\times10^{-5}$ & $2.9576\times10^{-5}$ & $1.9525\times10^{-5}$ & $1.0431\times10^{-5}$\\
            \midrule
            Order & $1.0037$ & $1.0087$ & $1.0107$ & $0.9984$\\
            Max. rel. CI half-width & $5.25\%$ & $6.83\%$ & $7.48\%$ & $3.65\%$\\
            \bottomrule
        \end{tabular}
    \end{table}

    \begin{figure}[!htbp]
        \centering
        \subfigure[constraint residuals]{%
            \includegraphics[width=0.4\textwidth]{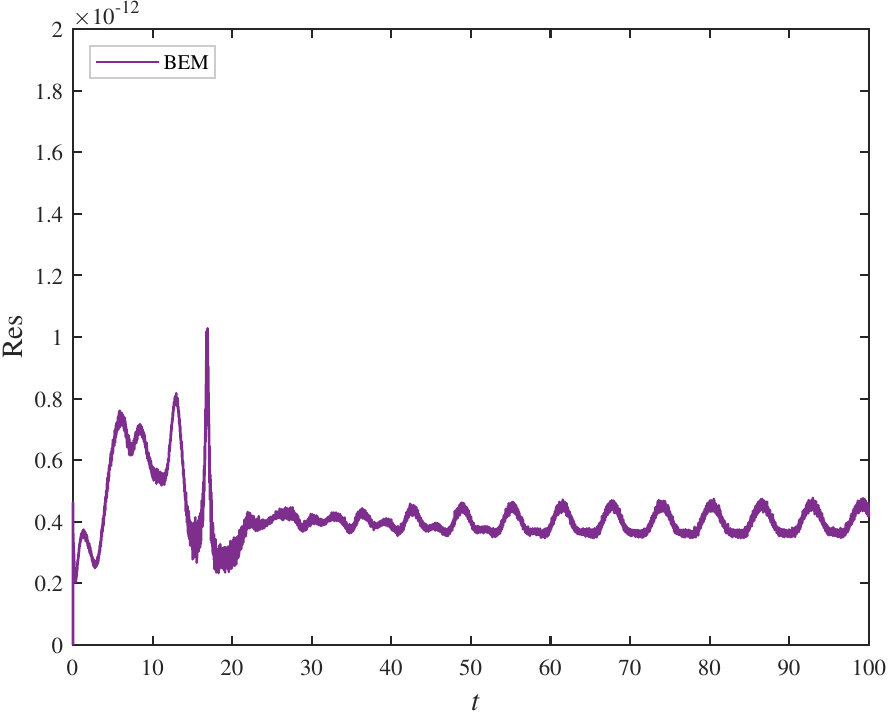}%
            \label{fig:constraint-residuals}
        }\quad
        \subfigure[weak errors]{%
            \includegraphics[width=0.4\textwidth]{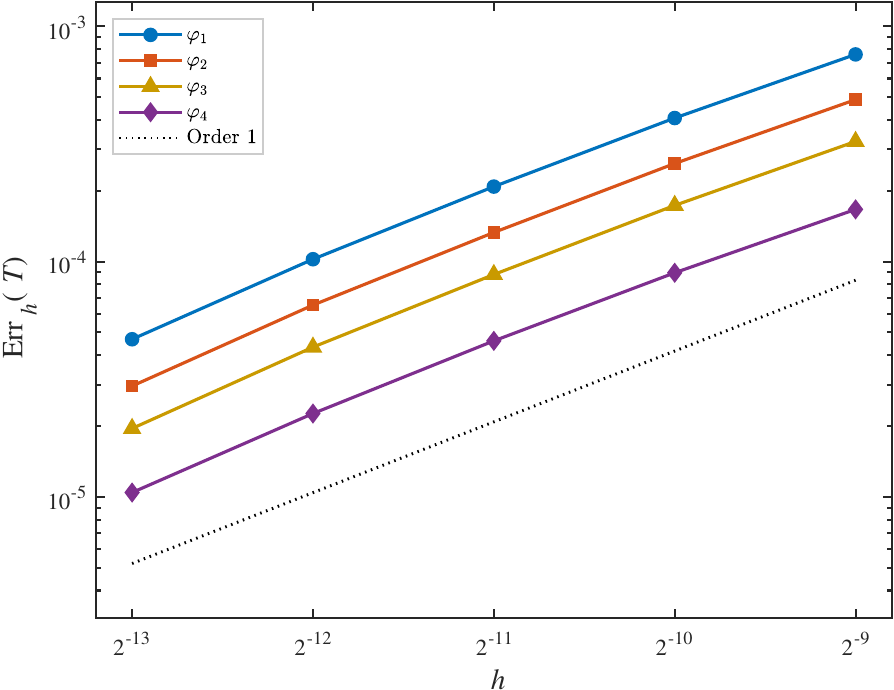}%
            \label{fig:filipkovska-weak-error}
        }
        \caption{Constraint residuals (a) and weak errors (b) for \eqref{eq:circuit}}
        \label{fig:numerical-results}
    \end{figure}
\end{example}
\FloatBarrier

\begin{example}\label{ex:rotating}
    Consider a two-dimensional Langevin system whose differential and algebraic subspaces rotate with time. The state $X_t=(X_{1,t},X_{2,t})^\top$ satisfies
    \begingroup
    \thinmuskip=2mu\medmuskip=2mu\thickmuskip=3mu
    \begin{equation}\label{eq:rotating-langevin}
        \begin{pmatrix}
            \cos^2(\omega t)&\frac{1}{2}\sin(2\omega t)\\
            \frac{1}{2}\sin(2\omega t)&\sin^2(\omega t)
        \end{pmatrix}\,\mathrm{d}X_t
        =\bigl(X_t-(1+\gamma+\kappa|A_tX_t|^2)A_tX_t\bigr)\,\mathrm{d}t
        +\sigma\begin{pmatrix}\cos(\omega t)\\\sin(\omega t)\end{pmatrix}\,\mathrm{d}W_t,
    \end{equation}
    \endgroup
    where $A_t$ is the matrix on the left, $A_t^{-}=P_t=A_t$, and $Q_t=R_t=I_2-P_t$. We set $\gamma=\kappa=1$, $\sigma=0.5$, $\omega=\frac{\pi}{2}$, and $X_0=(1,0)^\top$. Since $R_tG(t,x)=0$ and $R_tF(t,x)=R_tx$, the constraint set is
    $\mathcal M_t=\{x\in\R^2:-\sin(\omega t)x_1+\cos(\omega t)x_2=0\}$. Equation \eqref{eq:rotating-langevin} satisfies Assumptions \ref{ass:At-structure} and \ref{ass:global-weak} with $p=1$, $p_0=9$, and $l=3$.

    We use $M=2\times10^4$ independent trajectories. The results are consistent with weak order one for a system whose differential and algebraic subspaces rotate with time, with estimated weak convergence rates from $1.0367$ to $1.0527$. Unlike the nonlinear constraints in Example \ref{ex:circuit}, the normal constraint here is linear, so the Newton update satisfies it to floating-point roundoff, giving a maximum RMS algebraic residual of $2.5457\times10^{-17}$. Newton's method required at most $3$ iterations per time step, with averages of $2.0029$ for $T=100$ and $1.9992$ for $T=1$.

    \begin{table}[!htbp]
        \centering
        \small
        \setlength{\tabcolsep}{5pt}
        \caption{Weak errors and convergence orders for \eqref{eq:rotating-langevin}}
        \label{tab:rotating-langevin-weak-errors}
        \begin{tabular}{ccccc}
            \toprule
            $h$ & $\varphi_1$ & $\varphi_2$ & $\varphi_3$ & $\varphi_4$\\
            \midrule
            $2^{-9}$ & $1.4420\times10^{-4}$ & $1.2983\times10^{-4}$ & $8.2920\times10^{-5}$ & $1.0452\times10^{-4}$\\
            $2^{-10}$ & $7.2732\times10^{-5}$ & $6.4717\times10^{-5}$ & $4.1318\times10^{-5}$ & $5.2091\times10^{-5}$\\
            $2^{-11}$ & $3.5885\times10^{-5}$ & $3.1548\times10^{-5}$ & $2.0148\times10^{-5}$ & $2.5397\times10^{-5}$\\
            $2^{-12}$ & $1.7262\times10^{-5}$ & $1.5262\times10^{-5}$ & $9.7384\times10^{-6}$ & $1.2281\times10^{-5}$\\
            $2^{-13}$ & $8.1457\times10^{-6}$ & $6.9751\times10^{-6}$ & $4.4462\times10^{-6}$ & $5.6103\times10^{-6}$\\
            \midrule
            Order & $1.0367$ & $1.0521$ & $1.0527$ & $1.0524$\\
            Max. rel. CI half-width & $3.86\%$ & $3.65\%$ & $3.83\%$ & $3.71\%$\\
            \bottomrule
        \end{tabular}
    \end{table}

    \begin{figure}[!htbp]
        \centering
        \subfigure[constraint residuals]{%
            \includegraphics[width=0.4\textwidth]{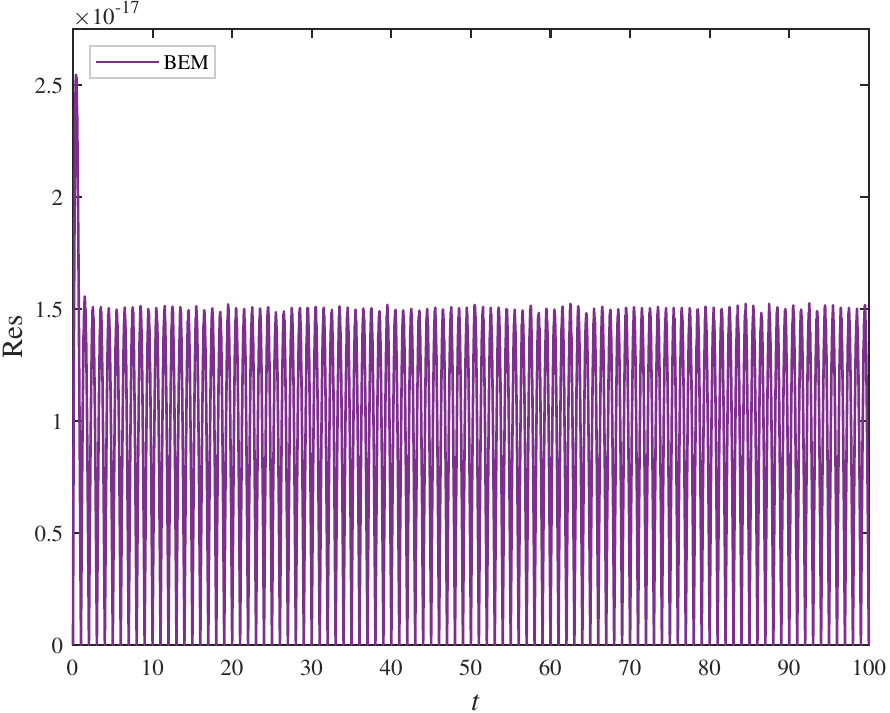}%
            \label{fig:rotating-constraint-residuals}
        }\quad
        \subfigure[weak errors]{%
            \includegraphics[width=0.4\textwidth]{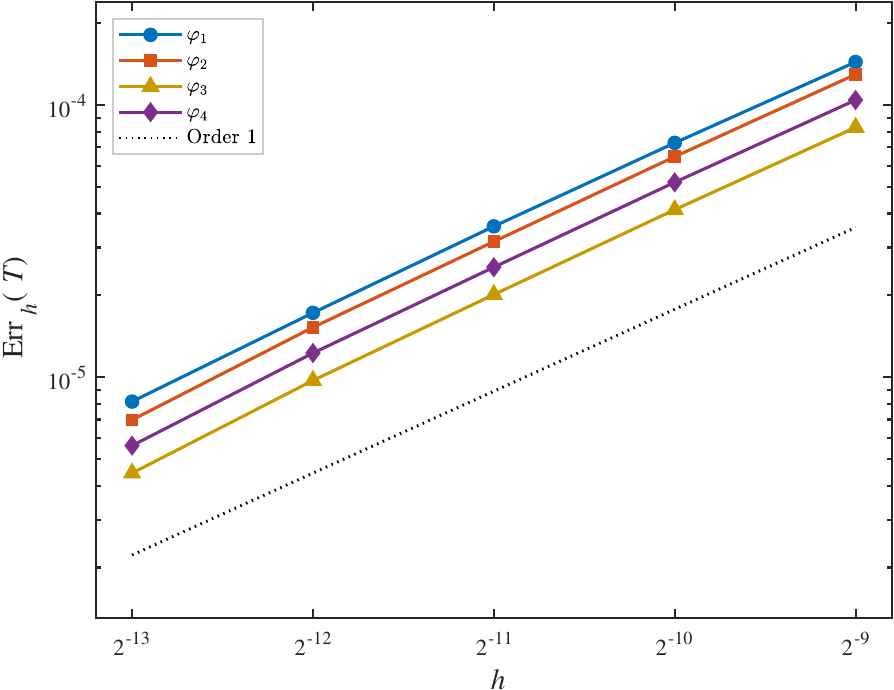}%
            \label{fig:rotating-weak-errors}}
        \caption{Constraint residuals (a) and weak errors (b) for \eqref{eq:rotating-langevin}}
        \label{fig:rotating-numerical-results}
    \end{figure}
\end{example}

\section{Conclusion and future work}\label{sec:conclusion}

In this paper, we investigated weak convergence for nonautonomous index-$1$ SDAEs with moving differential and algebraic subspaces and non-globally Lipschitz coefficients. We established an abstract weak convergence theorem for constraint-preserving one-step methods and developed high-order Kolmogorov regularity estimates without requiring uniform ellipticity. Based on these results, we proved that the proposed BEM preserves the algebraic constraints exactly and achieves weak convergence of order one. Numerical experiments for a nonlinear stochastic circuit and a rotating constrained Langevin system illustrated the theoretical results.

Two natural directions for future research are to extend the weak convergence analysis to higher-index SDAEs and to develop higher-order weak approximation methods that preserve the algebraic constraints in the presence of moving differential and algebraic subspaces.

\appendix
\section{Kolmogorov regularity via variational estimates}\label{app:flow-estimates}

We establish Kolmogorov regularity for nonautonomous SDEs whose drift $b$ and diffusion $\sigma$ satisfy Assumption \ref{ass:app-coefficients}. For the index-$1$ SDAE \eqref{eq:sdae}, Assumptions \ref{ass:At-structure} and \ref{ass:global-weak} imply that the reduced coefficients $b=f$ and $\sigma=g$ satisfy this assumption with $K=2p+2$, as shown in the proof of Lemma \ref{lem:w_regularity}.

\subsection{Assumption and moment estimates}\label{app:sde-assumptions}

Fix $T>0$ and $d,m\in\N$. Let $W$ be an $m$-dimensional Brownian motion on a filtered probability space satisfying the usual conditions. Let $b$ and $\sigma$ be deterministic functions on $[0,T]\times\R^d$ with values in $\R^d$ and $\R^{d\times m}$, respectively. Consider
\begin{equation}\label{eq:app-general-sde}
    \mathrm{d}X_t^{s,x}=b(t,X_t^{s,x})\,\mathrm{d}t+\sigma(t,X_t^{s,x})\,\mathrm{d}W_t,\quad X_s^{s,x}=x,\quad 0 \leq s \leq t \leq T.
\end{equation}
Write $X_t^{s,x}$ for the value at time $t$ of the solution starting from $x$ at time $s$. Fix an integer $K\geq1$ and an exponent $p_0>2K$, and set $D_x^0b=b$ and $D_x^0\sigma=\sigma$. For $\varphi\in C^2(\R^d;\R)$, define the generator by
\begin{equation*}
    \mathcal{L}_s\varphi(x):=D_x\varphi(x)b(s,x)+\frac{1}{2}\operatorname{Tr}\!\bigl(\sigma(s,x)\sigma(s,x)^\top D_x^2\varphi(x)\bigr).
\end{equation*}

\begin{assumption}\label{ass:app-coefficients}
    The coefficients $b$ and $\sigma$ and their spatial derivatives through order $K$ are jointly continuous in $(t,x)$. There exist $C>0$, $\ell\geq0$, and $L\geq0$ such that
    \begin{gather}
        |D_x^kb(t,x)|+|D_x^k\sigma(t,x)|\leq C(1+|x|^\ell),\quad 0 \leq k \leq K, t \in [0,T], x \in \R^{d},\label{eq:app-sde-growth}
        \\\langle D_xb(t,x)z,z\rangle+\frac{p_0-1}{2}|D_x\sigma(t,x)z|^2\leq L|z|^2,\quad t \in [0,T], x, z \in \R^{d}.\label{eq:app-sde-variational}
    \end{gather}
    For every $\lambda>0$ there exists $K_\lambda\geq0$ such that
    \begin{equation}\label{eq:app-sde-coercivity}
        \langle x,b(t,x)\rangle+\lambda|\sigma(t,x)|^2\leq K_\lambda(1+|x|^2),\quad t \in [0,T], x \in \R^{d}.
    \end{equation}
\end{assumption}

Condition \eqref{eq:app-sde-coercivity} yields moment bounds of every order for the solution, while the variational estimates at order $j$ hold for $2\leq q<\frac{p_0}{j}$. Since $2<\frac{p_0}{K}$, any $2<q<\frac{p_0}{K}$ gives the higher moment bound used for $L^2$ convergence in Proposition \ref{prop:app-variational-estimates}(ii).

\begin{lemma}\label{lem:app-state}
    Suppose that Assumption \ref{ass:app-coefficients} holds. For every $s\in[0,T]$ and $x\in\R^d$, \eqref{eq:app-general-sde} has a unique strong solution on $[s,T]$. For every $q\geq2$, there exists a constant $C>0$, independent of $s$, $r$, $t$, and $x$, such that
    \begin{gather}
        \E[|X_t^{s,x}|^q]\leq C(1+|x|^q),\quad 0 \leq s \leq t \leq T,\label{eq:app-state-moments}
        \\\E[|X_t^{s,x}-X_r^{s,x}|^q]\leq C(1+|x|^{q(\ell\vee1)})|t-r|^{\frac{q}{2}},\quad 0 \leq s \leq r \leq t \leq T.\label{eq:app-state-increments}
    \end{gather}
\end{lemma}

\begin{proof}
    Existence, uniqueness, and \eqref{eq:app-state-moments} follow from \cite[Theorem 3.5, (3.45)]{MR2894052}, applied with $V(x)=(1+|x|^2)^{\frac{q}{2}}$. For \eqref{eq:app-state-increments}, apply H\"older's inequality in time to the drift with exponents $q$ and $\frac{q}{q-1}$. For the stochastic integral, use the Burkholder--Davis--Gundy inequality followed by H\"older's inequality in time with $\frac{q}{2}$ and $\frac{q}{q-2}$ when $q>2$, and use It\^o's isometry when $q=2$. The bounds \eqref{eq:app-sde-growth} and \eqref{eq:app-state-moments} then give \eqref{eq:app-state-increments}.
\end{proof}

\begin{lemma}\label{lem:app-truncation}
    Fix a probability space $(\Omega,\F,\P)$. Write $|\cdot|$ for the norm in each space. We say that $X_t^n$ converges to zero uniformly in probability on $[0,T]$ if
    \begin{equation*}
        \lim\limits_{n\to\infty}\sup_{t\in[0,T]}\P\bigl(|X_t^n|>\varepsilon\bigr)=0,\quad \varepsilon > 0.
    \end{equation*}

    \noindent\textup{(i)} Let $X_t^n$, $n\in\N$, $t\in[0,T]$, be random variables with values in a separable real normed space. If $X_t^n$ converges to zero uniformly in probability on $[0,T]$ and $\limsup\limits_{n\to\infty}\sup\limits_{t\in[0,T]}\E[|X_t^n|^p]<\infty$ for some $p>0$, then
    \begin{equation*}
        \lim\limits_{n\to\infty}\sup_{t\in[0,T]}\E[|X_t^n|^q]=0,\quad 0 < q < p.
    \end{equation*}

    \noindent\textup{(ii)} Fix $m\geq1$. For $n\in\N$ and $t\in[0,T]$, let $A_t^n,\widetilde A_t^n$ be random bounded $m$-linear operators with common domain and codomain, and let $v_{t,i}^n,\widetilde v_{t,i}^n$ be random vectors in the $i$th argument space. Assume that
    \begin{equation*}
        \sup\limits_{n\in\N}\sup_{t\in[0,T]}\E\Bigl[|A_t^n|+|\widetilde A_t^n|+\sum_{i=1}^m\bigl(|v_{t,i}^n|+|\widetilde v_{t,i}^n|\bigr)\Bigr]<\infty.
    \end{equation*}
    If $|A_t^n-\widetilde A_t^n|$ and $|v_{t,i}^n-\widetilde v_{t,i}^n|$, $1\leq i\leq m$, converge to zero uniformly in probability on $[0,T]$, then for every $\delta>0$,
    \begin{equation}\label{eq:app-multilinear-convergence}
        \lim\limits_{n\to\infty}\sup_{t\in[0,T]}
        \P\Bigl(\bigl|A_t^n(v_{t,1}^n,\cdots,v_{t,m}^n)-\widetilde A_t^n(\widetilde v_{t,1}^n,\cdots,\widetilde v_{t,m}^n)\bigr|>\delta\Bigr)=0.
    \end{equation}
\end{lemma}

\begin{proof}
    \textup{(i)} Fix $0<q<p$ and $\varepsilon>0$. Split the expectation at $|X_t^n|=\varepsilon$ and apply H\"older's inequality on $\{|X_t^n|>\varepsilon\}$. For all sufficiently large $n$, this gives
    \begin{equation*}
        \sup_{t\in[0,T]}\E[|X_t^n|^q]\leq \varepsilon^q+C\Bigl(\sup_{t\in[0,T]}\P\bigl(|X_t^n|>\varepsilon\bigr)\Bigr)^{1-\frac{q}{p}}.
    \end{equation*}
    Taking the upper limit as $n$ tends to infinity and then letting $\varepsilon$ tend to zero proves \textup{(i)}.

    \noindent\textup{(ii)} Fix $R\geq1$. When both operators and all vectors have norm at most $R$, replacing the operator and then one vector at a time gives
    \begin{equation*}
        \bigl|A_t^n(v_{t,1}^n,\cdots,v_{t,m}^n)-\widetilde A_t^n(\widetilde v_{t,1}^n,\cdots,\widetilde v_{t,m}^n)\bigr|
        \leq R^m\Bigl(|A_t^n-\widetilde A_t^n|+\sum_{i=1}^m|v_{t,i}^n-\widetilde v_{t,i}^n|\Bigr).
    \end{equation*}
    The first-moment bound and Markov's inequality give probability at most $\frac{C}{R}$ that any operator or vector norm exceeds $R$, uniformly in $n\in\N$ and $t\in[0,T]$. For fixed $R$, the right-hand side converges to zero uniformly in probability by the union bound. Taking the upper limit in $n$ and then letting $R$ tend to infinity gives \eqref{eq:app-multilinear-convergence}.
\end{proof}

\begin{lemma}\label{lem:app-linear-estimate}
    Fix $s\in[0,T]$ and let $\mathcal{A}_t$ and $\mathcal{B}_t$ be continuous adapted linear maps on $\R^d$ with values in $\R^d$ and $\R^{d\times m}$, respectively. Assume there is a constant $L\geq0$ such that
    \begin{equation*}
        \P\Bigl(\langle\mathcal{A}_tz,z\rangle+\frac{p_0-1}{2}|\mathcal{B}_tz|^2\leq L|z|^2,
         \forall\,t \in [s,T], \forall\,z \in \R^d\Bigr)=1.
    \end{equation*}
    For $2\leq q<p_0$, let $J_s\in L^q$ be $\F_s$-measurable and let $\alpha,\beta$ be progressively measurable with $\int_s^T\E[|\alpha_t|^q+|\beta_t|^q]\,\mathrm{d}t<\infty$. Then the equation
    $\mathrm{d}J_t=(\mathcal{A}_tJ_t+\alpha_t)\,\mathrm{d}t+(\mathcal{B}_tJ_t+\beta_t)\,\mathrm{d}W_t$
    has a unique continuous adapted solution. Moreover,
    \begin{equation}\label{eq:app-linear-estimate}
        \sup_{s\leq t\leq T}\E[|J_t|^q]
        \leq C\bigg(\E[|J_s|^q]+\int_s^T\E[|\alpha_t|^q+|\beta_t|^q]\,\mathrm{d}t\bigg).
    \end{equation}
    The constant depends only on $q,p_0,L,T$.
\end{lemma}

\begin{proof}
    Existence and uniqueness follow by localization of the continuous linear coefficients, square integrability of $J_s$, and square integrability of $\alpha$ and $\beta$ in time and probability. To obtain estimate \eqref{eq:app-linear-estimate}, set the parameters $p$ and $q_1$ in \cite[Theorem 1.1(i), (3)--(4)]{MR4260476} both equal to the exponent $q$ in this lemma, and take $q_2=\infty$. Since $q<p_0$, the bound on $\mathcal{A}_t,\mathcal{B}_t$ and Young's inequality give the required growth estimate
    \begin{equation*}
        \langle z,\mathcal{A}_tz+\alpha_t\rangle+\frac{q-1}{2}|\mathcal{B}_tz+\beta_t|^2\leq C(|z|^2+|\alpha_t|^2+|\beta_t|^2).
    \end{equation*}
    For $q>2$, apply H\"older's inequality in time with exponents $\frac{q}{2}$ and $\frac{q}{q-2}$ to the squared $L^q$ norms of $\alpha$ and $\beta$ in the cited estimate. For $q=2$, the squared norms are already their second moments. This gives \eqref{eq:app-linear-estimate}.
\end{proof}

Fix $2\leq q<p_0$ and let $X,Y$ be two solutions of \eqref{eq:app-general-sde} driven by the same Brownian motion from the deterministic time $s$, with $\F_s$-measurable initial values and $X_s-Y_s\in L^q$. The mean value formula, Jensen's inequality, and condition \eqref{eq:app-sde-variational} give
\begin{equation}\label{eq:app-difference-monotonicity}
    \langle b(t,X_t)-b(t,Y_t),X_t-Y_t\rangle+\frac{p_0-1}{2}|\sigma(t,X_t)-\sigma(t,Y_t)|^2\leq L|X_t-Y_t|^2.
\end{equation}
It\^o's formula and \eqref{eq:app-difference-monotonicity} give
\begin{equation}\label{eq:app-difference-ito}
    \mathrm{d}|X_t-Y_t|^q\leq qL|X_t-Y_t|^q\,\mathrm{d}t+q|X_t-Y_t|^{q-2}\bigl\langle X_t-Y_t,\bigl(\sigma(t,X_t)-\sigma(t,Y_t)\bigr)\,\mathrm{d}W_t\bigr\rangle.
\end{equation}
Let $\tau_N:=\inf\{r\in[s,T]:|X_r|+|Y_r|\geq N\}$. Applying It\^o's product rule to $e^{-qL(r-s)}|X_r-Y_r|^q$ on $[s,t\wedge\tau_N]$, using \eqref{eq:app-difference-ito}, taking expectations, and applying Fatou's lemma as $N$ tends to infinity give, for $2\leq q<p_0$,
\begin{equation}\label{eq:app-random-start-stability}
    \sup_{s\leq t\leq T}\E[|X_t-Y_t|^q]\leq e^{qLT}\E[|X_s-Y_s|^q].
\end{equation}
For a function $H$ of the initial value and a direction $\zeta\in\R^d$, define $\Delta_\varepsilon^{\zeta}H(x):=\frac{H(x+\varepsilon \zeta)-H(x)}{\varepsilon}$. We take $|\zeta|\leq1$ and $|\zeta_i|\leq1$ in the estimates below. In difference quotient estimates, $0<|\varepsilon|\leq1$. Applying \eqref{eq:app-random-start-stability} at $x+\varepsilon\zeta$ and $x$ gives the following bound, where $C$ depends only on $q,L,T$.
\begin{equation}\label{eq:app-first-quotient-bound}
    \sup_{s\leq t\leq T}\E\bigl[|\Delta_\varepsilon^{\zeta}X_t^{s,x}|^q\bigr]\leq C,\quad 2 \leq q < p_0.
\end{equation}

\subsection{Kolmogorov regularity}\label{app:kolmogorov-regularity}

Recall from Section \ref{sec:index1-setting} that $\Pi_j^*$ consists of the partitions of $I_j$ into at least two blocks. For fixed directions $\zeta_1,\cdots,\zeta_K\in\R^d$, define the variational processes recursively. For $1\leq j\leq K$ and $c\in\{b,\sigma\}$, set
\begin{equation}\label{eq:app-partition-source}
    S_c^{I_j}(s,x;t):=\sum\limits_{\pi\in\Pi_j^*}D_x^{|\pi|}c(t,X_t^{s,x})\bigl(J_{s,t}^{B}(x):B\in\pi\bigr).
\end{equation}
The process $J_{s,t}^{I_j}(x)$ solves
\begin{equation}\label{eq:app-general-variation}
    \mathrm{d}J_{s,t}^{I_j}(x)=\bigl(D_xb(t,X_t^{s,x})J_{s,t}^{I_j}(x)+S_b^{I_j}(s,x;t)\bigr)\,\mathrm{d}t+\bigl(D_x\sigma(t,X_t^{s,x})J_{s,t}^{I_j}(x)+S_\sigma^{I_j}(s,x;t)\bigr)\,\mathrm{d}W_t
\end{equation}
with $J_{s,s}^{I_1}(x)=\zeta_1$ and $J_{s,s}^{I_j}(x)=0$ for $2\leq j\leq K$. For each nonempty $B\subseteq I_K$, use \eqref{eq:app-partition-source}--\eqref{eq:app-general-variation} at order $|B|$ to define $J^B$ with directions $(\zeta_i)_{i\in B}$, ordered by increasing index. Since $\Pi_1^*=\varnothing$, $S_c^{I_1}=0$, and \eqref{eq:app-sde-variational} gives the coefficient bound in Lemma \ref{lem:app-linear-estimate}. Taking $q=2<p_0$ gives a unique first-order solution. For $j\geq2$, at each $t\in[s,T]$ project $X_t^{s,x}$ and each $J_{s,t}^B(x)$ with $\varnothing\ne B\subsetneq I_j$ onto the closed ball of radius $N$ in \eqref{eq:app-partition-source} and \eqref{eq:app-general-variation}. The resulting linear coefficients still satisfy \eqref{eq:app-sde-variational}, and the projected processes give bounded sums in \eqref{eq:app-partition-source} for $c\in\{b,\sigma\}$, so the same lemma gives a unique solution. Let $\tau_N$ be the first time in $[s,T]$ at which $|X_t^{s,x}|$ or any $|J_{s,t}^B(x)|$ with $\varnothing\ne B\subsetneq I_j$ is at least $N$, with $\tau_N=T$ if this never occurs. For $M>N$, the two truncated equations agree on $[s,\tau_N)$, so pathwise uniqueness and continuity give equality of their solutions on $[s,\tau_N]$. On each continuous sample path, the solution and the finitely many lower-order processes are bounded on $[s,T]$, so $\tau_N=T$ for all sufficiently large $N$. The solutions therefore define a solution of \eqref{eq:app-general-variation} on $[s,T]$, and the same stopped uniqueness argument gives pathwise uniqueness there.

\begin{lemma}\label{lem:app-krylov}
    Fix $s\in[0,T]$. Suppose that Assumption \ref{ass:app-coefficients} holds. The variational processes in \eqref{eq:app-general-variation} are the successive directional derivatives of $X_t^{s,x}$ with respect to $x$ through order $K$, with convergence in probability measured by the supremum over $t\in[s,T]$. For every $x\in\R^d$, $\delta>0$, and sequence $\{\varepsilon_n\}_{n\in\N}$ of nonzero real numbers tending to zero, the difference quotients satisfy
    \begin{gather*}
        \lim_{n\to\infty}\P\Bigl(\sup_{s\leq t\leq T}\bigl|\Delta_{\varepsilon_n}^{\zeta_1}X_t^{s,x}-J_{s,t}^{I_1}(x)\bigr|>\delta\Bigr)=0,
        \\\lim_{n\to\infty}\P\Bigl(\sup_{s\leq t\leq T}\bigl|\Delta_{\varepsilon_n}^{\zeta_j} J_{s,t}^{I_{j-1}}(x)-J_{s,t}^{I_j}(x)\bigr|>\delta\Bigr)=0, \quad 2 \leq j \leq K.
    \end{gather*}
    Moreover, for fixed directions $\zeta_1,\cdots,\zeta_j$ and every sequence $\{x_n\}_{n\in\N}$ in $\R^d$ converging to $x$,
    \begin{equation*}
        \lim_{n\to\infty}\P\Bigl(\sup_{s\leq t\leq T}|J_{s,t}^{I_j}(x_n)-J_{s,t}^{I_j}(x)|>\delta\Bigr)=0,\quad 1 \leq j \leq K, \delta > 0.
    \end{equation*}
\end{lemma}

\begin{proof}
    For each $R>0$, \eqref{eq:app-sde-growth} bounds $D_x^kb$ and $D_x^k\sigma$ on $[0,T]\times\{y:|y|\leq R\}$ for $0\leq k\leq K$, and Lemma \ref{lem:app-state} gives existence of the solution on $[s,T]$ for every initial value $x$. After shifting the initial time to zero, apply \cite[Definition 4.9 and Theorem 4.10]{MR1731794} with $n=K$ and initial value $x$ as parameter.
\end{proof}

\begin{proposition}\label{prop:app-variational-estimates}
    Suppose that Assumption \ref{ass:app-coefficients} holds.
    \begin{enumerate}
        \item[(i)] There exist $C=C(j,q)>0$ and $\rho=\rho(j,q)\geq0$ such that, for all $s\in[0,T]$ and $x\in\R^d$,
        \begin{gather}
            \sup_{s\leq t\leq T}\E\big[|J_{s,t}^{I_j}(x)|^q\big]\leq C(1+|x|^{q\rho}),\quad 1 \leq j \leq K, 2 \leq q < \frac{p_0}{j},\label{eq:app-variation-moments}
            \\\sup_{s\leq t\leq T}\E\big[|\Delta_\varepsilon^{\zeta_j}J_{s,t}^{I_{j-1}}(x)|^q\big]\leq C(1+|x|^{q\rho}),\quad 2 \leq j \leq K, 2 \leq q < \frac{p_0}{j}.\label{eq:app-quotient-moments}
        \end{gather}
        The estimate \eqref{eq:app-quotient-moments} holds for every $0<|\varepsilon|\leq1$ with the same constants.
        \item[(ii)] Fix $(s,x)\in[0,T]\times\R^d$ and directions $\zeta_1,\cdots,\zeta_K$. For any sequence $\{(s_n,x_n)\}_{n\in\N}$ in $[0,T]\times\R^d$ converging to $(s,x)$, set $r_n:=s_n\vee s$. Then
        \begin{align}
            \lim\limits_{n\to\infty}\sup_{r_n\leq t\leq T}\E\big[|X_t^{s_n,x_n}-X_t^{s,x}|^2\big]=&~0,\label{eq:app-state-continuity}
            \\\lim\limits_{n\to\infty}\sup_{r_n\leq t\leq T}\E\big[|J_{s_n,t}^{I_j}(x_n)-J_{s,t}^{I_j}(x)|^2\big]=&~0,\quad 1 \leq j \leq K.\label{eq:app-variation-continuity}
        \end{align}
    \end{enumerate}
\end{proposition}

\begin{proof}
    For each $1\leq j\leq K$ and $2\leq q<\frac{p_0}{j}$, choose
    \begin{equation*}
        q < q_j < \frac{p_0}{j},\quad q_i=\frac{j}{i}q_j\quad (1 \leq i < j),\quad \frac{1}{q_0}=\frac{1}{q}-\frac{1}{q_j}.
    \end{equation*}
    Then $q_0>q$ and $q<q_i<\frac{p_0}{i}$ for $1\leq i\leq j$. For any positive integers $m_1,\cdots,m_r$ with $\sum_{a=1}^r m_a=j$,
    \begin{equation}\label{eq:app-holder-exponents}
        \frac{1}{q_0}+\sum_{a=1}^r\frac{1}{q_{m_a}}
        =\frac{1}{q_0}+\frac{1}{jq_j}\sum_{a=1}^r m_a
        =\frac{1}{q}.
    \end{equation}
    For every initial pair $(s,x)$, the processes $D_xb(t,X_t^{s,x})$ and $D_x\sigma(t,X_t^{s,x})$ are continuous and adapted and satisfy \eqref{eq:app-sde-variational}. We prove \eqref{eq:app-variation-moments} by induction on $j$. For $j=1$, $J_{s,s}^{I_1}(x)=\zeta_1$ and $S_b^{I_1}=S_\sigma^{I_1}=0$, so Lemma \ref{lem:app-linear-estimate} gives $\sup\limits_{s\leq t\leq T}\E[|J_{s,t}^{I_1}(x)|^q]\leq C|\zeta_1|^q\leq C$, proving \eqref{eq:app-variation-moments} with $\rho=0$. For the induction step, fix $2\leq j\leq K$ and assume \eqref{eq:app-variation-moments} holds at orders $1,\cdots,j-1$. For $c\in\{b,\sigma\}$, the process $(S_c^{I_j}(s,x;t))_{s\leq t\leq T}$ is progressively measurable by \eqref{eq:app-partition-source}, and its $q$th moment satisfies
    \begin{equation*}
        \E[|S_c^{I_j}(s,x;t)|^q]\leq|\Pi_j^*|^{q-1}\sum_{\pi\in\Pi_j^*}\E\Bigl[|D_x^{|\pi|}c(t,X_t^{s,x})|^q\prod_{B\in\pi}|J_{s,t}^{B}(x)|^q\Bigr].
    \end{equation*}
    Taking the $m_a$ in \eqref{eq:app-holder-exponents} to be the block sizes of $\pi$ gives the H\"older exponents $\frac{q_0}{q}$ for $|D_x^{|\pi|}c|^q$ and $\frac{q_{|B|}}{q}$ for each $|J^B|^q$. Since $|B|<j$ for $\pi\in\Pi_j^*$, H\"older's inequality, the induction hypothesis, \eqref{eq:app-sde-growth}, and \eqref{eq:app-state-moments} yield
    \begin{align*}
        &~\Bigl(\E\Bigl[|D_x^{|\pi|}c(t,X_t^{s,x})|^q\prod_{B\in\pi}|J_{s,t}^{B}(x)|^q\Bigr]\Bigr)^{\frac{1}{q}}
        \\\leq&~\bigl(\E[|D_x^{|\pi|}c(t,X_t^{s,x})|^{q_0}]\bigr)^{\frac{1}{q_0}}\prod_{B\in\pi}\bigl(\E[|J_{s,t}^{B}(x)|^{q_{|B|}}]\bigr)^{\frac{1}{q_{|B|}}}\leq C(1+|x|^\rho).
    \end{align*}
    Summing over $\pi\in\Pi_j^*$ and over $c\in\{b,\sigma\}$ gives, uniformly in $t\in[s,T]$,
    \begin{equation}\label{eq:app-source-moments}
        \E[|S_b^{I_j}(s,x;t)|^q+|S_\sigma^{I_j}(s,x;t)|^q]\leq C(1+|x|^{q\rho}).
    \end{equation}
    Estimate \eqref{eq:app-source-moments} gives $\int_s^T\E[|S_b^{I_j}(s,x;t)|^q+|S_\sigma^{I_j}(s,x;t)|^q]\,\mathrm{d}t<\infty$, so Lemma \ref{lem:app-linear-estimate} with $J_{s,s}^{I_j}(x)=0$ gives \eqref{eq:app-variation-moments}.

    We prove \eqref{eq:app-quotient-moments} by induction on $j$. For fixed $(s,x)$, write $X_t:=X_t^{s,x}$, $X_t^\varepsilon:=X_t^{s,x+\varepsilon\zeta_j}$, $J_t^B:=J_{s,t}^B(x)$, $J_t^{B,\varepsilon}:=J_{s,t}^B(x+\varepsilon\zeta_j)$, and $S_{c,t}^{I_m}:=S_c^{I_m}(s,x;t)$ for $1\leq m\leq K$. Taking the difference quotient in $x$, set $Z_t:=\Delta_\varepsilon^{\zeta_j}J_t^{I_{j-1}}=\frac{J_t^{I_{j-1},\varepsilon}-J_t^{I_{j-1}}}{\varepsilon}$. For $c\in\{b,\sigma\}$, this gives
    \begin{equation*}
        \Delta_\varepsilon^{\zeta_j}\bigl(D_xc(t,X_t)J_t^{I_{j-1}}\bigr)=D_xc(t,X_t^\varepsilon)Z_t+\Delta_\varepsilon^{\zeta_j}\bigl(D_xc(t,X_t)\bigr)J_t^{I_{j-1}}.
    \end{equation*}
    Subtracting \eqref{eq:app-general-variation} for $J^{I_{j-1}}$ at $x$ from the equation at $x+\varepsilon\zeta_j$ and dividing by $\varepsilon$ gives
    \begin{gather*}
        \mathrm{d}Z_t=\bigl(D_xb(t,X_t^\varepsilon)Z_t+\alpha_t\bigr)\,\mathrm{d}t+\bigl(D_x\sigma(t,X_t^\varepsilon)Z_t+\beta_t\bigr)\,\mathrm{d}W_t,
        \\\alpha_t=\Delta_\varepsilon^{\zeta_j}\bigl(D_xb(t,X_t)\bigr)J_t^{I_{j-1}}+\Delta_\varepsilon^{\zeta_j}S_{b,t}^{I_{j-1}},
        \quad \beta_t=\Delta_\varepsilon^{\zeta_j}\bigl(D_x\sigma(t,X_t)\bigr)J_t^{I_{j-1}}+\Delta_\varepsilon^{\zeta_j}S_{\sigma,t}^{I_{j-1}}.
    \end{gather*}
    Since the initial values of $J^{I_{j-1}}$ are independent of $x$, $Z_s=\frac{J_s^{I_{j-1},\varepsilon}-J_s^{I_{j-1}}}{\varepsilon}=0$. For the product in $\alpha_t$ and $\beta_t$, the mean value formula gives
    \begin{equation*}
        \Delta_\varepsilon^{\zeta_j}\bigl(D_xc(t,X_t)\bigr)J_t^{I_{j-1}}=\int_0^1D_x^2c\bigl(t,(1-r)X_t+rX_t^\varepsilon\bigr)\bigl(\Delta_\varepsilon^{\zeta_j}X_t,J_t^{I_{j-1}}\bigr)\,\mathrm{d}r.
    \end{equation*}
    The two variational factors have orders $1$ and $j-1$. Applying Minkowski's inequality to the integral and H\"older's inequality with these orders in \eqref{eq:app-holder-exponents} gives
    \begin{align*}
        &~\bigl(\E\bigl[\bigl|\Delta_\varepsilon^{\zeta_j}\bigl(D_xc(t,X_t)\bigr)J_t^{I_{j-1}}\bigr|^q\bigr]\bigr)^{\frac{1}{q}}
        \\\leq&~\int_0^1\Bigl(\E\Bigl[\bigl|D_x^2c\bigl(t,(1-r)X_t+rX_t^\varepsilon\bigr)\bigr|^q
        \bigl|\Delta_\varepsilon^{\zeta_j}X_t\bigr|^q\bigl|J_t^{I_{j-1}}\bigr|^q\Bigr]\Bigr)^{\frac{1}{q}}\,\mathrm{d}r
        \\\leq&~\int_0^1\bigl(\E\bigl[\bigl|D_x^2c\bigl(t,(1-r)X_t+rX_t^\varepsilon\bigr)\bigr|^{q_0}\bigr]\bigr)^{\frac{1}{q_0}}
        \bigl(\E[|\Delta_\varepsilon^{\zeta_j}X_t|^{q_1}]\bigr)^{\frac{1}{q_1}}
        \bigl(\E[|J_t^{I_{j-1}}|^{q_{j-1}}]\bigr)^{\frac{1}{q_{j-1}}}\,\mathrm{d}r.
    \end{align*}
    By \eqref{eq:app-sde-growth}, \eqref{eq:app-state-moments}, \eqref{eq:app-first-quotient-bound}, \eqref{eq:app-variation-moments}, and $|x+\varepsilon\zeta_j|\leq|x|+1$, the last integral is bounded by $\int_0^1C(1+|x|^\rho)\,\mathrm{d}r=C(1+|x|^\rho)$. Hence
    \begin{equation}\label{eq:app-quotient-coefficient-moments}
        \E\bigl[\bigl|\Delta_\varepsilon^{\zeta_j}\bigl(D_xc(t,X_t)\bigr)J_t^{I_{j-1}}\bigr|^q\bigr]\leq C(1+|x|^{q\rho}).
    \end{equation}
    For $j=2$, $\Delta_\varepsilon^{\zeta_2}S_{c,t}^{I_1}=0$. For $j\geq3$, assume \eqref{eq:app-quotient-moments} through order $j-1$. For the term of $S_{c,t}^{I_{j-1}}$ indexed by $\pi=\{B_1,\cdots,B_{|\pi|}\}\in\Pi_{j-1}^*$ in \eqref{eq:app-partition-source}, the mean value formula and multilinearity give
    \begin{align}
        &~\Delta_\varepsilon^{\zeta_j}\Bigl(D_x^{|\pi|}c(t,X_t)\bigl(J_t^B:B\in\pi\bigr)\Bigr)\notag
        \\=&~\int_0^1 D_x^{|\pi|+1}c\bigl(t,(1-\theta)X_t+\theta X_t^\varepsilon\bigr)
        \bigl(\Delta_\varepsilon^{\zeta_j}X_t,J_t^{B_1},\cdots,J_t^{B_{|\pi|}}\bigr)\,\mathrm{d}\theta\notag
        \\&~+\sum_{r=1}^{|\pi|}D_x^{|\pi|}c(t,X_t^\varepsilon)
        \bigl(J_t^{B_1,\varepsilon},\cdots,J_t^{B_{r-1},\varepsilon},\Delta_\varepsilon^{\zeta_j}J_t^{B_r},J_t^{B_{r+1}},\cdots,J_t^{B_{|\pi|}}\bigr).\label{eq:app-source-telescope}
    \end{align}
    In the integral, $1+\sum_i|B_i|=j$ and $|\pi|+1\leq j\leq K$. In summand $r$, $(|B_r|+1)+\sum_{i\ne r}|B_i|=j$. Since $2\leq|B_r|+1\leq j-1$ and $2<q_{|B_r|+1}<\frac{p_0}{|B_r|+1}$, the induction hypothesis applies to $\Delta_\varepsilon^{\zeta_j}J_t^{B_r}$. With the exponents in \eqref{eq:app-holder-exponents}, Minkowski's inequality for the integral and H\"older's inequality for the products bound the $L^q$ norm of each term by $C(1+|x|^\rho)$. In particular,
    \begin{equation*}
        \E\Bigl[|D_x^{|\pi|}c(t,X_t^\varepsilon)|^q|\Delta_\varepsilon^{\zeta_j}J_t^{B_r}|^q\prod_{i<r}|J_t^{B_i,\varepsilon}|^q\prod_{i>r}|J_t^{B_i}|^q\Bigr]\leq C(1+|x|^{q\rho}).
    \end{equation*}
    We sum the bounds for the integral and the $|\pi|$ summands in \eqref{eq:app-source-telescope} over $\pi\in\Pi_{j-1}^*$ and apply \eqref{eq:app-quotient-coefficient-moments} for $c\in\{b,\sigma\}$ to obtain $\sup\limits_{s\leq t\leq T}\E[|\alpha_t|^q+|\beta_t|^q]\leq C(1+|x|^{q\rho})$. Lemma \ref{lem:app-linear-estimate} with $Z_s=0$ now proves \eqref{eq:app-quotient-moments}.

    For joint continuity, write $X_t^n:=X_t^{s_n,x_n}$, $J_t^{B,n}:=J_{s_n,t}^B(x_n)$, and $S_{c,t}^{I_j,n}:=S_c^{I_j}(s_n,x_n;t)$ on $[s_n,T]$. We compare the processes on $[r_n,T]$. The initial values $X_{r_n}^n$ and $X_{r_n}$ are $\F_{r_n}$-measurable and square integrable by \eqref{eq:app-state-moments}. Applying \eqref{eq:app-random-start-stability} and \eqref{eq:app-state-increments}, with $\sup\limits_{n\in\N}|x_n|<\infty$, gives
    \begin{align*}
        \sup_{r_n\leq t\leq T}\E[|X_t^n-X_t|^2]\leq&~C\E[|X_{r_n}^n-X_{r_n}|^2]
        \leq C|x_n-x|^2+C\E[|X_{r_n}^n-x_n|^2]+C\E[|X_{r_n}-x|^2]
        \\\leq&~C(|x_n-x|^2+|s_n-s|).
    \end{align*}
    Since $\lim\limits_{n\to\infty}(|x_n-x|^2+|s_n-s|)=0$, this proves \eqref{eq:app-state-continuity}.

    We prove \eqref{eq:app-variation-continuity} by induction on $j$ for each choice of $\zeta_1,\cdots,\zeta_j\in\R^d$. Set $Z_t:=J_t^{I_j,n}-J_t^{I_j}$, $t\in[r_n,T]$. Subtracting the equations \eqref{eq:app-general-variation} at $(s_n,x_n)$ and $(s,x)$ gives
    \begin{align*}
        \mathrm{d}Z_t=&~\bigl(D_xb(t,X_t)Z_t+\alpha_t\bigr)\,\mathrm{d}t+\bigl(D_x\sigma(t,X_t)Z_t+\beta_t\bigr)\,\mathrm{d}W_t,
        \\\alpha_t=&~\bigl(D_xb(t,X_t^n)-D_xb(t,X_t)\bigr)J_t^{I_j,n}+S_{b,t}^{I_j,n}-S_{b,t}^{I_j},
        \\*\beta_t=&~\bigl(D_x\sigma(t,X_t^n)-D_x\sigma(t,X_t)\bigr)J_t^{I_j,n}+S_{\sigma,t}^{I_j,n}-S_{\sigma,t}^{I_j}.
    \end{align*}
    For $2\leq q<\frac{p_0}{j}$, \eqref{eq:app-holder-exponents} gives the conjugate exponents $\frac{q_0}{q}$ and $\frac{q_j}{q}$ for the $q$th powers of the coefficient difference and $J_t^{I_j,n}$, respectively. H\"older's inequality and \eqref{eq:app-sde-growth}, \eqref{eq:app-state-moments}, and \eqref{eq:app-variation-moments} yield, for $c\in\{b,\sigma\}$, uniformly in $n\in\N$ and $t\in[r_n,T]$,
    \begin{align}
        \E\bigl[\bigl|\bigl(D_xc(t,X_t^n)-D_xc(t,X_t)\bigr)J_t^{I_j,n}\bigr|^q\bigr]
        \leq&~\bigl(\E[|D_xc(t,X_t^n)-D_xc(t,X_t)|^{q_0}]\bigr)^{\frac{q}{q_0}}
        \bigl(\E[|J_t^{I_j,n}|^{q_j}]\bigr)^{\frac{q}{q_j}}\notag
        \\\leq&~C(1+|x_n|^\ell+|x|^\ell)^q(1+|x_n|^\rho)^q\leq C.\label{eq:app-coefficient-product-moments}
    \end{align}
    For $j=1$, $S_{c,t}^{I_1,n}=S_{c,t}^{I_1}=0$. For $j\geq2$, \eqref{eq:app-source-moments} gives a uniform $L^q$-bound for $S_{c,t}^{I_j,n}-S_{c,t}^{I_j}$. Thus $\int_{r_n}^T\E[|\alpha_t|^2+|\beta_t|^2]\,\mathrm{d}t<\infty$.
    For $c\in\{b,\sigma\}$, the second moments of $D_xc(t,X_t^n)J_t^{I_j,n}+S_{c,t}^{I_j,n}$ are bounded uniformly in $n\in\N$ and $s_n\leq t\leq T$, and the same bound holds at $(s,x)$ for $s\leq t\leq T$, by H\"older's inequality with $q=2$ in \eqref{eq:app-holder-exponents}, \eqref{eq:app-sde-growth}, \eqref{eq:app-state-moments}, \eqref{eq:app-variation-moments}, and \eqref{eq:app-source-moments}. Since $J_{s_n}^{I_j,n}=J_s^{I_j}$, Jensen's inequality and It\^o's isometry give
    \begin{align*}
        \E[|Z_{r_n}|^2]=&~\E\bigl[\bigl|\bigl(J_{r_n}^{I_j,n}-J_{s_n}^{I_j,n}\bigr)-\bigl(J_{r_n}^{I_j}-J_s^{I_j}\bigr)\bigr|^2\bigr]
        \\\leq&~2\E[|J_{r_n}^{I_j,n}-J_{s_n}^{I_j,n}|^2]+2\E[|J_{r_n}^{I_j}-J_s^{I_j}|^2]\leq C|s_n-s|.
    \end{align*}
    Since $\lim\limits_{n\to\infty}|s_n-s|=0$, the estimate gives $\lim\limits_{n\to\infty}\E[|Z_{r_n}|^2]=0$.

    For $R\geq1$ and $\delta>0$, uniform continuity on $[0,T]\times\{y:|y|\leq R\}$ gives $\eta=\eta(R,\delta)>0$ such that, whenever $|y|,|z|\leq R$ and $|y-z|\leq\eta$, $|D_x^kc(t,y)-D_x^kc(t,z)|\leq\delta$ for $0\leq k\leq K$. The union bound, Markov's inequality, \eqref{eq:app-state-moments}, and \eqref{eq:app-state-continuity} give
    \begin{align}
        &~\limsup_{n\to\infty}\sup_{r_n\leq t\leq T}\P\bigl(|D_x^kc(t,X_t^n)-D_x^kc(t,X_t)|>\delta\bigr)\notag
        \\\leq&~\limsup_{n\to\infty}\sup_{r_n\leq t\leq T}\Bigl(\P(|X_t^n|>R)+\P(|X_t|>R)+\P(|X_t^n-X_t|>\eta)\Bigr)\notag
        \\\leq&~\frac{C}{R^2}+\frac{1}{\eta^2}\lim_{n\to\infty}\sup_{r_n\leq t\leq T}\E[|X_t^n-X_t|^2]=\frac{C}{R^2}.\label{eq:app-coefficient-continuity}
    \end{align}
    Letting $R$ tend to infinity gives convergence in probability uniformly for $t\in[r_n,T]$.
    To apply \eqref{eq:app-multilinear-convergence}, extend both operators and all their vector arguments by zero on $[0,r_n)$. For the product in \eqref{eq:app-coefficient-product-moments}, take $m=1$ with $D_xc(t,X_t^n)$ and $D_xc(t,X_t)$ acting on the same vector $J_t^{I_j,n}$. For $j=1$, $S_{c,t}^{I_1,n}=S_{c,t}^{I_1}=0$. For each $\pi=\{B_1,\cdots,B_{|\pi|}\}\in\Pi_j^*$ in \eqref{eq:app-partition-source}, take $m=|\pi|$ and compare
    \begin{equation*}
        D_x^{|\pi|}c(t,X_t^n)\bigl(J_t^{B_1,n},\cdots,J_t^{B_{|\pi|},n}\bigr),\quad
        D_x^{|\pi|}c(t,X_t)\bigl(J_t^{B_1},\cdots,J_t^{B_{|\pi|}}\bigr).
    \end{equation*}
    In both cases the operator difference converges to zero uniformly in probability by \eqref{eq:app-coefficient-continuity} with $k=m$. For each $B\in\pi$, we have $|B|<j$, so the induction hypothesis \eqref{eq:app-variation-continuity} and Markov's inequality give the same convergence for $J_t^{B,n}-J_t^{B}$. The first moments of all inputs are uniformly bounded by \eqref{eq:app-sde-growth}, \eqref{eq:app-state-moments}, and \eqref{eq:app-variation-moments}. Summing over the finitely many partitions gives, for every $\delta>0$,
    \begin{equation*}
        \lim\limits_{n\to\infty}\sup_{r_n\leq t\leq T}\P\Bigl(
        \bigl|\bigl(D_xc(t,X_t^n)-D_xc(t,X_t)\bigr)J_t^{I_j,n}\bigr|
        +\bigl|S_{c,t}^{I_j,n}-S_{c,t}^{I_j}\bigr|>\delta\Bigr)=0.
    \end{equation*}
    Choose $2<q_*<\frac{p_0}{K}$. By \eqref{eq:app-source-moments} and $\sup\limits_{n\in\N}|x_n|<\infty$,
    \begin{equation*}
        \sup\limits_{n\in\N}\sup_{r_n\leq t\leq T}\E[|S_{c,t}^{I_j,n}-S_{c,t}^{I_j}|^{q_*}]
        \leq 2^{q_*-1}\sup\limits_{n\in\N}\sup_{r_n\leq t\leq T}\Bigl(\E[|S_{c,t}^{I_j,n}|^{q_*}]+\E[|S_{c,t}^{I_j}|^{q_*}]\Bigr)\leq C.
    \end{equation*}
    Lemma \ref{lem:app-truncation}\textup{(i)} applied to each zero-extended difference with $p=q_*$ and $q=2$ gives uniform $L^2$ convergence by this moment bound and \eqref{eq:app-coefficient-product-moments}. Applying $|u+v|^2\leq2|u|^2+2|v|^2$ to $\alpha_t$ and $\beta_t$ gives
    \begin{align*}
        &~0\leq\limsup\limits_{n\to\infty}\sup_{r_n\leq t\leq T}\E[|\alpha_t|^2+|\beta_t|^2]
        \\\leq&~2\sum_{c\in\{b,\sigma\}}\lim\limits_{n\to\infty}\sup_{r_n\leq t\leq T}\Bigl(\E[|S_{c,t}^{I_j,n}-S_{c,t}^{I_j}|^2]
        +\E\bigl[\bigl|\bigl(D_xc(t,X_t^n)-D_xc(t,X_t)\bigr)J_t^{I_j,n}\bigr|^2\bigr]\Bigr)=0.
    \end{align*}
    Integrating over $[r_n,T]$ gives the first bound below since $0\leq T-r_n\leq T$. Applying \eqref{eq:app-linear-estimate} with the estimate for $\E[|Z_{r_n}|^2]$ then proves \eqref{eq:app-variation-continuity}.
    \begin{gather*}
        \begin{aligned}
            0\leq\limsup\limits_{n\to\infty}\int_{r_n}^T\E[|\alpha_t|^2+|\beta_t|^2]\,\mathrm{d}t
            \leq&~\lim\limits_{n\to\infty}\int_{r_n}^T\sup_{r_n\leq u\leq T}\E[|\alpha_u|^2+|\beta_u|^2]\,\mathrm{d}t
            \\=&~\lim\limits_{n\to\infty}(T-r_n)\sup_{r_n\leq u\leq T}\E[|\alpha_u|^2+|\beta_u|^2]=0.
        \end{aligned}
        \\0\leq\limsup_{n\to\infty}\sup_{r_n\leq t\leq T}\E[|Z_t|^2]\leq C\lim_{n\to\infty}\Bigl(\E[|Z_{r_n}|^2]+\int_{r_n}^T\E[|\alpha_t|^2+|\beta_t|^2]\,\mathrm{d}t\Bigr)=0.\qedhere
    \end{gather*}
\end{proof}

\begin{theorem}\label{thm:app-kolmogorov}
    Suppose that Assumption \ref{ass:app-coefficients} holds. Let $\psi\in C_{\mathrm{pol}}^K(\R^d;\R)$, define $w(s,x):=\E[\psi(X_T^{s,x})]$, and set $D_x^0w:=w$. Then there exist $C>0$ and $\gamma\geq0$ such that
    \begin{equation}\label{eq:app-kolmogorov-growth}
        |D_x^kw(s,x)|\leq C(1+|x|^\gamma),\quad 0 \leq k \leq K, s \in [0,T], x \in \R^{d}.
    \end{equation}
    Each $D_x^kw$ in \eqref{eq:app-kolmogorov-growth} is jointly continuous in $(s,x)$. For $1\leq k\leq K$ and arbitrary $\zeta_1,\cdots,\zeta_k\in\R^d$,
    \begin{equation}\label{eq:app-kolmogorov-partitions}
        D_x^kw(s,x)(\zeta_1,\cdots,\zeta_k)=\E\Bigl[\sum\limits_{\pi\in\Pi_k}D_x^{|\pi|}\psi(X_T^{s,x})\bigl(J_{s,T}^{B}(x):B\in\pi\bigr)\Bigr].
    \end{equation}
    Moreover, if $K\geq2$, then $w$ is a classical solution of
    \begin{equation}\label{eq:app-kolmogorov-pde}
        \partial_sw(s,x)+\mathcal{L}_sw(s,x)=0,\quad 0 \leq s < T,\quad w(T,x)=\psi(x),\quad x \in \R^d.
    \end{equation}
    For $0\leq k\leq K-2$, the mixed derivative $\partial_sD_x^kw$ is jointly continuous on $[0,T)\times\R^d$, with
    \begin{align}
        |\partial_sD_x^kw(s,x)|\leq&~C(1+|x|^\gamma),\label{eq:app-kolmogorov-mixed}
        \\|D_x^kw(s,x)-D_x^kw(t,x)|\leq&~C(1+|x|^\gamma)|s-t|,\quad s, t \in [0,T].\label{eq:app-kolmogorov-time}
    \end{align}
    The time derivative at $s=0$ is a right derivative.
\end{theorem}

\begin{proof}
    We prove \eqref{eq:app-kolmogorov-partitions} by induction on $k$ for $1\leq k\leq K$, first taking $|\zeta_i|\leq1$ for $1\leq i\leq k$. For $\pi\in\Pi_k$, set $F_\pi(s,x):=D_x^{|\pi|}\psi(X_T^{s,x})\bigl(J_{s,T}^{B}(x):B\in\pi\bigr)$. Specialize \eqref{eq:app-holder-exponents} to $j=k$ and $q=2$ by taking
    \begin{equation*}
        2 < q_k < \frac{p_0}{k},\quad q_i=\frac{k}{i}q_k\quad (1 \leq i < k),\quad \frac{1}{q_0}=\frac{1}{2}-\frac{1}{q_k}.
    \end{equation*}
    Apply the Cauchy--Schwarz inequality to the finite sum over $\Pi_k$ and H\"older's inequality to each product with exponents $\frac{q_0}{2}$ for $|D_x^{|\pi|}\psi|^2$ and $\frac{q_{|B|}}{2}$ for $|J^B|^2$. Polynomial growth of $D_x^{|\pi|}\psi$ and the moment bounds \eqref{eq:app-state-moments} and \eqref{eq:app-variation-moments} give
    \begin{align}
        \E\Bigl[\Bigl|\sum_{\pi\in\Pi_k}F_\pi(s,x)\Bigr|^2\Bigr]
        \leq&~|\Pi_k|\sum_{\pi\in\Pi_k}\E[|F_\pi(s,x)|^2]\notag
        \\\leq&~|\Pi_k|\sum_{\pi\in\Pi_k}\E\Bigl[|D_x^{|\pi|}\psi(X_T^{s,x})|^2\prod_{B\in\pi}|J_{s,T}^{B}(x)|^2\Bigr]
        \leq C(1+|x|^\rho).\label{eq:app-observable-moment}
    \end{align}
    Thus $F_\pi(s,x)\in L^2\subset L^1$ for each $\pi\in\Pi_k$. We use Lemma \ref{lem:app-truncation}\textup{(i)} with $p=2$ and $q=1$, treating each terminal random variable as constant in $t$ on $[0,T]$. At first order,
    \begin{equation}
        \bigl|\Delta_\varepsilon^{\zeta_1}w(s,x)-\E[D_x\psi(X_T^{s,x})J_{s,T}^{I_1}(x)]\bigr|\leq\E\bigl[|\Delta_\varepsilon^{\zeta_1}\bigl(\psi(X_T^{s,x})\bigr)-D_x\psi(X_T^{s,x})J_{s,T}^{I_1}(x)|\bigr].\label{eq:app-observable-first-reduction}
    \end{equation}
    For $k\geq2$, assume \eqref{eq:app-kolmogorov-partitions} at order $k-1$. For fixed $(s,x)$, write $F_\pi$ for $F_\pi(s,x)$. Taking the difference quotient in $x$ along $\zeta_k$ and moving the absolute value inside the expectation gives
    \begin{equation}\label{eq:app-observable-higher-reduction}
        \Bigl|\Delta_\varepsilon^{\zeta_k}D_x^{k-1}w(s,x)(\zeta_1,\cdots,\zeta_{k-1})-\E\Bigl[\sum_{\pi\in\Pi_k}F_\pi\Bigr]\Bigr|
        \leq\E\Bigl[\Bigl|\sum_{\pi\in\Pi_{k-1}}\Delta_\varepsilon^{\zeta_k}F_\pi-\sum_{\pi\in\Pi_k}F_\pi\Bigr|\Bigr].
    \end{equation}
    Applying the mean value formula to $\psi$ in \eqref{eq:app-observable-first-reduction} gives
    \begin{equation*}
        \Delta_\varepsilon^{\zeta_1}\bigl(\psi(X_T^{s,x})\bigr)=\left(\int_0^1D_x\psi\bigl((1-r)X_T^{s,x}+rX_T^{s,x+\varepsilon\zeta_1}\bigr)\,\mathrm{d}r\right)\Delta_\varepsilon^{\zeta_1}X_T^{s,x}.
    \end{equation*}
    Lemma \ref{lem:app-krylov} and continuity of $D_x\psi$ imply that $\Delta_\varepsilon^{\zeta_1}(\psi(X_T^{s,x}))$ converges in probability to $D_x\psi(X_T^{s,x})J_{s,T}^{I_1}(x)$ as $\varepsilon$ tends to zero. For $k\geq2$ and $\pi=\{B_1,\cdots,B_{|\pi|}\}\in\Pi_{k-1}$, expand $\Delta_\varepsilon^{\zeta_k}F_\pi(s,x)$ as in \eqref{eq:app-source-telescope} by applying the mean value formula to $D_x^{|\pi|}\psi$ and changing the arguments $J_{s,T}^{B_i}(x)$ one at a time.
    Fix $\delta>0$ and a sequence $\{\varepsilon_n\}_{n\in\N}$ with $\varepsilon_n\ne0$ and $\lim\limits_{n\to\infty}\varepsilon_n=0$. In the following limits, write $X:=X_T^{s,x}$, $X^n:=X_T^{s,x+\varepsilon_n\zeta_k}$, $J^B:=J_{s,T}^B(x)$, and $J^{B,n}:=J_{s,T}^B(x+\varepsilon_n\zeta_k)$. Difference quotients act on the initial value $x$. For $1\leq r\leq|\pi|$, Lemma \ref{lem:app-krylov} gives
    \begin{gather*}
        \lim_{n\to\infty}\P\bigl(|\Delta_{\varepsilon_n}^{\zeta_k}X-J^{\{k\}}|>\delta\bigr)=0,\quad
        \lim_{n\to\infty}\P\bigl(|\Delta_{\varepsilon_n}^{\zeta_k}J^{B_r}-J^{B_r\cup\{k\}}|>\delta\bigr)=0,
        \\\lim_{n\to\infty}\P\Bigl(|X^n-X|+\max_{1\leq i\leq|\pi|}|J^{B_i,n}-J^{B_i}|>\delta\Bigr)=0.
    \end{gather*}
    Every point on the segment from $X$ to $X^n$ lies within $|X^n-X|$ of $X$. The integral in the expansion of $\Delta_{\varepsilon_n}^{\zeta_k}F_\pi$ adds the singleton $\{k\}$, and summand $r$ adjoins $k$ to $B_r$. Denote the resulting partitions by
    \begin{equation*}
        \pi_0:=\pi\cup\{\{k\}\},\quad
        \pi_r:=(\pi\setminus\{B_r\})\cup\{B_r\cup\{k\}\},\quad 1 \leq r \leq |\pi|.
    \end{equation*}
    By the preceding limits and continuity of $D_x^{|\pi|+1}\psi$ and $D_x^{|\pi|}\psi$, the integrand converges in probability to $F_{\pi_0}$ in the supremum norm over $\theta\in[0,1]$, and summand $r$ converges in probability to $F_{\pi_r}$. Hence
    \begin{equation*}
        \lim_{n\to\infty}\P\Bigl(\Bigl|\Delta_{\varepsilon_n}^{\zeta_k}F_\pi-\sum_{r=0}^{|\pi|}F_{\pi_r}\Bigr|>\delta\Bigr)=0.
    \end{equation*}
    Each partition in $\Pi_k$ arises from a unique $\pi\in\Pi_{k-1}$, recovered by removing $k$ from its block and discarding the block if it becomes empty. Thus $\Pi_k=\mathop{\dot{\bigcup}}\limits_{\pi\in\Pi_{k-1}}\{\pi_0,\cdots,\pi_{|\pi|}\}$, and summing over $\pi\in\Pi_{k-1}$ gives
    \begin{equation*}
        \lim_{n\to\infty}\P\Bigl(\Bigl|\sum_{\pi\in\Pi_{k-1}}\Delta_{\varepsilon_n}^{\zeta_k}F_\pi-\sum_{\pi\in\Pi_k}F_\pi\Bigr|>\delta\Bigr)=0.
    \end{equation*}

    The first-order difference quotient has one variational factor of order $1$. For $k\geq2$ and $\pi\in\Pi_{k-1}$, the variational orders in the expansion of $\Delta_\varepsilon^{\zeta_k}F_\pi(s,x)$ sum to $1+\sum_i|B_i|=k$ in the integral and to $(|B_r|+1)+\sum_{i\ne r}|B_i|=k$ in summand $r$. Minkowski's and H\"older's inequalities with $j=k$ and $q=2$ in \eqref{eq:app-holder-exponents}, together with \eqref{eq:app-state-moments}, \eqref{eq:app-first-quotient-bound}, \eqref{eq:app-variation-moments}, and \eqref{eq:app-quotient-moments}, give, uniformly for $0<|\varepsilon|\leq1$,
    \begin{gather*}
        \E\bigl[|\Delta_\varepsilon^{\zeta_1}\bigl(\psi(X_T^{s,x})\bigr)|^2\bigr]\leq C(1+|x|^\rho),
        \\\E\Bigl[\Bigl|\Delta_\varepsilon^{\zeta_k}\Bigl(\sum_{\pi\in\Pi_{k-1}}F_\pi(s,x)\Bigr)\Bigr|^2\Bigr]\leq C(1+|x|^\rho),\quad 2 \leq k \leq K,
    \end{gather*}
    where $C,\rho$ are independent of $s,x,\varepsilon$ and the directions. Combining these difference quotient estimates with \eqref{eq:app-observable-moment} at orders $1$ and $k$, respectively, and applying $|a-b|^2\leq2|a|^2+2|b|^2$, we obtain
    \begin{gather*}
        \sup_{0<|\varepsilon|\leq1}\E\Bigl[\Bigl|\Delta_\varepsilon^{\zeta_1}\bigl(\psi(X_T^{s,x})\bigr)-D_x\psi(X_T^{s,x})J_{s,T}^{I_1}(x)\Bigr|^2\Bigr]\leq C(1+|x|^\rho),
        \\\sup_{0<|\varepsilon|\leq1}\E\Bigl[\Bigl|\sum_{\pi\in\Pi_{k-1}}\Delta_\varepsilon^{\zeta_k}F_\pi(s,x)-\sum_{\pi\in\Pi_k}F_\pi(s,x)\Bigr|^2\Bigr]\leq C(1+|x|^\rho),\quad 2 \leq k \leq K.
    \end{gather*}
    For fixed $(s,x)$ and directions, the convergence in probability proved above and Lemma \ref{lem:app-truncation}\textup{(i)} imply that the right-hand sides of \eqref{eq:app-observable-first-reduction} and \eqref{eq:app-observable-higher-reduction} tend to zero as $\varepsilon$ tends to zero. This proves \eqref{eq:app-kolmogorov-partitions} by induction.

    For joint continuity, let $\{(s_n,x_n)\}_{n\in\N}$ be a sequence converging to $(s,x)$. For $k\geq1$, Proposition \ref{prop:app-variational-estimates}(ii) and the continuous mapping theorem imply that $F_\pi(s_n,x_n)$ converges in probability to $F_\pi(s,x)$. Since $\sup\limits_{n\in\N}|x_n|<\infty$, applying $|a-b|^2\leq2|a|^2+2|b|^2$ and the bound for each summand in \eqref{eq:app-observable-moment} gives $\sup\limits_{n\in\N}\E[|F_\pi(s_n,x_n)-F_\pi(s,x)|^2]<\infty$ for every $\pi\in\Pi_k$. Lemma \ref{lem:app-truncation}\textup{(i)} and \eqref{eq:app-kolmogorov-partitions} therefore yield
    \begin{equation*}
        \lim\limits_{n\to\infty}|D_x^kw(s_n,x_n)(\zeta_1,\cdots,\zeta_k)-D_x^kw(s,x)(\zeta_1,\cdots,\zeta_k)|\leq\sum_{\pi\in\Pi_k}\lim\limits_{n\to\infty}\E[|F_\pi(s_n,x_n)-F_\pi(s,x)|]=0.
    \end{equation*}
    For $k=0$, \eqref{eq:app-state-continuity} and continuity of $\psi$ imply that $\psi(X_T^{s_n,x_n})$ converges in probability to $\psi(X_T^{s,x})$. Polynomial growth of $\psi$ and \eqref{eq:app-state-moments} likewise give $\sup\limits_{n\in\N}\E[|\psi(X_T^{s_n,x_n})-\psi(X_T^{s,x})|^2]<\infty$, so Lemma \ref{lem:app-truncation}\textup{(i)} yields
    \begin{equation*}
        \lim\limits_{n\to\infty}|w(s_n,x_n)-w(s,x)|\leq\lim\limits_{n\to\infty}\E[|\psi(X_T^{s_n,x_n})-\psi(X_T^{s,x})|]=0.
    \end{equation*}
    Choosing standard basis directions gives $w(s,\cdot)\in C^K(\R^d;\R)$ and joint continuity of its derivatives in operator norm. Induction on $|B|$ using \eqref{eq:app-partition-source}--\eqref{eq:app-general-variation} and uniqueness shows that $J^B$ is multilinear in $(\zeta_i)_{i\in B}$, so \eqref{eq:app-kolmogorov-partitions} extends to arbitrary directions. Taking the supremum in \eqref{eq:app-kolmogorov-partitions} over $|\zeta_i|\leq1$ for $1\leq i\leq k$ and using \eqref{eq:app-observable-moment} and the Cauchy--Schwarz inequality gives $|D_x^kw(s,x)|\leq C(1+|x|^{\frac{\rho}{2}})$ for $k\geq1$. Polynomial growth of $\psi$ and \eqref{eq:app-state-moments} cover $k=0$, proving \eqref{eq:app-kolmogorov-growth} with common constants.

    Suppose now that $K\geq2$. For $q\geq\max\{2,2\gamma+4\ell\}$, \eqref{eq:app-sde-growth}, \eqref{eq:app-kolmogorov-growth}, and \eqref{eq:app-state-moments} give, uniformly for $0\leq s\leq r\leq t\leq T$,
    \begin{equation}\label{eq:app-generator-moments}
        \E\Bigl[|\mathcal{L}_rw(t,X_r^{s,x})|^2+|D_xw(t,X_r^{s,x})\sigma(r,X_r^{s,x})|^2\Bigr]\leq C\bigl(1+\E[|X_r^{s,x}|^q]\bigr)\leq C(1+|x|^q).
    \end{equation}
    By \eqref{eq:app-generator-moments}, $\mathcal{L}_rw(t,X_r^{s,x})$ is integrable over $[s,t]\times\Omega$, and the It\^o integral with integrand $D_xw(t,X_r^{s,x})\sigma(r,X_r^{s,x})$ is a square-integrable martingale. Applying It\^o's formula to $w(t,\cdot)\in C^2$ and using the Markov property gives
    \begin{equation}\label{eq:app-time-difference}
        w(t,x)-w(s,x)=w(t,x)-\E[w(t,X_t^{s,x})]=-\int_s^t\E[\mathcal{L}_rw(t,X_r^{s,x})]\,\mathrm{d}r.
    \end{equation}
    Fix $(s,x)$ and sequences $\{s_n\}_{n\in\N}$ and $\{t_n\}_{n\in\N}$ with $\lim\limits_{n\to\infty}s_n=\lim\limits_{n\to\infty}t_n=s$ and $0\leq s_n<t_n\leq T$. For every $\delta>0$, joint continuity of $\mathcal{L}_rw(t,y)$ gives $\eta>0$ such that $|\mathcal{L}_rw(t_n,y)-\mathcal{L}_sw(s,x)|\leq\delta$ for all large $n$, $r\in[s_n,t_n]$, and $|y-x|\leq\eta$. Markov's inequality and \eqref{eq:app-state-increments} give
    \begin{align*}
        &~\limsup_{n\to\infty}\sup_{s_n\leq r\leq t_n}
        \P\bigl(|\mathcal{L}_rw(t_n,X_r^{s_n,x})-\mathcal{L}_sw(s,x)|>\delta\bigr)
        \\\leq&~\limsup_{n\to\infty}\sup_{s_n\leq r\leq t_n}\P(|X_r^{s_n,x}-x|>\eta)
        \leq C\eta^{-2}(1+|x|^{2(\ell\vee1)})\lim_{n\to\infty}(t_n-s_n)=0.
    \end{align*}
    Extend $\mathcal{L}_rw(t_n,X_r^{s_n,x})-\mathcal{L}_sw(s,x)$ by zero on $[0,T]\setminus[s_n,t_n]$. By \eqref{eq:app-generator-moments}, this difference has uniformly bounded second moments. Lemma \ref{lem:app-truncation}\textup{(i)} with $p=2$ and $q=1$ gives uniform $L^1$ convergence on $[0,T]$. Thus \eqref{eq:app-time-difference} yields
    \begin{equation*}
        \limsup_{n\to\infty}\left|\frac{w(t_n,x)-w(s_n,x)}{t_n-s_n}+\mathcal{L}_sw(s,x)\right|
        \leq\lim_{n\to\infty}\sup_{s_n\leq r\leq t_n}\E\bigl[|\mathcal{L}_rw(t_n,X_r^{s_n,x})-\mathcal{L}_sw(s,x)|\bigr]=0.
    \end{equation*}
    For $s<T$, setting $s_n=s$ and taking $t_n>s$ tending to $s$ gives the right derivative. For $s>0$, setting $t_n=s$ and taking $s_n<s$ tending to $s$ gives the left derivative. In each case the derivative equals $-\mathcal{L}_sw(s,x)$. Joint continuity and $w(T,x)=\psi(x)$ prove \eqref{eq:app-kolmogorov-pde}. For $0\leq k\leq K-2$, the spatial derivatives of $b,\sigma$ through order $k$ and of $w$ through order $k+2$ are jointly continuous. Hence $D_x^i(\mathcal{L}_rw)(r,x)$ is jointly continuous and locally bounded for $0\leq i\leq k$. Differentiating the integral form of \eqref{eq:app-kolmogorov-pde} in $x$ gives, for $0\leq s\leq t<T$,
    \begin{equation*}
        D_x^kw(t,x)-D_x^kw(s,x)=-\int_s^tD_x^k(\mathcal{L}_rw)(r,x)\,\mathrm{d}r.
    \end{equation*}
    Applying the product rule to $D_x^k(\mathcal{L}_sw)(s,x)$ gives
    \begin{align*}
        &~|\partial_sD_x^kw(s,x)|=|D_x^k(\mathcal{L}_sw)(s,x)|
        \\\leq&~C\sum_{a=0}^k|D_x^ab(s,x)|\,|D_x^{k-a+1}w(s,x)|+C\sum_{a_1+a_2+a_3=k}|D_x^{a_1}\sigma(s,x)|\,|D_x^{a_2}\sigma(s,x)|\,|D_x^{a_3+2}w(s,x)|
        \\\leq&~C(1+|x|^{\gamma+2\ell}).
    \end{align*}
    Here \eqref{eq:app-sde-growth} bounds each derivative of $b$ or $\sigma$ by $C(1+|x|^\ell)$, and \eqref{eq:app-kolmogorov-growth} bounds each spatial derivative of $w$ by $C(1+|x|^\gamma)$. Thus \eqref{eq:app-kolmogorov-mixed} holds with exponent $\gamma+2\ell$. Enlarging the common exponent $\gamma$ accordingly, we obtain %from the integral formula for $D_x^kw(t,x)-D_x^kw(s,x)$
    \begin{align*}
        |D_x^kw(t,x)-D_x^kw(s,x)|\leq
%        &~\int_s^t|D_x^k(\mathcal{L}_rw)(r,x)|\,\mathrm{d}r
        %\\\leq&~
        \int_s^t C(1+|x|^\gamma)\,\mathrm{d}r=C(t-s)(1+|x|^\gamma).
    \end{align*}
    Continuity of $D_x^kw$ at $T$ and interchange of $s,t$ give \eqref{eq:app-kolmogorov-time} for all $s,t\in[0,T]$. The identity $\partial_sD_x^kw(s,x)=-D_x^k(\mathcal{L}_sw)(s,x)$ gives joint continuity of $\partial_sD_x^kw$ on $[0,T)\times\R^d$.
\end{proof}

\begingroup
\linespread{1.08}\selectfont
\interlinepenalty=10000
\makeatletter
\renewcommand\@openbib@code{\parsep\z@\itemsep\z@\parskip\z@\small}
\makeatother
\bibliographystyle{jcm-local}
\bibliography{refs}

@article {cong2012lyapunov,
    AUTHOR = {Cong, Nguyen Dinh and The, Nguyen Thi},
     TITLE = {Lyapunov spectrum of nonautonomous linear stochastic
              differential algebraic equations of index-1},
   JOURNAL = {Stoch. Dyn.},
  FJOURNAL = {Stochastics and Dynamics},
    VOLUME = {12},
      YEAR = {2012},
    NUMBER = {4},
     PAGES = {1250002, 16},
      ISSN = {0219-4937,1793-6799},
   MRCLASS = {34F05 (34A09 34D08 60H10)},
  MRNUMBER = {2990582},
       DOI = {10.1142/S0219493712500025},
       URL = {https://doi.org/10.1142/S0219493712500025},
}

@article {nguyen2010stochastic,
    AUTHOR = {Nguyen Dinh Cong and Nguyen Thi The},
     TITLE = {Stochastic differential-algebraic equations of index 1},
   JOURNAL = {Vietnam J. Math.},
  FJOURNAL = {Vietnam Journal of Mathematics},
    VOLUME = {38},
      YEAR = {2010},
    NUMBER = {1},
     PAGES = {117--131},
      ISSN = {0866-7179},
   MRCLASS = {34F05 (34A09 60H10 60H99)},
  MRNUMBER = {2683311},
MRREVIEWER = {Hisao\ Watanabe},
}

@book {milstein2004stochastic,
    AUTHOR = {Milstein, G. N. and Tretyakov, M. V.},
     TITLE = {Stochastic numerics for mathematical physics},
    SERIES = {Scientific Computation},
 PUBLISHER = {Springer-Verlag, Berlin},
      YEAR = {2004},
     PAGES = {xx+594},
      ISBN = {3-540-21110-1},
   MRCLASS = {60-02 (35R60 37M15 60H10 60H15 60H35 65C30)},
  MRNUMBER = {2069903},
MRREVIEWER = {Peter\ E.\ Kloeden},
       DOI = {10.1007/978-3-662-10063-9},
       URL = {https://doi.org/10.1007/978-3-662-10063-9},
}

@article {brosse12019tamed,
    AUTHOR = {Brosse, Nicolas and Durmus, Alain and Moulines, \'Eric and
              Sabanis, Sotirios},
     TITLE = {The tamed unadjusted {L}angevin algorithm},
   JOURNAL = {Stochastic Process. Appl.},
  FJOURNAL = {Stochastic Processes and their Applications},
    VOLUME = {129},
      YEAR = {2019},
    NUMBER = {10},
     PAGES = {3638--3663},
      ISSN = {0304-4149,1879-209X},
   MRCLASS = {65C05 (60F05 62L10)},
  MRNUMBER = {3997657},
       DOI = {10.1016/j.spa.2018.10.002},
       URL = {https://doi.org/10.1016/j.spa.2018.10.002},
}

@article {lee2026geometry,
    AUTHOR = {Lee, Sehyeok and Kim, Min Soo},
     TITLE = {Geometry-driven thermodynamic anomaly in overdamped {L}angevin
              dynamics},
   JOURNAL = {Phys. Rev. E},
  FJOURNAL = {Physical Review E},
    VOLUME = {114},
      YEAR = {2026},
    NUMBER = {2},
     PAGES = {Paper No. 024118, 14},
      ISSN = {2470-0045,2470-0053},
   MRCLASS = {82C31},
  MRNUMBER = {5137519},
       DOI = {10.1103/s7bp-ldft},
       URL = {https://doi.org/10.1103/s7bp-ldft},
}

@article {lelievre2012langevin,
    AUTHOR = {Leli\`evre, Tony and Rousset, Mathias and Stoltz, Gabriel},
     TITLE = {Langevin dynamics with constraints and computation of free
              energy differences},
   JOURNAL = {Math. Comp.},
  FJOURNAL = {Mathematics of Computation},
    VOLUME = {81},
      YEAR = {2012},
    NUMBER = {280},
     PAGES = {2071--2125},
      ISSN = {0025-5718,1088-6842},
   MRCLASS = {82C31 (65C30 82C80)},
  MRNUMBER = {2945148},
MRREVIEWER = {Carsten\ Hartmann},
       DOI = {10.1090/S0025-5718-2012-02594-4},
       URL = {https://doi.org/10.1090/S0025-5718-2012-02594-4},
}

@article {MR1658742,
    AUTHOR = {Schein, O. and Denk, G.},
     TITLE = {Numerical solution of stochastic differential-algebraic
              equations with applications to transient noise simulation of
              microelectronic circuits},
   JOURNAL = {J. Comput. Appl. Math.},
  FJOURNAL = {Journal of Computational and Applied Mathematics},
    VOLUME = {100},
      YEAR = {1998},
    NUMBER = {1},
     PAGES = {77--92},
      ISSN = {0377-0427,1879-1778},
   MRCLASS = {65L06 (34A09 34F05 94C05)},
  MRNUMBER = {1658742},
       DOI = {10.1016/S0377-0427(98)00138-1},
       URL = {https://doi.org/10.1016/S0377-0427(98)00138-1},
}

@article {MR2266721,
    AUTHOR = {Alabert, Aureli and Ferrante, Marco},
     TITLE = {Linear stochastic differential-algebraic equations with
              constant coefficients},
   JOURNAL = {Electron. Commun. Probab.},
  FJOURNAL = {Electronic Communications in Probability},
    VOLUME = {11},
      YEAR = {2006},
     PAGES = {316--335},
      ISSN = {1083-589X},
   MRCLASS = {60H10 (34A09 34F05)},
  MRNUMBER = {2266721},
MRREVIEWER = {Daniel\ Ocone},
       DOI = {10.1214/ECP.v11-1236},
       URL = {https://doi.org/10.1214/ECP.v11-1236},
}

@article {winkler2003stochastic,
    AUTHOR = {Winkler, Renate},
     TITLE = {Stochastic differential algebraic equations of index 1 and
              applications in circuit simulation},
   JOURNAL = {J. Comput. Appl. Math.},
  FJOURNAL = {Journal of Computational and Applied Mathematics},
    VOLUME = {157},
      YEAR = {2003},
    NUMBER = {2},
     PAGES = {477--505},
      ISSN = {0377-0427,1879-1778},
   MRCLASS = {60H10 (34A09 34F05 94C05)},
  MRNUMBER = {1998346},
MRREVIEWER = {V.\ Sree Hari Rao},
       DOI = {10.1016/S0377-0427(03)00436-9},
       URL = {https://doi.org/10.1016/S0377-0427(03)00436-9},
}

@misc{ChenChenZhao2025,
  author        = {Chen, Lin and Chen, Ziheng and Zhao, Jing},
  title         = {Strong convergence rates of stochastic theta methods
                   for index 1 stochastic differential algebraic
                   equations under non-globally {Lipschitz} conditions},
  year          = {2025},
  eprint        = {2509.11618},
  howpublished  = {arXiv:2509.11618},
  archivePrefix = {arXiv},
  primaryClass  = {math.NA},
  doi           = {10.48550/arXiv.2509.11618},
  url           = {https://arxiv.org/abs/2509.11618}
}

@misc{TsafackTambuePathwise2025,
  author        = {Tsafack, Guy and Tambue, Antoine},
  title         = {Pathwise convergence of a novel numerical scheme based
                   on semi-implicit method for stochastic
                   differential-algebraic equations with non-global
                   {Lipschitz} coefficients},
  year          = {2025},
  eprint        = {2506.15627},
  howpublished  = {arXiv:2506.15627},
  archivePrefix = {arXiv},
  primaryClass  = {math.NA},
  doi           = {10.48550/arXiv.2506.15627},
  url           = {https://arxiv.org/abs/2506.15627}
}

@misc{TsafackTambueSemiTamed2025,
  author        = {Tsafack, Guy and Tambue, Antoine},
  title         = {Strong convergence of a semi tamed scheme for stochastic
                   differential algebraic equation under non-global
                   {Lipschitz} coefficients},
  year          = {2025},
  eprint        = {2509.09032},
  howpublished  = {arXiv:2509.09032},
  archivePrefix = {arXiv},
  primaryClass  = {math.NA},
  doi           = {10.48550/arXiv.2509.09032},
  url           = {https://arxiv.org/abs/2509.09032}
}

@misc{TsafackTambueLinearization2026,
  author        = {Tsafack, Guy and Tambue, Antoine},
  title         = {Pathwise convergence of a linearization scheme for
                   stochastic differential-algebraic equations under the
                   local {Lipschitz} coefficients},
  year          = {2026},
  eprint        = {2604.13785},
  howpublished  = {arXiv:2604.13785},
  archivePrefix = {arXiv},
  primaryClass  = {math.NA},
  doi           = {10.48550/arXiv.2604.13785},
  url           = {https://arxiv.org/abs/2604.13785}
}

@article{MR844521,
  author  = {Talay, Denis},
  title   = {Discr{\'e}tisation d'une {\'e}quation diff{\'e}rentielle
             stochastique et calcul approch{\'e} d'esp{\'e}rances de
             fonctionnelles de la solution},
  journal = {RAIRO Mod{\'e}l. Math. Anal. Num{\'e}r.},
  volume  = {20},
  number  = {1},
  pages   = {141--179},
  year    = {1986},
  doi     = {10.1051/m2an/1986200101411},
  mrnumber = {844521}
}

@article {MR4915812,
    AUTHOR = {Serea, Oana-Silvia and Tambue, Antoine and Tsafack, Guy},
     TITLE = {Existence and uniqueness for the solutions of non-autonomous
              stochastic differential algebraic equations with locally
              {L}ipschitz coefficients},
   JOURNAL = {NoDEA Nonlinear Differential Equations Appl.},
  FJOURNAL = {NoDEA. Nonlinear Differential Equations and Applications},
    VOLUME = {32},
      YEAR = {2025},
    NUMBER = {4},
     PAGES = {69},
      ISSN = {1021-9722,1420-9004},
   MRCLASS = {60H10 (35A01 35A02 35R60)},
  MRNUMBER = {4915812},
       DOI = {10.1007/s00030-025-01079-x},
       URL = {https://doi.org/10.1007/s00030-025-01079-x},
}

@article {MR2931358,
    AUTHOR = {K\"upper, Dominique and Kv{\ae}rn{\o}, Anne and R{\"o}{\ss}ler,
              Andreas},
     TITLE = {A {R}unge-{K}utta method for index 1 stochastic
              differential-algebraic equations with scalar noise},
   JOURNAL = {BIT},
  FJOURNAL = {BIT. Numerical Mathematics},
    VOLUME = {52},
      YEAR = {2012},
    NUMBER = {2},
     PAGES = {437--455},
      ISSN = {0006-3835,1572-9125},
   MRCLASS = {65C30 (60H10 60H35 65L80)},
  MRNUMBER = {2931358},
MRREVIEWER = {Fuke\ Wu},
       DOI = {10.1007/s10543-011-0354-0},
       URL = {https://doi.org/10.1007/s10543-011-0354-0},
}

@article {MR4328394,
    AUTHOR = {Lindner, Felix and Stroot, Holger},
     TITLE = {Strong convergence of a half-explicit {E}uler scheme for
              constrained stochastic mechanical systems},
   JOURNAL = {IMA J. Numer. Anal.},
  FJOURNAL = {IMA Journal of Numerical Analysis},
    VOLUME = {41},
      YEAR = {2021},
    NUMBER = {4},
     PAGES = {2562--2607},
      ISSN = {0272-4979,1464-3642},
   MRCLASS = {65C30 (34A09 34F05 60H35 70L10)},
  MRNUMBER = {4328394},
MRREVIEWER = {Qian\ Guo},
       DOI = {10.1093/imanum/draa009},
       URL = {https://doi.org/10.1093/imanum/draa009},
}

@article {MR4313959,
    AUTHOR = {Nair, Priya and Rathinasamy, Anandaraman},
     TITLE = {Stochastic {R}unge-{K}utta methods for multi-dimensional
              {I}t\^o{} stochastic differential algebraic equations},
   JOURNAL = {Results Appl. Math.},
  FJOURNAL = {Results in Applied Mathematics},
    VOLUME = {12},
      YEAR = {2021},
     PAGES = {100187},
      ISSN = {2590-0374},
   MRCLASS = {65C30 (60H10 60H35 65L06)},
  MRNUMBER = {4313959},
       DOI = {10.1016/j.rinam.2021.100187},
       URL = {https://doi.org/10.1016/j.rinam.2021.100187},
}

@incollection {MR1731794,
    AUTHOR = {Krylov, N. V.},
     TITLE = {On {K}olmogorov's equations for finite dimensional diffusions},
 BOOKTITLE = {Stochastic {PDE}'s and {K}olmogorov Equations in Infinite
              Dimensions ({C}etraro, 1998)},
    SERIES = {Lecture Notes in Math.},
    VOLUME = {1715},
     PAGES = {1--63},
 PUBLISHER = {Springer, Berlin},
      YEAR = {1999},
      ISBN = {3-540-66545-5},
   MRCLASS = {60J60 (35R60 58J65 60J65)},
  MRNUMBER = {1731794},
       DOI = {10.1007/BFb0092417},
       URL = {https://doi.org/10.1007/BFb0092417},
}

@book {MR1033498,
    AUTHOR = {Zeidler, Eberhard},
     TITLE = {Nonlinear Functional Analysis and Its Applications. {II}/{B}: Nonlinear Monotone Operators},
      NOTE = {Translated from the German by the author and Leo F. Boron},
 PUBLISHER = {Springer-Verlag, New York},
      YEAR = {1990},
     PAGES = {i--xvi and 469--1202},
      ISBN = {0-387-97167-X},
   MRCLASS = {47-02 (35-01 35J60 47Hxx 58-01 65Jxx)},
  MRNUMBER = {1033498},
MRREVIEWER = {Jean\ Mawhin},
       DOI = {10.1007/978-1-4612-0981-2},
       URL = {https://doi.org/10.1007/978-1-4612-0981-2},
}

@article {MR3364862,
    AUTHOR = {Hutzenthaler, Martin and Jentzen, Arnulf},
     TITLE = {Numerical approximations of stochastic differential equations
              with non-globally {L}ipschitz continuous coefficients},
   JOURNAL = {Mem. Amer. Math. Soc.},
  FJOURNAL = {Memoirs of the American Mathematical Society},
    VOLUME = {236},
      YEAR = {2015},
    NUMBER = {1112},
     PAGES = {v+99~pp.},
      ISSN = {0065-9266,1947-6221},
      ISBN = {978-1-4704-0984-5},
   MRCLASS = {65C30 (60H35)},
  MRNUMBER = {3364862},
       DOI = {10.1090/memo/1112},
       URL = {https://doi.org/10.1090/memo/1112},
}

@misc{zhu2026strongconvergenceratesstochastic,
      title={Strong convergence rates of stochastic theta {Milstein} methods for index-1 stochastic differential algebraic equations under non-globally {Lipschitz} conditions},
      author={Caiyuan Zhu and Shiye Wan and Ziheng Chen and Lin Chen},
      year={2026},
      eprint={2609.14583},
      howpublished={arXiv:2609.14583},
      archivePrefix={arXiv},
      primaryClass={math.NA},
      url={https://arxiv.org/abs/2609.14583}, 
}

@article{CLARK2013109,
title = {Fa{\`a} di {Bruno}'s formula and spatial cluster modelling},
journal = {Spat. Stat.},
volume = {6},
pages = {109-117},
year = {2013},
issn = {2211-6753},
doi = {10.1016/j.spasta.2013.09.002},
url = {https://www.sciencedirect.com/science/article/pii/S2211675313000560},
author = {Daniel E. Clark and Jeremie Houssineau}
}

@book{MR2894052,
  author = {Khasminskii, Rafail},
  title = {Stochastic stability of differential equations},
  edition = {Second},
  series = {Stoch. Model. Appl. Probab.},
  volume = {66},
  publisher = {Springer},
  address = {Berlin, Heidelberg},
  year = {2012},
  doi = {10.1007/978-3-642-23280-0},
  url = {https://doi.org/10.1007/978-3-642-23280-0}
}

@article{MR4260476,
    AUTHOR = {Hudde, Anselm and Hutzenthaler, Martin and Mazzonetto, Sara},
     TITLE = {A stochastic {Gronwall} inequality and applications to moments,
              strong completeness, strong local {Lipschitz} continuity,
              and perturbations},
   JOURNAL = {Ann. Inst. Henri Poincar\'e Probab. Stat.},
    VOLUME = {57},
      YEAR = {2021},
    NUMBER = {2},
     PAGES = {603--626},
       DOI = {10.1214/20-AIHP1064},
       URL = {https://doi.org/10.1214/20-AIHP1064},
}

@article{ZHU2026110939,
title = {Weak convergence order of structure-preserving stochastic theta methods for stochastic differential algebraic equations},
journal = {Commun. Nonlinear Sci. Numer. Simul.},
volume = {164},
year = {2027},
pages = {110939},
issn = {1007-5704},
doi = {10.1016/j.cnsns.2026.110939},
url = {https://www.sciencedirect.com/science/article/pii/S1007570426012918},
author = {Caiyuan Zhu and Ziheng Chen and Lin Chen and Yiwei Zhou}
}

@article {MR2578866,
    AUTHOR = {Qu, Xiaomei and Huang, Chengming and Liu, Chao},
     TITLE = {Convergence and stability of numerical solutions to a class of
              index 1 stochastic differential algebraic equations with time
              delay},
   JOURNAL = {Appl. Math. Comput.},
  FJOURNAL = {Applied Mathematics and Computation},
    VOLUME = {215},
      YEAR = {2010},
    NUMBER = {11},
     PAGES = {4008--4021},
      ISSN = {0096-3003,1873-5649},
   MRCLASS = {65C30 (34K50 60H10)},
  MRNUMBER = {2578866},
       DOI = {10.1016/j.amc.2009.12.007},
       URL = {https://doi.org/10.1016/j.amc.2009.12.007},
}

@article {qin2019general,
    AUTHOR = {Qin, Tingting and Zhang, Chengjian},
     TITLE = {A general class of one-step approximation for index-1
              stochastic delay-differential-algebraic equations},
   JOURNAL = {J. Comput. Math.},
  FJOURNAL = {Journal of Computational Mathematics},
    VOLUME = {37},
      YEAR = {2019},
    NUMBER = {2},
     PAGES = {151--169},
      ISSN = {0254-9409,1991-7139},
   MRCLASS = {65C30 (34K50 60H35)},
  MRNUMBER = {3857993},
MRREVIEWER = {Victor\ B.\ Malyutin},
       DOI = {10.4208/jcm.1711-m2016-0810},
       URL = {https://doi.org/10.4208/jcm.1711-m2016-0810},
}

@article{Filipkovska2026,
  author = {Filipkovska, Maria},
  title = {Combined methods for solving time-varying semilinear differential-algebraic equations with the use of spectral projectors and applications},
  journal = {Int. J. Numer. Anal. Model.},
  volume = {23},
  number = {3},
  pages = {305--352},
  year = {2026},
  doi = {10.4208/ijnam2026-1013},
  url = {https://doi.org/10.4208/ijnam2026-1013}
}

@article{BrancikKolarova2013,
  author = {Bran{\v{c}}{\'i}k, Lubom{\'i}r and Kol{\'a}{\v{r}}ov{\'a}, Edita},
  title = {Simulation of Higher-Order Electrical Circuits with Stochastic Parameters via {SDEs}},
  journal = {Adv. Electr. Comp. Eng.},
  volume = {13},
  number = {1},
  pages = {17--22},
  year = {2013},
  doi = {10.4316/AECE.2013.01003},
  url = {https://doi.org/10.4316/AECE.2013.01003}
}

@misc{ChenLiuCai2026,
  author = {Chen, Ziheng and Liu, Jiao and Cai, Meng},
  title = {Weak convergence order of stochastic theta method for {SDEs} driven by time-changed {L\'{e}vy} noise},
  year = {2026},
  howpublished = {arXiv:2603.27078},
  doi = {10.48550/arXiv.2603.27078},
  url = {https://arxiv.org/abs/2603.27078}
}

@article{GolubPereyra1973,
  author = {Golub, G. H. and Pereyra, V.},
  title = {The differentiation of pseudo-inverses and nonlinear least squares problems whose variables separate},
  journal = {SIAM J. Numer. Anal.},
  volume = {10},
  number = {2},
  pages = {413--432},
  year = {1973},
  doi = {10.1137/0710036}
}
\endgroup

\end{document}